\documentclass[11pt,reqno]{amsart}

\usepackage{amsmath,amssymb,amsthm,mathtools}
\usepackage{mathrsfs}
\usepackage[a4paper,margin=27mm]{geometry}
\usepackage{cite}
\usepackage{url}
\usepackage[hidelinks]{hyperref}

\theoremstyle{definition}
\newtheorem{theorem}{Theorem}

\newtheorem{lemma}{Lemma}[section]
\newtheorem{proposition}{Proposition}[section]
\newtheorem{corollary}{Corollary}[section]

\theoremstyle{remark}
\newtheorem{remark}{Remark}[section]

\numberwithin{equation}{section}
\allowdisplaybreaks[2]
\newcommand{\R}{\mathbb R}
\newcommand{\dd}{\,\mathrm dx}
\newcommand{\norm}[1]{\left\lVert#1\right\rVert}

\title[Integrable and nonintegrable large perturbations]
{Strong--Weak Viscous Shocks under Large Perturbations:
Integrable Data and Nonintegrable Quasiperiodic Far Fields}

\author{Lin Chang}
\address{School of Mathematics and Physics,
Handan University, Handan, China}

\author{Qin Zhao*}
\address{School of Mathematics and Statistics,
Wuhan University of Technology, Wuhan 430070, China}

\makeatletter
\@ifundefined{subjclassname@2020}{%
  \@namedef{subjclassname@2020}
  {\textup{2020} Mathematics Subject Classification}}{}
\makeatother



\date{6 October 2026}

\begin{document}

\begin{abstract}

We formulate two large-perturbation stability results for the
one-dimensional isentropic Navier--Stokes system with $p(v)=v^{-2}$
and constant viscosity. In both results, the first shock has arbitrary
fixed strength, the second is sufficiently weak, and the initial
shock centers may coincide.
The first result concerns spatially integrable initial perturbations:
the physical errors belong to $L^1(\R)\cap H^1(\R)$ and have
$H^2$ antiderivatives. A small $L^2$ primitive compensates for a
large physical norm. The velocity amplitude, $L^1$ norm, and relative
energy may be arbitrarily large, and the solution converges in
physical $H^1$ to the prescribed composite.
The second result concerns nonintegrable quasiperiodic far fields
of arbitrary prescribed velocity amplitude. A sufficiently large
frequency and a sufficiently weak second shock give $H^1$ decay
of the error after subtracting the evolving far-field reference,
and uniform convergence of the full solution to two limiting
shifted shocks. Torus and Wiener estimates control the mixed
Fourier frequencies. The full nonintegrable perturbation is not
assigned an $L^2(\R)$ antiderivative; that requirement applies
only to the localized remainder. Both results retain explicit
small-primitive or high-frequency restrictions.
\end{abstract}

\maketitle

\section{Introduction}\label{sec:introduction}
We consider the one-dimensional isentropic Navier--Stokes system
in Lagrangian coordinates,
\begin{equation}\label{eq:NS}
 \left\{
 \begin{aligned}
  v_t-u_x&=0,\\
  u_t+(v^{-2})_x&=(u_x/v)_x,
 \end{aligned}\right.
 \qquad x\in\R,\quad t>0,
\end{equation}
where $v>0$ is the specific volume and $u$ is the velocity.
The pressure and the physical viscosity are normalized to
$p(v)=v^{-2}$ and $1$, respectively. We prescribe end states
which are connected by a viscous $1$-shock and a viscous $2$-shock
with intermediate state $(1,0)$. The question is whether their
superposition remains asymptotically stable when the two profiles
overlap initially.

The stability of a composite wave depends on both the shock
strengths and the interaction between the profiles. Chang~\cite{Chang}
proved stability for two fixed strong viscous shocks under a
sufficiently large initial separation and a small antiderivative
perturbation. Han, Kang and Kim~\cite{HKK} established convergence
to two viscous shocks with independently small strengths, up to
dynamical shifts; their reference permits coincident initial centers.
Zhang, Pan and Tan~\cite{ZPT} studied the zero-dissipation limit
for two-shock Riemann data, with small strengths of the same order.
The cited theorems do not address the combination of one
arbitrary fixed strong shock, a sufficiently weak second shock,
and no positive lower bound on their initial separation.

There are two main results, stated together in
Section~\ref{sec:strong-weak}.
Theorem~\ref{thm:strong-weak} concerns integrable initial perturbations;
Theorem~\ref{thm:qp-strong-weak} concerns nonintegrable quasiperiodic
far fields. Each has its own data class and convergence statement.

Theorem~\ref{thm:strong-weak} uses a different perturbation size.
Write $q_0=v_0-V_0$, $w_0=u_0-U_0$, let
$\varphi_{0x}=q_0$, $\psi_{0x}=w_0$, and set
$\Xi_0=\psi_0-\log(v_0/V_0)$.
The small quantity is $e_0=\|\varphi_0\|_2+\|\Xi_0\|_2$;
the possibly large quantity is
$n_0=1+\|q_0\|_{H^1}+\|w_0\|_2$.
A condition of the form $e_0 n_0^3\ll1$, with the explicit
interaction correction in \eqref{eq:main-large-test}, closes the
volume bootstrap. The initial velocity gradient may also be
arbitrarily large. Thus this is a large physical perturbation
result with a restricted antiderivative, rather than an
unrestricted large-data contraction theorem.
The prescribed phases are retained in the integrable comparison
class. Section~\ref{sec:large-family} gives concrete data with
unbounded amplitude, energy, and $L^1$ norm.

There are three difficulties in proving this result. First, a weak
shock has spatial width of order $\delta^{-1}$. With coincident centers,
the interaction source has size $O(\sqrt\delta)$ in $L^2$, but persists
for a time of order $\delta^{-1}$. Its time-integrated $L^2$ norm is
therefore of order $\delta^{-1/2}$. A direct small-forcing argument
around the original superposition does not apply. We instead couple
the strong layer to a scalar exterior through the full nonlinear
Rankine--Hugoniot conditions. A weighted boundary estimate controls
the variation of the interface states. Convolution with the
equal-area strong-profile kernel then produces a smooth reference.

Second, a scalar weak-wave approximation generally has a nonzero
momentum-defect mean. Its antiderivative need not lie in $L^2$.
We repair both means by adding a translated profile and a prescribed
heat correction. The correction travels back to the strong shock,
where a second boundary problem determines an outgoing response.
This response is propagated towards the weak shock by a sourced
linear Burgers equation. The equations of these auxiliary components
are used to construct the reference; the residual estimates retain
the full nonlinear pressure and viscosity of \eqref{eq:NS}.

Third, the comparison must remain uniform over the long interaction
and relaxation intervals. The antiderivative energy estimate of
Proposition~\ref{prop:two-defect-validation} depends on the accumulated
positive expansion of the prescribed reference. The early comparison
factor is $e^{C_R\sqrt{1+|\log\delta|}}$, whereas its residual is
$O_R(\sqrt\delta(1+|\log\delta|)^2)$. Their product tends to zero.
The late comparison has a bounded expansion factor. Exact excess
identities and decay estimates then place the solution near the
original composite at a finite time, after which the same energy
estimate gives convergence.

Evolving exterior states and profile shifts also occur in the
periodic-perturbation construction of Huang and Yuan~\cite{HY}.
Here the exterior disturbance contains a weak shock and a returning
correction, and the required estimates are established for these
components. We restrict the result to the stated pressure law and
antiderivative class. The thresholds may depend on $R$; no uniform
smallness threshold as $R\to\infty$ is asserted.

The second main result is
Theorem~\ref{thm:qp-strong-weak}. Its initial tails have arbitrary
amplitude $A$ and frequencies $\Omega,\sqrt2\Omega$; the weak
strength is chosen depending on $R,A$, followed by sufficiently
large $\Omega$. These tails have infinite spatial $L^p$ norm
for every finite $p$. Their nonlinear evolution is estimated
on a torus, and only the localized error has an $L^2$ primitive.
The final convergence of the full solution is uniform in space;
physical $H^1$ convergence applies to the error after subtracting
the evolving quasiperiodic reference. This distinction is part
of the theorem, not a change of norm within its proof.

The paper is organized as follows. Section~\ref{sec:strong-weak}
introduces the profiles, both main theorems, and the source estimates.
Section~\ref{sec:validation} proves the nonlinear comparison estimate.
Sections~\ref{sec:early-coupling} and \ref{sec:early-reference}
construct and estimate the early reference.
Section~\ref{sec:weak-exterior} treats the weak exterior and its
conservation correction. Section~\ref{sec:wave-response} constructs
the returning and outgoing responses, and
Section~\ref{sec:late-reference} estimates the complete late reference
and its initial matching. Section~\ref{sec:relaxation} identifies the
final phases, and Section~\ref{subsec:strong-weak-closing} proves the
integrable-data theorem. Section~\ref{sec:large-family} gives large
integrable examples. Sections~\ref{sec:split-validation} and
\ref{sec:qp-far-field} give the estimates for nonintegrable far
fields, and Section~\ref{sec:qp-coupling} proves the second main
theorem. Existence and regularity for the auxiliary boundary
problem are proved in Appendix~\ref{app:scalar-boundary}.

\medskip
\noindent\textbf{Notation.}
Unless a domain is indicated, spatial norms are taken on $\R$.
We write $\|\cdot\|_2$ and $\|\cdot\|_\infty$ for the $L^2$ and
$L^\infty$ norms. The norm of a pair is the Hilbert product norm;
using the sum of the component norms changes only fixed constants.
For $f=\partial_x F$ with $F\in H^2(\R)$, we write
$\partial_x^{-1}f=F$. Such a primitive is unique in $L^2$.
When $f\in L^1$ this agrees with integration from $-\infty$ and
requires $\int f=0$. General $H^2$ primitives are propagated by
their evolution equations and obtained by approximation.
The notation $\operatorname{TV}$ denotes total variation and
$r_+=\max\{r,0\}$.
The constants $C_R,c_R,\kappa_R>0$ depend on the fixed strong
profile and on explicitly fixed auxiliary parameters. They may
change from line to line. Uniform estimates are independent of
small $\delta$, the initial gap, and the upper time endpoint in
the range stated. We use $L_\delta=1+|\log\delta|$.

\section{Preliminaries and the two main results}\label{sec:strong-weak}
\subsection{The outgoing profiles and the perturbation class}

Fix two outgoing viscous shocks connecting $(v_-,u_-)$ to $(1,0)$ and $(1,0)$ to $(v_+,u_+)$, where $v_\pm>1$. The first strength is arbitrary and fixed; the main theorem takes the second sufficiently small. Write
\[
 V=V_1(x-s_1t-a_1)+V_2(x-s_2t-a_2)-1,
 \quad U=U_1+U_2,
\]
where $s_1<0<s_2$, $d_0=a_2-a_1\geq0$, and
\[
 d(t)=d_0+(s_2-s_1)t.
\]
The phases $a_1,a_2$ are prescribed. Antiderivatives belong to $H^2$, but their $H^2$ norms need not be small. The shock profiles give
\[
 V_t=U_x\leq0,\qquad 1\leq V\leq v_-+v_+-1.
\]
All fixed-order profile derivatives are uniformly bounded. Define
\begin{equation}\label{eq:W}
 W=\frac{U_{1x}}{V_1}+\frac{U_{2x}}{V_2}-\frac{U_x}{V}
       +p(V)+p(1)-p(V_1)-p(V_2),\qquad p(z)=z^{-2}.
\end{equation}
Then $V_t-U_x=0$ and $U_t+p(V)_x-(U_x/V)_x=W_x$.

\subsection{Result A: integrable large perturbations}
\begin{theorem}[Integrable large perturbations of a strong--weak composite]
\label{thm:strong-weak}
Fix $R>1$, $s_R=\sqrt{R+1}/R$, and
$s_\delta=\sqrt{2+\delta}/(1+\delta)$. Let $(V_1,U_1)$
connect $(R,s_R(R-1))$ to $(1,0)$, and $(V_2,U_2)$ connect
$(1,0)$ to $(1+\delta,-s_\delta\delta)$; normalize both volume
profiles at their midpoints. For $a_2-a_1\geq0$ put
\[
 V=V_1(x+s_Rt-a_1)+V_2(x-s_\delta t-a_2)-1,\qquad
 U=U_1(x+s_Rt-a_1)+U_2(x-s_\delta t-a_2).
\]
There are $C_R\geq1$, $\kappa_R>0$, and $\delta_R>0$,
independent of $a_2-a_1$, with the following property.
For $0<\delta<\delta_R$, let $\varphi_0,\psi_0\in H^2(\R)$,
$v_0=V_0+\varphi_{0x}>0$, $u_0=U_0+\psi_{0x}$. Assume explicitly
\begin{equation}\label{eq:integrable-data-class}
 (v_0-V_0,u_0-U_0)=(\varphi_{0x},\psi_{0x})
                  \in (L^1(\R)\cap H^1(\R))^2.
\end{equation}
The primitives can therefore be written as integrals from $-\infty$,
and their $H^2$ membership implies
\[
 \int_\R(v_0-V_0)\,dx=\int_\R(u_0-U_0)\,dx=0.
\]
There is no smallness requirement on the $L^1$ norms. Set
\[
 e_0=\|\varphi_0\|_2+
       \|\psi_0-\log(v_0/V_0)\|_2,\qquad
 n_0=1+\|\varphi_{0x}\|_{H^1}+\|\psi_{0x}\|_2.
\]
Write $L_\delta=1+|\log\delta|$,
$d_\delta=C_R\sqrt\delta L_\delta^2$, and
$\mathcal K_\delta=C_R\exp(C_R\sqrt{L_\delta})$.
If
\begin{equation}\label{eq:main-large-test}
 \mathcal K_\delta^4(e_0+d_\delta)
                  (n_0+e_0+d_\delta)^3<\kappa_R,
\end{equation}
then the unique global strong solution satisfies fixed positive
volume bounds and
\[
 \|v(t)-V(t)\|_{H^1}+\|u(t)-U(t)\|_{H^1}\longrightarrow0.
\]
The positive volume bounds depend on $R$, but not on the initial
gap or the possibly large physical norms. Higher velocity bounds
may depend on $\|\psi_{0xx}\|_2$; that norm has no smallness
requirement. Initial centers may coincide, and the final phases
are the prescribed $a_1,a_2$.
\end{theorem}

\begin{remark}
The strength $R-1$ is fixed without a smallness restriction.
The thresholds depend on $R$ and are not required to be uniform
as $R\to\infty$. The initial class includes the unperturbed superposition and
fixes the two conserved excesses. Spatial $L^1$ integrability is
the explicit hypothesis \eqref{eq:integrable-data-class}; it does
not follow merely from the existence of an $H^2$ primitive.
The comparison propositions below apply to a wider primitive
class, but the first main theorem is stated for integrable data.
The proof is given in Section~\ref{subsec:strong-weak-closing}.
\end{remark}

\subsection{Result B: nonintegrable quasiperiodic large perturbations}
\begin{theorem}[Nonintegrable large quasiperiodic perturbations of a strong--weak composite]
\label{thm:qp-strong-weak}
Fix $R>1$ and an arbitrary amplitude $A\geq1$, and use the
composite profiles $(V,U)$ defined in Theorem~\ref{thm:strong-weak}.
There is
$\delta_0(R,A)>0$ such that, for each $0<\delta<\delta_0$ and
each pair $a_2-a_1\geq0$, the following construction works for
sufficiently large $\Omega$. Use the exterior cutoffs constructed
in Section~\ref{sec:qp-coupling}: $\chi_-$ equals one sufficiently
far to the left, $\chi_+$ equals one sufficiently far to the right,
and both vanish near the shock cores at the initial time. Set
\begin{equation}\label{eq:qp-actual-data}
 v_0=V_0,\qquad
 u_0=U_0+A\{\chi_-(x,0)+\chi_+(x,0)\}
                    \{\cos(\Omega x)+\cos(\sqrt2\Omega x)\}.
\end{equation}
There is a unique global strong solution in the affine $H^1$
class of the complete reference. Its volume has uniform positive
bounds. Its error from that reference tends to zero in
$H^1(\R)\times H^1(\R)$. Moreover, for the finite limiting
shifts $\beta_i^\infty$ determined by \eqref{eq:qp-shift-ode},
\[
 \sup_x\left|v(x,t)-
       \{V_1(x+s_Rt-a_1-\beta_1^\infty)
         +V_2(x-s_\delta t-a_2-\beta_2^\infty)-1\}\right|
       \longrightarrow0,
\]
and the analogous assertion holds for velocity.
The velocity perturbation $u_0-U_0$ in \eqref{eq:qp-actual-data}
is not in $L^p(\R)$ for any $0<p<\infty$, and its far-field mean kinetic
energy is $A^2/2$. The amplitude $A$ has no smallness restriction.
The weak strength and the oscillation frequency are chosen in
the stated order. No positive initial shock separation is required;
the frequency threshold may depend on the initial centers.
Only the localized remainder after subtracting the complete
reference is required to have $L^2(\R)$ primitives. The
quasiperiodic far fields are measured on the phase torus.
\end{theorem}

\begin{remark}[Different convergence statements]
In Result A the full physical error tends to zero in
$H^1(\R)\times H^1(\R)$. In Result B this $H^1$ assertion
concerns the error after removing the evolving quasiperiodic
reference; the full solution converges uniformly to the limiting
shifted composite. The two results use distinct initial-data
classes and distinct primitive requirements.
\end{remark}

\subsection{The composite interaction source}
\begin{lemma}[Finite cumulative interaction, including $d_0=0$]\label{lem:source}
For each fixed integer $k\geq0$ there are constants $C_k,\lambda>0$, depending on the two fixed profiles, such that
\[
 \norm{W(t)}_{H^k}\leq C_k e^{-\lambda d(t)},\qquad
 \int_0^\infty\norm{W(t)}_{H^k}\,\mathrm dt
 \leq\frac{C_k e^{-\lambda d_0}}{\lambda(s_2-s_1)}.
\]
The bound is uniform in the nonnegative initial gap.
\end{lemma}
\begin{proof}
Put $A_i=V_i-1\geq0$. The pressure part of \eqref{eq:W} is a mixed second difference and is bounded by $C A_1 A_2$. The viscosity terms are bounded by $C(|U_{1x}|A_2+|U_{2x}|A_1)$. The same product structure holds after any fixed number of spatial derivatives. Use the exponential tails towards the middle state and split $\R$ at the two shock centers. On the interval between them the product is at most $Ce^{-\mu d}$; outside it there is an additional decaying spatial factor. This gives
\[
 \norm{W}_{H^k}\leq C_k(1+d)^{1/2}e^{-\mu d}
 \leq \widetilde C_k e^{-\mu d/2}.
\]
Integration in time proves the claim.
\end{proof}

\begin{lemma}[Sign and exact factorization of the source]\label{lem:source-sign}
For the pressure and viscosity in \eqref{eq:NS}, put $A_i=V_i-1$. Then
\begin{equation}\label{eq:source-factor}
 W=\frac{A_1A_2}{V}\left(s_1^2+s_2^2+\frac{V+1}{VV_1V_2}\right),
 \qquad 0\leq W\leq1.
\end{equation}
The amplitude bound uses the normalization $p(1)=1$; it is not a smallness bound on the cumulative interaction.
\end{lemma}
\begin{proof}
The integrated traveling-wave equations give
\[
 F_i:=\frac{U_{ix}}{V_i}=s_i^2(V_i-1)+V_i^{-2}-1\leq0,
 \qquad V_t=V_1F_1+V_2F_2.
\]
Substituting into \eqref{eq:W} and multiplying by $V$ yields
\[
 VW=A_1A_2(s_1^2+s_2^2)+1+\frac1V-\frac1{V_1}-\frac1{V_2}.
\]
The last four terms equal $A_1A_2(V+1)/(VV_1V_2)$, proving the factorization and nonnegativity. On the other hand,
\[
 W=\frac{A_2F_1+A_1F_2}{V}+V^{-2}+1-V_1^{-2}-V_2^{-2}
 \leq V^{-2}+1-V_1^{-2}-V_2^{-2}\leq1,
\]
since $V\geq V_i$. This proves the upper bound.
\end{proof}

\subsection{Source estimates uniform in the weak strength}
Normalize both profiles by the midpoint of their volume jump. Put
\[
 s_R=\frac{\sqrt{R+1}}R,\qquad
 s_\delta=\frac{\sqrt{2+\delta}}{1+\delta},\qquad
 y=x+s_Rt-a_1,\qquad d=d_0+(s_R+s_\delta)t .
\]
Write $A(y)=V_1(y)-1$ and $b_\delta(y-d)=V_2(y-d)-1$. In particular $b_\delta(0)=\delta/2$. The exact weak-profile equation is
\begin{equation}\label{eq:weak-profile-ode}
 b_\delta'=b_\delta(\delta-b_\delta)\,g_\delta(b_\delta),\qquad
 g_\delta(b)=
 \frac{(2+\delta)(1+b)+(1+\delta)}
 {s_\delta(1+\delta)^2(1+b)} .
\end{equation}
For $0<\delta\leq\delta_0\leq1$ and $0\leq b\leq\delta$, $g_\delta$ and its required derivatives are uniformly bounded, and $g_\delta$ is bounded below by a positive constant. Thus the weak profile has width of order $\delta^{-1}$, with
\[
 b_\delta(z)\leq C\delta e^{c\delta z}\quad(z\leq0),\qquad
 |\partial_z^j b_\delta(z)|
 \leq C_j\delta^{j+1}e^{-c\delta|z|}\quad(j\geq1).
\]
The constants can be chosen uniformly for $\delta$ in this interval, decreasing $c>0$ when necessary.

\begin{lemma}[Strong--weak source scales]\label{lem:strong-weak-source}
Fix $R>1$. There exist $\delta_0(R),c_R,C_R>0$, independent of $\delta,t,d_0$, such that for $0<\delta\leq\delta_0(R)$ and $d_0\geq0$,
\begin{align}
 \norm{W(t)}_\infty&\leq C_R\delta e^{-c_R\delta d(t)},\label{eq:weak-source-infty}\\
 \norm{W(t)}_{H^2}&\leq C_R\sqrt{\delta}\,
                  e^{-c_R\delta d(t)},\label{eq:weak-source-h2}\\
 \norm{W_x(t)}_{H^1}&\leq C_R\delta
                  e^{-c_R\delta d(t)}.\label{eq:weak-source-derivatives}
\end{align}
In particular,
\begin{equation}\label{eq:weak-source-square-budget}
 \int_0^\infty\norm{W_x(t)}_{H^1}^2\,\mathrm dt
       \leq C_R\delta e^{-c_R\delta d_0}.
\end{equation}
However, at $d_0=0$, for possibly different positive constants,
\begin{equation}\label{eq:weak-source-large-primitive-budget}
 c_R\delta^{-1/2}\leq
 \int_0^\infty\norm{W(t)}_2\,\mathrm dt
 \leq C_R\delta^{-1/2}.
\end{equation}
The last estimate concerns the prescribed residual, not a lower bound for the actual solution error.
\end{lemma}
\begin{proof}
Equation~\eqref{eq:weak-profile-ode} follows by factoring the integrated traveling-wave equation. Integrating
$(\log(b_\delta/(\delta-b_\delta)))'=\delta g_\delta(b_\delta)$ gives its tail bounds; differentiation gives the derivative bounds above. The fixed strong profile satisfies
\[
 0<A(y)\leq C_R e^{-\kappa_R y}\ (y\geq0),\quad
 A(y)\leq R-1,\quad
 |\partial_y^jA(y)|\leq C_{R,j}e^{-\kappa_R|y|}\ (j\geq1).
\]
The factorization~\eqref{eq:source-factor} writes $W=A b_\delta G(A,b_\delta)$, where $G$ is positive and smooth, with upper and lower bounds depending only on $R$ on the relevant compact set.
For $y\leq0$ the square of $A b_\delta(y-d)$ has integral at most
$C_R\delta e^{-2c_R\delta d}$. On $0<y<d$ and $y\geq d$ use the strong tail and choose $\delta_0(R)$ small enough that $c\delta_0<\kappa_R/4$.
This proves the zeroth-order estimates.
After one or two derivatives, terms with a derivative on $A$ have $L^2$ size at most $C_R\delta e^{-c_R\delta d}$, using its fixed-width exponential localization. Terms having only derivatives of $b_\delta$ have size at most $C_R\delta^{3/2}e^{-c_R\delta d}$, after decreasing $c_R$. Derivatives of $G$ have the same product structure. This proves \eqref{eq:weak-source-h2}--\eqref{eq:weak-source-derivatives}. Since $s_R+s_\delta$ is bounded below independently of $\delta$, time integration proves \eqref{eq:weak-source-square-budget} and the upper bound in \eqref{eq:weak-source-large-primitive-budget}.

For the lower bound take $d_0=0$, $0\leq t\leq\delta^{-1}$ and $-2/\delta\leq y\leq-1/\delta$. On this rectangle $A(y)\geq c_R>0$. Moreover $\delta(y-d)$ stays in a fixed compact negative interval, so the logistic comparison from \eqref{eq:weak-profile-ode} gives $b_\delta(y-d)\geq c_R\delta$. Hence $W\geq c_R\delta$ on a spatial interval of length $\delta^{-1}$, for a time interval of length $\delta^{-1}$. Thus $\norm W_2\geq c_R\sqrt{\delta}$ there, proving the lower bound.
\end{proof}

The two estimates in Lemma~\ref{lem:strong-weak-source} have
different roles. The squared derivative-source budget is small,
whereas the primitive forcing budget is not. The reference
construction below estimates the defect primitives directly.

\subsection{Equal-area normalization}
The reference layers will be centered by their excess integrals.
The target profiles in Theorem~\ref{thm:strong-weak} retain their
midpoint normalization; the change of coordinates is recorded when
the reference is initialized.

\begin{lemma}[Simultaneous zero excess mass for both profile components]\label{lem:equal-area}
For every viscous shock in this model, its translation can be chosen so that
\[
 \int_{\mathbb R}(\widehat V-V^{\rm step})\,\mathrm dx=0,
 \qquad
 \int_{\mathbb R}(\widehat U-U^{\rm step})\,\mathrm dx=0,
\]
where both step functions jump at zero between the same end states as the profile. This translation is unique and depends smoothly on the shock parameters.
For weak 2-shocks near volume $1$, its displacement from midpoint centering remains bounded as the strength tends to zero.
\end{lemma}
\begin{proof}
Let $\Delta=v_r-v_l\ne0$ and
$M_V=\int(V^{\rm mid}-V^{\rm step})$.
Translation to $V^{\rm mid}(x-\kappa)$ changes this integral to
$M_V-\kappa\Delta$. Thus $\kappa=M_V/\Delta$ is the unique choice.
The traveling-wave mass equation gives
$U=u_l-\sigma(V-v_l)$; the same affine identity holds for the step functions.
Consequently their velocity excess is $-\sigma$ times their volume excess, which proves the second equality.
Exponential profile tails give smooth parameter dependence at every nonzero strength.

To check the weak limit, write $v_l=l$, $v_r=l+\Delta$, $\Delta>0$ and the scalar profile equation as
$V'=(V-l)(l+\Delta-V)\,g(V;l,\Delta)$.
Near $l=1$, the function $g$ is smooth and strictly positive, with uniform derivative bounds for small $\Delta$.
Changing variables $V=l+\Delta y$ in the midpoint-centered excess gives
\[
 M_V=\int_0^{1/2}
 \frac{g(l+\Delta y;l,\Delta)^{-1}
       -g(l+\Delta(1-y);l,\Delta)^{-1}}{1-y}\,\mathrm dy .
\]
The numerator is $O(\Delta)$ uniformly.
The integral form of the mean-value formula also shows that $M_V/\Delta$ has a smooth bounded extension to $\Delta=0$.
This proves the asserted bound.
\end{proof}

\section{Nonlinear comparison with a prescribed reference}\label{sec:validation}
We first record finite-time strong solvability and then derive a
comparison estimate whose constants do not grow with elapsed time.

\begin{proposition}[Existence through every finite interaction interval]\label{prop:existence}
For the model \eqref{eq:NS}, suppose the initial volume is bounded above and below by positive constants, and the initial volume and velocity differ in $H^1(\R)$ from smooth reference functions that are constant outside a compact interval and have the prescribed end states. There is a unique global strong solution. For every fixed $T<\infty$ there are finite constants such that
\[
 0<m_T\leq v(x,t)\leq M_T,\qquad
 \sup_{0\leq t\leq T}(\norm{v_x}_2+\norm{u_x}_2)<\infty,
 \qquad\int_0^T\norm{u_{xx}}_2^2\,\mathrm dt<\infty.
\]
This applies to the composite initial data in Theorem~\ref{thm:strong-weak} with positive initial volume and arbitrary finite physical $H^1$ perturbations.
\end{proposition}
\begin{proof}
Apply Mellet--Vasseur's Theorem 2.1~\cite{MV} in Eulerian coordinates, with pressure $\rho^2$ and constant viscosity $1$. It permits different positive end densities and different end velocities. Its uniqueness assumptions also hold here: the viscosity is uniformly positive and Lipschitz, and its pressure exponent is $\gamma=2$. Set $Y_x=v$, $Y_t=u$, and $\rho(Y(x,t),t)=1/v(x,t)$. The positive density bounds on each finite interval make this a bi-Lipschitz change of spatial coordinates, giving \eqref{eq:NS}. The derivative bounds transfer by the chain rule and one-dimensional interpolation; the product in transforming $u_{xx}$ is controlled by the finite-time $H^1$ density bound and the time-integrable squared $L^\infty$ velocity-gradient bound. The initial profile tails satisfy the reference-space assumptions. The hypotheses of the new theorem give finite physical $H^1$ norms. Its two-size condition supplies initial positivity quantitatively by the interpolation proved below; no small physical $H^1$ norm is used.
\end{proof}

The volume constants in Proposition~\ref{prop:existence} may
depend on the finite endpoint. Uniform volume bounds in the main
theorem will follow from the reference comparison.

\label{sec:alternative}
The initial velocity need not be small. What will be small is a
lower-order quantity, relative to a possibly large physical norm.
This is a restricted class of large data; it is not the unrestricted
large-perturbation conclusion of a contraction theorem.

Let a prescribed smooth reference satisfy
\begin{equation}\label{eq:alt-reference}
 \bar v_t-\bar u_x=f=\mathcal F_x,\qquad
 \bar u_t+p(\bar v)_x-(\bar u_x/\bar v)_x
       =g=\mathcal G_x.
\end{equation}
Assume fixed positive end volumes, fixed end velocities, and
\begin{align*}
 0<m_*\leq\bar v\leq M_*,\qquad
 \|\bar v_x\|_\infty+\|\bar u_x\|_\infty
             +\|\bar u_{xx}\|_\infty&\leq L_*,\\
 \|\bar v_t\|_\infty&\leq L_*+b(t),\qquad b\geq0.
\end{align*}
Put
\begin{align*}
 q=v-\bar v,\quad w=u-\bar u,\quad
 \varphi_x=q,\quad\theta_x=w,\quad
 B=\log(v/\bar v),\quad\Xi=\theta-B,\quad\eta=\Xi_x,\\
 P=p(v)-p(\bar v),\quad N=P-p'(\bar v)q,\quad
 \mathcal H=\mathcal G-f/\bar v.
\end{align*}
The relative internal energy is
\[
 Q(v\mid\bar v)=\frac1v-\frac1{\bar v}
     +\frac{v-\bar v}{\bar v^2}=\frac{q^2}{v\bar v^2}.
\]
The primitives here are the unique $L^2$ primitives, when they exist.
Define the two independent initial sizes
\begin{equation}\label{eq:alt-initial-sizes}
 e_0=\|\varphi_0\|_2+\|\Xi_0\|_2,\qquad
 n_0=1+\|q_0\|_{H^1}+\|w_0\|_2.
\end{equation}
In particular $n_0$ is not required to be small, and
$\|w_{0x}\|_2$ is not included in the smallness test.

\begin{proposition}[Comparison with a large physical norm]
\label{prop:alt-validation}\label{prop:two-defect-validation}
Suppose the initial error primitives belong to $H^2(\R)^2$ and the
initial volume is positive. Set
\begin{align*}
 r(t)&=\|\mathcal F(t)\|_{H^2}+\|\mathcal G(t)\|_{H^2},
 &D_T&=\int_0^T r(t)\,dt,\\
 A_T&=\int_0^T\|(\bar v_t/\bar v)_+\|_\infty\,dt,
 &B_T&=\int_0^T b(t)\,dt.
\end{align*}
There are constants $C\geq1$ and $\kappa>0$, depending only on
$m_*,M_*,L_*$, with the following property. Define
\begin{equation}\label{eq:alt-budgets}
 \Gamma_T=C\exp\{C(A_T+B_T)\},\qquad
 e_T=\Gamma_T(e_0+D_T),\qquad
 n_T=\Gamma_T(n_0+e_0+D_T).
\end{equation}
If
\begin{equation}\label{eq:alt-smallness}
                         e_T n_T^3<\kappa,
\end{equation}
then, after enlarging $C$ in the definition of $\Gamma_T$ if needed,
\begin{align}
 \sup_{[0,T]}(\|\varphi\|_2+\|\Xi\|_2)
       +\left(\int_0^T\|q\|_2^2\,dt\right)^{1/2}
       &\leq C e_T,\label{eq:alt-low-bound}\\
 \sup_{[0,T]}(\|q\|_{H^1}+\|w\|_2+\|\eta\|_2)
       +\left(\int_0^T(\|q_x\|_2^2+\|w_x\|_2^2)\,dt\right)^{1/2}
       &\leq C n_T.\label{eq:alt-physical-bound}
\end{align}
The volume stays in a fixed positive range. If these assumptions hold
on $[0,\infty)$, with $A_\infty,B_\infty,D_\infty<\infty$ and
\eqref{eq:alt-smallness} at $T=\infty$, then
\begin{equation}\label{eq:alt-decay}
             \|q(t)\|_{H^1}+\|w(t)\|_{H^1}\longrightarrow0.
\end{equation}
The bound for $\sup_t\|w_x(t)\|_2$ may be large and depends on
$\|w_{0x}\|_2$. Neither this bound nor its smallness is used in
\eqref{eq:alt-smallness}.
\end{proposition}

\begin{proof}
For smooth solutions all identities below follow by integration by
parts. The usual strong-solution approximation gives the same estimates
for the stated data. Finite-time existence for the present pressure and
constant viscosity follows from Mellet--Vasseur's Theorem~2.1
\cite{MV}, transferred to Lagrangian coordinates. That theorem allows
different positive end densities and different end velocities. The
estimates below supply the additional bounds uniform in time.

Bootstrap only
\begin{equation}\label{eq:alt-bootstrap}
     v/\bar v\in[1/2,3/2],\qquad \|\Xi\|_\infty\leq1/24.
\end{equation}
No smallness of $\|w\|_2$, $\|w_x\|_2$, or $\|q_x\|_2$ is
assumed. The exact primitive equations are
\[
 \varphi_t=\Xi_x+B_x-\mathcal F,\qquad
 \Xi_t=-P-\mathcal H,
 \qquad q_t=w_x-f.
\]
With
\[
 E=\frac12\int\varphi^2\dd+\frac14\int\bar v^3\Xi^2\dd,
 \qquad
 K(r,z)=\frac{\log r}{r-1}+\frac{2r+1}{2r^2}z,
\]
where the first quotient is extended continuously at $r=1$, one has
\begin{equation}\label{eq:alt-low-identity}
 E'+\int\frac{q^2}{\bar v}K(v/\bar v,\Xi)\dd
 =\frac34\int\bar v^2\bar v_t\Xi^2\dd
       -\int\varphi\mathcal F\dd
       -\frac12\int\bar v^3\Xi\mathcal H\dd.
\end{equation}
Indeed $qB+\bar v^3\Xi N/2=q^2K/\bar v$ exactly. On
\eqref{eq:alt-bootstrap}, $K\geq1/2$. Consequently, with
$a(t)=\|(\bar v_t/\bar v)_+\|_\infty$,
\[
 E'+c\|q\|_2^2\leq3a(t)E+C\sqrt E\,r(t).
\]
The integrating factor and the square-root energy inequality prove
\eqref{eq:alt-low-bound}, independently of the initial physical energy.

For that physical energy use both
\[
 F=\int\{\eta^2/2+Q(v\mid\bar v)\}\dd,\qquad
 G=\int\{w^2/2+Q(v\mid\bar v)\}\dd.
\]
Their exact identities are
\begin{align}
 F'&=\int P_xB_x\dd-\int N\bar v_t\dd
             +\int Pf\dd-\int\eta\mathcal H_x\dd,
                  \label{eq:alt-effective-identity}\\
 G'&=-\int\frac{w_x^2}{v}\dd
       +\int\frac{\bar u_xq w_x}{v\bar v}\dd
       -\int N\bar v_t\dd+\int Pf\dd
       -\int w\mathcal G_x\dd.\label{eq:alt-physical-identity}
\end{align}
In particular the mixed coefficient is $\bar u_x$, even when $f\ne0$.
The identities
\[
 B_x=\frac{q_x}{v}-\frac{\bar v_xq}{v\bar v},\qquad
 P_x=p'(v)q_x+\{p'(v)-p'(\bar v)\}\bar v_x
\]
give
\[
 \int P_xB_x\dd\leq-c\|q_x\|_2^2+C\|q\|_2^2.
\]
Here no derivative of $q$ has been assumed small. Since
$\|\mathcal H\|_{H^1}+\|f\|_{H^1}\leq Cr(t)$,
\begin{align*}
 F'+c\|q_x\|_2^2&\leq C\|q\|_2^2+Cb(t)F+C\sqrt F\,r(t),\\
 G'+c\|w_x\|_2^2&\leq C\|q\|_2^2+Cb(t)G+C\sqrt G\,r(t).
\end{align*}
Integrating, using \eqref{eq:alt-low-bound}, and solving the resulting
quadratic inequalities for $\sup\sqrt F$ and $\sup\sqrt G$ give bounds
by $C n_T$, including the two dissipation integrals. Moreover,
\begin{equation}\label{eq:alt-qx}
             q_x=v(w-\eta)+(\bar v_x/\bar v)q
\end{equation}
gives $\sup\|q_x\|_2\leq Cn_T$. This proves
\eqref{eq:alt-physical-bound} within the bootstrap.

The key closure is interpolation across the two different energy levels:
\begin{align}
 \|q\|_\infty
 &\leq C\|\varphi\|_2^{1/4}\|q_x\|_2^{3/4}
       \leq C(e_Tn_T^3)^{1/4},\label{eq:alt-q-pointwise}\\
 \|\Xi\|_\infty
 &\leq C\|\Xi\|_2^{1/2}\|\eta\|_2^{1/2}
       \leq C(e_Tn_T)^{1/2}.\label{eq:alt-Xi-pointwise}
\end{align}
Since $n_T\geq1$, \eqref{eq:alt-smallness}, with $\kappa$ small
depending only on the reference bounds, improves
\eqref{eq:alt-bootstrap}, for example to
$|q|\leq m_*/4$ and $|\Xi|\leq1/48$.
The same interpolation at time zero initializes the argument:
first control $q_0$ using $\varphi_0,q_{0x}$, then use positivity
of $v_0$ and the resulting volume bounds to control $\eta_0$.
Continuity closes the bootstrap without requiring $n_0$ to be small.

For completeness, higher velocity regularity is bounded separately.
The error momentum equation is
\[
 w_t=(w_x/v)_x-P_x
       +\{\bar u_x(1/v-1/\bar v)\}_x-\mathcal G_x.
\]
Testing by $-w_{xx}$, and writing $Z=\|w_x\|_2^2$, gives
\begin{equation}\label{eq:alt-high}
 Z'+c\|w_{xx}\|_2^2
 \leq C(1+\|q_x\|_2^4)Z
      +C(\|q_x\|_2^2+\|q\|_2^2)+C\sqrt Z\,r(t).
\end{equation}
The only potentially large coefficient comes from
\[
 \left|\int q_xv^{-2}w_xw_{xx}\dd\right|
 \leq\epsilon\|w_{xx}\|_2^2
                +C_\epsilon\|q_x\|_2^4\|w_x\|_2^2.
\]
It does not need to be absorbed. The already established
$\int_0^T Z\,dt\leq Cn_T^2$ and $\sup\|q_x\|_2\leq Cn_T$
allow direct time integration of \eqref{eq:alt-high}. A quadratic
inequality for $\sqrt{\sup Z}$ yields
\begin{equation}\label{eq:alt-high-bound}
 \sup_{[0,T]}Z+\int_0^T\|w_{xx}\|_2^2\,dt
       \leq C\{Z(0)+n_T^6+D_T^2\}.
\end{equation}
There is no exponential in the elapsed time and no smallness requirement
on $Z(0)$. These bounds also justify continuation and approximation.

If $T=\infty$, use the bounded pairing $I=\int\Xi q\dd$. It obeys
\[
 I'=-\int Pq\dd-\int\mathcal Hq\dd
       -\|\eta\|_2^2-\int\eta B_x\dd+\int\eta\mathcal F\dd.
\]
Young's inequality and the previous bounds give
$\int_0^\infty\|\eta\|_2^2dt<\infty$, hence also
$\int_0^\infty\|w\|_2^2dt<\infty$ because $w=\eta+B_x$.
Thus $F$ and $G$ are nonnegative, time-integrable functions with
integrable upper bounds on their derivatives, and both tend to zero.
Equation \eqref{eq:alt-qx} now gives $\|q_x\|_2\to0$.
Finally $Z\in L^1_t$ and the right side of \eqref{eq:alt-high} is
integrable by \eqref{eq:alt-high-bound}; therefore $Z\to0$.
This proves \eqref{eq:alt-decay}.
\end{proof}

\section{The early scalar coupling}\label{sec:early-coupling}
The early reference combines an evolving strong layer with exterior
waves. We first solve the nonlinear state-matching problem, then
couple its right state to a scalar boundary problem.

\subsection{Nonlinear matching at the strong shock}
Let
\[
 c(z)=\sqrt2\,z^{-3/2},\qquad
 H(z)=\int_1^z c(r)\,\mathrm dr
     =2\sqrt2(1-z^{-1/2}),\qquad
 u_-=s_R(R-1).
\]
Take an incident parameter triple $\vartheta=(l,w,a)$ near
$\vartheta_0=(R,u_-,0)$. Here $(l,w)$ is the left state and
$a=u+H(v)$ is a prescribed right-side characteristic coordinate.
For $m<l$ define
\[
 f(l,m)=\sqrt{(l-m)(p(m)-p(l))},\qquad
 \mathcal F(m;\vartheta)=w-f(l,m)+H(m)-a .
\]
\begin{lemma}[Exact nonlinear matching and its slow modulation]\label{lem:slow-strong-core}
For each fixed $R>1$ there is a neighborhood of $\vartheta_0$ on which
$\mathcal F(m;\vartheta)=0$ determines a unique smooth $m=m(\vartheta)$ near $1$.
Set
\[
 n(\vartheta)=a-H(m(\vartheta)),\qquad
 \sigma(\vartheta)=-
 \sqrt{\frac{p(m(\vartheta))-p(l)}{l-m(\vartheta)}} .
\]
The states $(l,w)$ and $(m,n)$ satisfy the full nonlinear Rankine--Hugoniot conditions for a Lax 1-shock. Let $(\widehat V,\widehat U)(\xi;\vartheta)$ be the corresponding viscous profile, centered at its volume midpoint.

Suppose a prescribed $C^1$ signal remains in this neighborhood and obeys
\begin{equation}\label{eq:slow-signal}
 |\vartheta(t)-\vartheta_0|\leq A_R\delta e^{-\kappa\delta t},
 \qquad
 |\dot\vartheta(t)|\leq A_R\delta^2e^{-\kappa\delta t}.
\end{equation}
Choose $X'(t)=\sigma(\vartheta(t))$ and put
$V^{\rm c}(x,t)=\widehat V(x-X(t);\vartheta(t))$,
$U^{\rm c}(x,t)=\widehat U(x-X(t);\vartheta(t))$.
Then, exactly,
\begin{align}
 V^{\rm c}_t-U^{\rm c}_x
   &=\partial_\vartheta\widehat V\cdot\dot\vartheta=:f_{\rm c},
       \label{eq:core-mass-residual}\\
 U^{\rm c}_t+p(V^{\rm c})_x-
       (U^{\rm c}_x/V^{\rm c})_x
   &=\partial_\vartheta\widehat U\cdot\dot\vartheta=:g_{\rm c}.
       \label{eq:core-momentum-residual}
\end{align}
For every fixed $L\geq1$ there is a constant depending on $R,L,A_R,\kappa$, but not $\delta$, such that
\begin{equation}\label{eq:core-small-budget}
 \int_0^\infty
   \big(\norm{f_{\rm c}}_{H^1(|x-X(t)|<L)}
             +\norm{g_{\rm c}}_{H^1(|x-X(t)|<L)}\big)\,\mathrm dt
       \leq C_{R,L}\delta .
\end{equation}
Moreover,
\begin{equation}\label{eq:core-reference-expansion}
 \int_0^\infty
 \left\|\left(\frac{V^{\rm c}_t}{V^{\rm c}}\right)_+\right\|_\infty
 \,\mathrm dt\leq C_R\delta,\qquad
 \sup_{t\geq0}|X(t)-X(0)+s_Rt|\leq C_R .
\end{equation}
\end{lemma}
\begin{proof}
Writing $\lambda=\sqrt{(p(m)-p(l))/(l-m)}$ gives
\[
 f_m=-\frac{\lambda^2+c(m)^2}{2\lambda},\qquad
 \mathcal F_m=\frac{(c(m)+\lambda)^2}{2\lambda}>0 .
\]
The implicit function theorem applies at $(m,\vartheta)=(1,\vartheta_0)$.
The definitions of $n,\sigma$ give
$n-w=\sigma(l-m)$ and $\sigma^2(l-m)=p(m)-p(l)$, which verify both jump conditions without a pressure expansion. The Lax inequalities persist in a smaller neighborhood.

The scalar traveling-wave ODE and midpoint normalization give a smoothly parameterized family. On a sufficiently small fixed parameter neighborhood the end volumes stay bounded away from zero, the shock amplitude stays bounded away from zero, and both end equilibria of the profile ODE remain hyperbolic. The profile's parameter derivatives and their first spatial derivatives are therefore uniformly bounded on fixed cores; the parameter derivatives themselves are also bounded on the whole line. The latter statement follows from the exponential end expansions: differentiating a tail exponent produces a bounded factor of the form $|\xi|e^{-c_R|\xi|}$.

The chain rule and the exact frozen-profile equations give
\eqref{eq:core-mass-residual}--\eqref{eq:core-momentum-residual}. Their only remaining terms contain $\dot\vartheta$, so time integration of \eqref{eq:slow-signal} proves \eqref{eq:core-small-budget}.
Since $\sigma<0$ and $\widehat V_\xi<0$,
\[
 V^{\rm c}_t=-\sigma\widehat V_\xi+
                   \partial_\vartheta\widehat V\cdot\dot\vartheta,
 \qquad -\sigma\widehat V_\xi\leq0 .
\]
Uniform profile bounds imply
$\|(V^{\rm c}_t/V^{\rm c})_+\|_\infty\leq C_R|\dot\vartheta|$,
proving its integrated bound. Finally
$|\sigma(\vartheta)+s_R|\leq C_R|\vartheta-\vartheta_0|$;
its time integral is bounded independently of $\delta$.
\end{proof}

The incident weak tail $b_\delta(-d_0-(s_R+s_\delta)t)$ has
amplitude $O(\delta e^{-c\delta t})$ and time derivative
$O(\delta^2e^{-c\delta t})$, as in \eqref{eq:slow-signal}.
The local modulation estimate allows a bounded strong-profile
displacement with an $O_R(\delta)$ accumulated positive expansion.
Since the end states vary, the defects must be matched to exterior
fields before whole-line antiderivative estimates are applied.

The following cancellation determines the terminal phase of the
prescribed early strong layer. Put
\[
 c=\sqrt2,\qquad c_L=\sqrt2 R^{-3/2},\qquad s=s_R,
 \qquad b_\pm(t)=b_\delta(-d_0-(s\pm c_L)t),
\]
so $0<c_L<s<c$. Prescribe
\[
 \mathfrak a_1=\frac{1-c/c_L}{2}b_-,\qquad
 \mathfrak a_2=\frac{1+c/c_L}{2}b_+,\qquad
 l=R+\mathfrak a_1+\mathfrak a_2,\quad w=u_-+c_L(\mathfrak a_1-\mathfrak a_2),\quad a=0.
\]
Use the full nonlinear matching of Lemma~\ref{lem:slow-strong-core} and let $X'=\sigma(l,w,0)$. For sufficiently small $\delta$ depending on $R$, Taylor's formula for that smooth matching map gives
\begin{align}
 m-1&=\frac{(s-c_L)^2\mathfrak a_1+(s+c_L)^2\mathfrak a_2}{(s+c)^2}
        +O_R\big(\delta^2e^{-\kappa_R\delta t}\big),\notag\\
 \sigma+s&=K_R\{(s+c_L)b_+-(s-c_L)b_-\}
        +O_R\big(\delta^2e^{-\kappa_R\delta t}\big),\label{eq:core-phase-cancel}\\
 K_R&=\frac{c^2-c_L^2}{2c_L(s+c)(R-1)}.\notag
\end{align}
The bounds are uniform for $d_0\geq0$. To verify the first line, differentiate
$\mathcal F=0$ at $(m,l,w,a)=(1,R,u_-,0)$ and use
$f_l=(s^2+c_L^2)/(2s)$ and
$\mathcal F_m=(s+c)^2/(2s)$.
The linearization of $n-w=\sigma(l-m)$ then gives
\[
 (R-1)(\sigma+s)
  =(s-c_L)\mathfrak a_1+(s+c_L)\mathfrak a_2-(s+c)(m-1)+O_R(|\mathfrak a_1|^2+|\mathfrak a_2|^2),
\]
which proves \eqref{eq:core-phase-cancel}.
The two leading time integrals cancel exactly, since
\[
 \int_0^\infty(s\pm c_L)b_\delta(-d_0-(s\pm c_L)t)\,\mathrm dt
    =\int_{-\infty}^{-d_0}b_\delta(y)\,\mathrm dy .
\]
It follows for this prescribed nonlinear core that
\begin{equation}\label{eq:small-terminal-core-phase}
 \left|\lim_{t\to\infty}\{X(t)-X(0)+st\}\right|\leq C_R\delta,
 \qquad
 |X(t)-X(0)+st|\leq C_R\delta+C_Re^{-\kappa_R\delta t}.
\end{equation}
Both incident characteristic components enter this cancellation.
The closed exterior coupling below preserves the resulting
$O_R(\delta)$ terminal-phase bound.

\subsection{A mass-exact scalar lift}
We use a scalar equation whose stationary traveling profile agrees
with the exact weak Navier--Stokes shock.

Fix $s=s_\delta$ and set
\begin{equation}\label{eq:scalar-lift-flux}
 \begin{gathered}
 \nu(z)=\frac1{2z},\qquad
 A_\delta(z)=\frac{s^2(z-1)+p(z)-p(1)}{2s},\\
 F_\delta(z)=s(z-1)-A_\delta(z)
 =\frac{s}{2}(z-1)+\frac{p(1)-p(z)}{2s}.
 \end{gathered}
\end{equation}
In this subsection $F_\delta$ is a scalar flux, not the primitive of a mass defect. In particular
$F_\delta'(z)=(s^2-p'(z))/(2s)>0$.

\begin{lemma}[Mass-exact lift and its full nonlinear residual]\label{lem:scalar-lift}
Let $a(x,t)>0$ be a smooth solution of the scalar equation
\begin{equation}\label{eq:scalar-exterior}
 a_t+F_\delta(a)_x=(\nu(a)a_x)_x .
\end{equation}
Define
\[
 r=\nu(a)a_x+A_\delta(a),\qquad
 b=-s(a-1)+r=-F_\delta(a)+\nu(a)a_x.
\]
Then
\begin{align}
 a_t-b_x&=0,\label{eq:scalar-lift-mass}\\
 b_t+p(a)_x-(b_x/a)_x
 &=r_t+s r_x-(r_x/a)_x\notag\\
 &=-(\nu(a)r_x)_x+A_\delta'(a)r_x
 =:g_{\rm w}.\label{eq:scalar-lift-residual}
\end{align}
These are exact identities, with no pressure expansion. The original weak viscous shock
$a=1+b_\delta(x-st-a_2)$ solves \eqref{eq:scalar-exterior} and has $r=0$; its lift is exactly its Navier--Stokes velocity.
\end{lemma}
\begin{proof}
The definition of $b$ gives \eqref{eq:scalar-lift-mass}. Equivalently,
$(\partial_t+s\partial_x)a=r_x$. Also
\[
 2sr=s^2(a-1)+p(a)-p(1)+s(\log a)_x.
\]
Substitute $b=-s(a-1)+r$ into the momentum residual and use these two identities. All the remaining terms combine into
$r_t+sr_x-(r_x/a)_x$. Since
\[
 (\partial_t+s\partial_x)r
   =\nu(a)r_{xx}+(\nu'(a)a_x+A_\delta'(a))r_x
\]
and $a^{-1}=2\nu(a)$, this is precisely the last expression in
\eqref{eq:scalar-lift-residual}. Finally the weak-profile ODE is
$\nu(a)a_x+A_\delta(a)=0$, which verifies both assertions about the stationary profile in its moving frame.
\end{proof}

The cancellation in \eqref{eq:scalar-lift-residual} matters on the longer weak-wave time scale. Introduce
\[
 Z=\delta(x-st),\qquad \tau=\delta^2t,\qquad a=1+\delta B(Z,\tau),
 \qquad
 a_\delta(B)=\delta^{-2}A_\delta(1+\delta B).
\]
For $B$ in any fixed bounded interval and $\delta$ sufficiently small,
$a_\delta$ and any fixed number of its derivatives are uniformly bounded.
Indeed $A_\delta(1)=A_\delta(1+\delta)=0$ and
$A_\delta'(1)=O(\delta)$, so Taylor's formula gives this assertion, including for bounded $B$ outside $[0,1]$. Put
\[
 \mathcal{R}=\nu(1+\delta B)B_Z+a_\delta(B).
\]
Equation \eqref{eq:scalar-exterior} is exactly
\begin{equation}\label{eq:rescaled-scalar}
 B_\tau=\mathcal{R}_Z.
\end{equation}
Moreover $r=\delta^2\mathcal{R}$ and
\begin{equation}\label{eq:scalar-lift-scale}
 g_{\rm w}=\delta^4\left[
   -\partial_Z\{\nu(1+\delta B)\mathcal{R}_Z\}
             +a_\delta'(B)\mathcal{R}_Z\right].
\end{equation}
Thus a controlled slowly varying scalar evolution has a pointwise momentum residual of order $\delta^4$, not merely $\delta^3$. For example, if the bracket is bounded in $L^2_Z$ uniformly for $0\leq\tau\leq\tau_0$, then
\[
 \int_0^{\tau_0/\delta^2}\|g_{\rm w}(t)\|_{L^2_x}\,\mathrm dt
       \leq C\tau_0\delta^{3/2}.
\]
To apply Proposition~\ref{prop:two-defect-validation}, we also
need the mean and the antiderivative of this residual.

In fact, there is a conservation constraint. If $r,r_x$ decay at both ends and the integrations are justified, then
\begin{equation}\label{eq:scalar-lift-momentum-defect}
 \int_{\mathbb R}g_{\rm w}\,\mathrm dx
    =\frac{\mathrm d}{\mathrm dt}\int_{\mathbb R}r\,\mathrm dx
    =-\int_{\mathbb R}A_\delta''(a)a_xr\,\mathrm dx .
\end{equation}
The mean is generally nonzero. We therefore include a conservation
correction when using this lift in a whole-line reference; its
construction is given in Section~\ref{sec:weak-exterior}.

\subsection{The nonlinear Robin boundary condition}
We couple the scalar exterior to the strong shock by a Robin
condition. It enforces the nonlinear jump relations and leaves one
scalar boundary condition for the parabolic problem.

Keep \(R>1\) fixed and write \(w_L(t)\) for the prescribed left velocity.
Suppose, with constants independent of sufficiently small \(\delta>0\),
\begin{equation}\label{eq:robin-left-data}
 |l-R|+|w_L-u_-|\leq C_R\delta e^{-k_R\delta t},
 \qquad |l'|+|w_L'|\leq C_R\delta^2e^{-k_R\delta t}.
\end{equation}
Use \(f(l,m)\) from Lemma~\ref{lem:slow-strong-core}, and now regard
\[
 \sigma(l,m)=-\sqrt{\frac{p(m)-p(l)}{l-m}}
\]
as a function of two volumes. Set
\[
 \mathcal{B}(a;l,w_L)=F_\delta(a)+w_L-f(l,a).
\]
In the moving coordinate \(y=x-X(t)>0\), consider
\begin{align}
 a_t+\beta a_y&=(\nu(a)a_y)_y,\qquad
 \beta(y,t)=F_\delta'(a(y,t))-\sigma(l(t),m(t)),
       \label{eq:robin-scalar}\\
 \nu(m)a_y(0,t)&=\mathcal{B}(m;l,w_L),\qquad
 m(t)=a(0,t),\qquad X'=\sigma(l,m).
       \label{eq:robin-boundary}
\end{align}
Here \(a_t\) always means differentiation at fixed \(y\).
Returning to the physical coordinate and taking the scalar lift gives
\[
 b(X(t),t)=-F_\delta(m)+\nu(m)a_y(0,t)
           =w_L-f(l,m).
\]
Consequently the volumes and velocities at the interface satisfy both
nonlinear Rankine--Hugoniot conditions exactly.

Here are uniform a priori estimates for this auxiliary boundary problem.
They apply on every classical existence interval. In particular their
right sides do not depend on the length of that interval.
\begin{proposition}[Boundary variation and viscous mismatch]\label{prop:robin-trace}
Let smooth compatible initial data tend to \(1+\delta\) as \(y\to\infty\),
and suppose
\[
 \|a_0-1\|_\infty+\|a_0'\|_1+\|a_0''\|_1+
                     \|a_0'\|_\infty\leq C_R\delta.
\]
Consider a classical solution of
\eqref{eq:robin-scalar}--\eqref{eq:robin-boundary}, with the derivatives
decaying at infinity so that the integrations below are justified.
For \(\delta\) sufficiently small depending on \(R\) and these data
constants, there are positive \(\kappa,\eta,d,C\), independent of
\(\delta\) and the existence time, with the following properties.

The equation \(\mathcal{B}(m_e;l,w_L)=0\) defines a smooth root near \(1\),
and
\begin{align}
 |m_e-1|&\leq C\delta e^{-k_R\delta t},&
 |m_e'|&\leq C\delta^2e^{-k_R\delta t},\label{eq:robin-root}\\
 \|a(t)-1\|_\infty+\operatorname{TV}_y a(t)
                  +\|a_y(t)\|_\infty&\leq C\delta .
                         \label{eq:robin-amplitude-bv}
\end{align}
Put
\[
 I(t)=\int_0^\infty e^{-\kappa y}|a_t(y,t)|\,\mathrm dy.
\]
In the sense of integrated differential inequalities,
\begin{equation}\label{eq:robin-kato}
 I'(t)+\eta I(t)+d|m'(t)|
       \leq C\bigl(|l'(t)|+|w_L'(t)|\bigr).
\end{equation}
In particular
\begin{align}
 I(t)+|m(t)-m_e(t)|
    &\leq C\delta e^{-\eta t}
                 +C\delta^2e^{-k_R\delta t},\label{eq:robin-fast-slow}\\
 \int_0^T\bigl(|m'|+|m-m_e|\bigr)\,\mathrm dt
    &\leq C\delta
       \quad\hbox{on every existence interval }[0,T].
       \label{eq:robin-integrated}
\end{align}
Decreasing \(\eta\) if necessary does not change these statements.
\end{proposition}
\begin{proof}
Write \(\lambda=-\sigma>0\). Direct differentiation gives
\[
 f_m=-\frac{\lambda^2+c(m)^2}{2\lambda},\qquad
 D(l,m):=\sigma-f_m
       =\frac{c(m)^2-\lambda^2}{2\lambda}
       =(l-m)\sigma_m>0.
\]
For fixed \(R>1\), throughout a sufficiently small neighborhood of
\((l,m)=(R,1)\), both \(D\) and \(\beta\) have strictly positive lower
bounds, while all the coefficient derivatives used below are bounded.
Also \(\mathcal{B}_a=F_\delta'-f_m>0\).
The implicit function theorem proves \eqref{eq:robin-root}.
The parabolic maximum principle gives an invariant band
\(1-C\delta\leq a\leq1+C\delta\). At the left boundary, a value above
both this band and \(m_e\) would have \(a_y>0\) by the Robin condition,
which is incompatible with a boundary maximum. A boundary minimum
is treated in the same way. Enlarge \(C\) once to include the initial
and far-field values. This also justifies the coefficient neighborhood.

There is a useful total-variation estimate that requires no prior
estimate for \(m'\). Let \(r=a_y\) and \(Z=a_t\). Differentiating in
space gives
\[
 r_t=(\nu(a)r)_{yy}-(\beta r)_y,\qquad
 (\nu(a)r)_y-\beta r=Z.
\]
The scalar Kato inequality, first with smooth approximations to
the absolute value and spatial cutoffs, yields
\[
 \frac{\mathrm d}{\mathrm dt}\int_0^\infty |r|\,\mathrm dy
      \leq-\operatorname{sgn}(r(0,t))m'(t).
\]
Since \(\operatorname{sgn}r(0,t)=\operatorname{sgn}(m-m_e)\),
it follows that
\begin{equation}\label{eq:robin-bv-boundary}
 \operatorname{TV}_y a(t)+|m(t)-m_e(t)|
 \leq\operatorname{TV}_y a_0+|m(0)-m_e(0)|
                          +\int_0^t|m_e'(\tau)|\,\mathrm d\tau.
\end{equation}
At times where the boundary difference vanishes, the same conclusion
follows by regularization; it is an integrated inequality. This proves
the amplitude and variation parts of \eqref{eq:robin-amplitude-bv}.

For completeness a gradient bound can be obtained without assuming a
second-derivative estimate. Set \(h=\log a\), \(q=h_y\), and
\(\widetilde\nu(h)=1/(2e^h)\). Then
\[
 h_t+\beta q=\widetilde\nu q_y,\qquad
 q_t+(\beta-\widetilde\nu_h q)q_y-\widetilde\nu q_{yy}
                   =-\beta_h q^2,
 \qquad \beta_h=e^hF_\delta''(e^h).
\]
In spatial differentiation, \(\sigma(l,m)\) is independent of \(y\).
Choose \(L=2K\delta\), where \(|h|\leq K\delta\), and put
\(P=q^2j(h)\), \(j(h)=(L^2-h^2)^{-1}\).
At an interior spatial maximum of \(P\), the operator
\(\mathcal{L}=\partial_t+(\beta-\widetilde\nu_hq)\partial_y
                         -\widetilde\nu\partial_{yy}\) gives
\[
 \mathcal{L}P
 =-2j\beta_hq^3+
 \left(\frac{3\widetilde\nu(j')^2}{2j}
                 -\widetilde\nu j''-\widetilde\nu_hj'\right)q^4.
\]
Because \(\widetilde\nu_h=-\widetilde\nu\), the coefficient of \(q^4\)
divided by \(j\widetilde\nu\) is
\[
 -\frac2{L^2-h^2}
 -\frac{2h^2}{(L^2-h^2)^2}
 +\frac{2h}{L^2-h^2}\leq-\frac{c}{\delta^2}
\]
for small \(\delta\). Thus a new interior maximum with
\(|q|>C\delta^2\) is impossible. Initially \(|q|\leq C\delta\);
at \(y=0\), \(q=2\mathcal{B}(m;l,w_L)=O(\delta)\).
The ratio of the maximum and minimum values of \(j\) on the amplitude
band is bounded. The maximum principle with cutoffs therefore gives
\(\|q\|_\infty\leq C\delta\), proving the remaining gradient bound.

Next differentiate \eqref{eq:robin-scalar} in time in its conservative
form. The exact result and its differentiated boundary condition are
\begin{align*}
 Z_t&=(\nu(a)Z)_{yy}-(\beta Z)_y+\sigma' a_y,\\
 \sigma'&=\sigma_l l'+\sigma_m Z(0,t),\\
 (\nu(a)Z)_y(0,t)&=\mathcal{B}_a Z(0,t)
                          +\mathcal{B}_l l'+w_L'.
\end{align*}
In particular the derivative of the diffusivity is retained in
\((\nu Z)_{yy}\). Applying the Kato inequality with weight
\(\chi=e^{-\kappa y}\), and integrating twice in its diffusion term,
gives
\begin{align*}
 I'&+\int_0^\infty
               (\kappa\beta-\kappa^2\nu)\chi|Z|\,\mathrm dy
       +(D+\kappa\nu(m))|Z(0,t)|\\
 &\leq |\mathcal{B}_l l'+w_L'|
      +\bigl(|\sigma_l||l'|+|\sigma_m||Z(0,t)|\bigr)
                            \int_0^\infty\chi|a_y|\,\mathrm dy .
\end{align*}
There is no derivative of \(\nu\) or \(\beta\) in the interior
coefficient: the conservative form is essential here.
Choose a fixed positive \(\kappa\) small enough that
\(\kappa\beta-\kappa^2\nu\geq\eta>0\).
By \eqref{eq:robin-bv-boundary}, the coefficient of \(|Z(0,t)|\)
on the right is \(O(\delta)\); absorb it in the fixed positive \(D\).
This proves \eqref{eq:robin-kato}. The initial assumptions and the
equation give \(I(0)\leq C\delta\). Integration and convolution with
\(e^{-\eta t}\) now give the stated bound for \(I\) and
\(\int|m'|\), taking \(k_R\delta<\eta/2\).

Finally put \(J=\nu(a)a_y\). At every time, the scalar equation is
the first-order spatial identity
\[
 J_y-\frac{\beta}{\nu(a)}J=Z.
\]
The bounded, decaying solution satisfies
\[
 J(0,t)=-\int_0^\infty
   \exp\!\left(-\int_0^y\frac{\beta(z,t)}{\nu(a(z,t))}\,\mathrm dz\right)
                                 Z(y,t)\,\mathrm dy .
\]
Choose the preceding \(\kappa\) also below
\(\inf\beta/\nu\). Then \(|J(0,t)|\leq I(t)\).
The boundary condition and \(\mathcal{B}_a\geq c_R>0\) imply
\(|m-m_e|\leq C I(t)\). This proves both remaining assertions.
\end{proof}

Proposition~\ref{prop:robin-existence} uses the positive volume,
gradient, and boundary-variation estimates to continue this auxiliary
problem globally. Its proof is given in Appendix~\ref{app:scalar-boundary}.

The boundary estimate also controls the phase. Let \(m_H\) solve
\[
 w_L-f(l,m_H)+H(m_H)=0.
\]
Since
\[
 F_\delta'(z)-H'(z)=\frac{(s_\delta-c(z))^2}{2s_\delta},
 \qquad F_\delta(1)=H(1)=0,
\]
the root estimates give
\[
 |m_e-m_H|\leq C\delta^3e^{-k_R\delta t},\qquad
 \int_0^T|m-m_H|\,\mathrm dt\leq C\delta .
\]
Hence the viscous boundary correction changes the accumulated strong
speed by at most \(C_R\delta\). For the two prescribed incident
components used in \eqref{eq:core-phase-cancel}, if the construction
is continued for all time, its terminal phase satisfies
\[
 \left|\lim_{t\to\infty}\{X(t)-X(0)+s_Rt\}\right|\leq C_R\delta .
\]
Moreover \(\int_0^T(|l'|+|w_L'|+|m'|)\,\mathrm dt\leq C_R\delta\);
the same chain-rule proof as in Lemma~\ref{lem:slow-strong-core}
therefore gives an \(O_R(\delta)\) local core-residual budget and an
\(O_R(\delta)\) accumulated positive reference strain.
These local modulation bounds will enter the smoothing estimate
in Section~\ref{sec:early-reference}.

\subsection{The left exterior and the moving interface}
The left signal in the Robin problem can be obtained from explicit
exterior fields and evaluated at the moving interface itself.
This avoids moving an exterior field by hand and thereby creating
an artificial mass defect.

Put \(c=\sqrt2\), \(c_L=\sqrt2R^{-3/2}\),
\(\alpha=(1-c/c_L)/2\), and \(\beta_L=(1+c/c_L)/2\).
Define, initially on the whole line,
\begin{align*}
 V_L(x,t)&=R+\alpha b_\delta(x+c_Lt-a_2)
                     +\beta_L b_\delta(x-c_Lt-a_2),\\
 U_L(x,t)&=u_-+c_L\{\alpha b_\delta(x+c_Lt-a_2)
                     -\beta_L b_\delta(x-c_Lt-a_2)\}.
\end{align*}
Only their restrictions to \(x<X(t)\) are used. Exactly,
\begin{equation}\label{eq:left-acoustic-defects}
 (V_L)_t=(U_L)_x,\qquad
 (U_L)_t+p(V_L)_x-\{(U_L)_x/V_L\}_x
                                      =\partial_x\mathcal{R}_L,
\end{equation}
where the full nonlinear pressure remainder is
\[
 \mathcal{R}_L=p(V_L)-p(R)-p'(R)(V_L-R)-(U_L)_x/V_L.
\]
The adjective acoustic describes the choice of reference fields;
their discrepancy from the nonlinear equation is the exact
displayed residual.

In \eqref{eq:robin-scalar}--\eqref{eq:robin-boundary}, now take
\[
 l(t)=V_L(X(t),t),\qquad w_L(t)=U_L(X(t),t),\qquad X(0)=a_1.
\]
The unknown interface still obeys \(X'=\sigma(l,m)\).
\begin{corollary}[A closed auxiliary coupling and its interface budgets]
\label{cor:closed-robin}
On every classical existence interval of this coupled auxiliary
problem, for the initial data of Proposition~\ref{prop:robin-trace}
and \(d_0=a_2-a_1\geq0\), the following bounds are uniform for small
\(\delta\):
\begin{align}
 |l-R|+|w_L-u_-|&\leq C_R\delta e^{-k_R\delta(d_0+t)},\notag\\
 |l'|+|w_L'|&\leq C_R\delta^2e^{-k_R\delta(d_0+t)},\notag\\
 \sup_t|X(t)-a_1+s_Rt|&\leq C_R,\label{eq:closed-robin-phase}\\
 \int\|\mathcal{R}_L(t)\|_{H^2(-\infty,X(t))}\,\mathrm dt
       &\leq C_R\sqrt\delta,\label{eq:left-residual-budget}\\
 \int\|((V_L)_t/V_L)_+\|_{L^\infty(x<X(t))}\,\mathrm dt
       &\leq C_R\delta.\label{eq:left-expansion-budget}
\end{align}
If the auxiliary construction is continued for all time, its
terminal phase satisfies
\[
 \left|\lim_{t\to\infty}(X(t)-a_1+s_Rt)\right|\leq C_R\delta.
\]
All integrals over finite existence intervals have the same bounds.
\end{corollary}
\begin{proof}
The global bounds on \(b_\delta\) first give
\(|l-R|+|w_L-u_-|\leq C_R\delta\), at any interface location.
The Robin maximum principle preserves \(|a-1|\leq C_R\delta\).
Thus \(X'=-s_R+O_R(\delta)\); for small \(\delta\),
\[
 X'(t)+c_L\leq-\tfrac12(s_R-c_L)<0.
\]
Apply the exponential left-tail bound for \(b_\delta\) at
\(X(t)\pm c_Lt-a_2\). It gives the first assertion. Its derivative
uses only \(X'\), not \(X''\), and gives the second assertion.
Proposition~\ref{prop:robin-trace} therefore applies, with its
forcing bounds now deduced from the coupling. Its root estimate
and \eqref{eq:robin-fast-slow} show that
\(\int(|l-R|+|m-1|)\,\mathrm dt\leq C_R\).
Integrate
\(|\sigma(l,m)+s_R|\leq C_R(|l-R|+|m-1|)\) to get
\eqref{eq:closed-robin-phase}.

On \(x<X(t)\), the same tail estimates give, for \(j=0,1,2\),
\[
 \|\partial_x^j\mathcal{R}_L(t)\|_{L^2(-\infty,X(t))}
       \leq C_R\delta^{j+3/2}e^{-k_R\delta(d_0+t)}.
\]
The pressure remainder is quadratic in \(V_L-R\), while
\((U_L)_x\) is of order \(\delta^2\); every spatial derivative
adds a factor \(\delta\). Integration in space over a tail of
width \(O(\delta^{-1})\), and then in time, proves
\eqref{eq:left-residual-budget}.
The pointwise bound for \((V_L)_t\) is
\(C_R\delta^2e^{-k_R\delta(d_0+t)}\), proving
\eqref{eq:left-expansion-budget}.

For the terminal phase, compare the actual left traces with their
values on \(x=a_1-s_Rt\). Their difference is bounded by
\[
 C_R\delta^2e^{-k_R\delta(d_0+t)}
                         |X(t)-a_1+s_Rt|.
\]
Its time integral is \(O_R(\delta)\).
The viscous boundary mismatch contributes another \(O_R(\delta)\)
to the accumulated speed, by \eqref{eq:robin-integrated} and the
comparison with \(m_H\).
The remaining straight-path nonlinear matching is precisely the
one whose leading phase terms cancel in
\eqref{eq:core-phase-cancel}. This proves the asserted limit.
\end{proof}

There is also a precise interface conservation statement.
Let \(V_R(x,t)=a(x-X(t),t)\) for \(x>X(t)\), and let \(U_R\) be
its mass-exact scalar lift. Define \(V_{\rm pw},U_{\rm pw}\) by
using \(V_L,U_L\) to the left and \(V_R,U_R\) to the right.
Then
\begin{equation}\label{eq:piecewise-mass-exact}
 (V_{\rm pw})_t-(U_{\rm pw})_x=0
                  \quad\hbox{in distributions}.
\end{equation}
Indeed each exterior is mass exact, and the jump contribution is
\(-X'[V]-[U]=0\) by the Robin matching.
The viscous layer will be inserted by the profile-kernel smoothing.

Define the piecewise regular stress
\[
 D_{\rm pw}=
 \begin{cases}(U_L)_x/V_L,&x<X(t),\\
               (U_R)_x/V_R,&x>X(t).
 \end{cases}
\]
This definition does not differentiate the velocity jump.
The interface measure in
\((U_{\rm pw})_t+\partial_x\{p(V_{\rm pw})-D_{\rm pw}\}\)
is \(-[D_{\rm pw}]\delta_{X(t)}\); the inviscid jump terms cancel.
Its coefficient has the rigorous bound
\begin{equation}\label{eq:interface-stress-budget}
 \int|[D_{\rm pw}](t)|\,\mathrm dt\leq C_R\delta.
\end{equation}
To see this, on the right the scalar mass equation gives
\[
 (U_R)_x(X(t)+,t)=m'(t)-\sigma(l,m)a_y(0,t).
\]
Both terms have \(L^1_t\) norm \(O_R(\delta)\), by
\eqref{eq:robin-integrated} and \(|\nu(m)a_y(0,t)|\leq I(t)\).
The left stress has the same bound from its explicit tail.
The smoothing in Section~\ref{sec:early-reference} includes this
interface measure in the momentum residual.

\section{Construction and estimates of the early reference}\label{sec:early-reference}
The scalar solution is global by Proposition~\ref{prop:robin-existence}.
We now smooth the piecewise exterior, repair its conserved excesses,
and compare it with the initial composite and the exact solution.

\subsection{Energy estimate for the scalar lift defect}
The Robin estimates also control the scalar lift's interior defect
on the early interaction interval. Let
\[
 r=\nu(a)a_y+A_\delta(a),\qquad r_b(t)=r(0,t).
\]
The exact moving-coordinate equations are
\begin{equation}\label{eq:early-r-equation}
 r_t-(\nu(a)r_y)_y+\beta r_y=0,\qquad
 r_b=s_\delta(m-1)+w_L-f(l,m).
\end{equation}
The phase comparison and Robin mismatch bounds imply
\[
 |r_b(t)|\leq C_R\delta e^{-\eta t}
                   +C_R\delta^2e^{-k_R\delta t},\qquad
 \int(|r_b|+|r_b'|)\,\mathrm dt\leq C_R\delta.
\]
For the variation estimate only the chain rule and
\(\int(|l'|+|w_L'|+|m'|)\leq C_R\delta\) are needed.

\begin{lemma}[Energy of the early scalar defect]\label{lem:early-r-energy}
Suppose additionally \(\|r(0)\|_{L^2(0,\infty)}\leq C_R\delta\).
For each fixed \(C_0\), on every classical interval with
\(\delta^2T\leq C_0\),
\begin{equation}\label{eq:early-r-energy}
 \sup_{t\leq T}\|r(t)\|_2+
       \left(\int_0^T\|r_y\|_2^2\,\mathrm dt\right)^{1/2}
       \leq C_{R,C_0}\delta .
\end{equation}
Consequently, with \(J_r=-\nu(a)r_y+A_\delta'(a)r\),
\[
 \int_0^T\|J_r(t)\|_2\,\mathrm dt
       \leq C_{R,C_0}(\delta\sqrt T+\delta^2T).
\]
\end{lemma}
\begin{proof}
Subtract \(r_b(t)e^{-y}\) and call the result \(h\), so \(h(0,t)=0\).
Its equation has a source of \(L^2_y\) norm at most
\(C_R(|r_b'|+|r_b|)\), because \(\nu,\beta,\nu_y\) are bounded.
Multiplication by \(h\) gives
\[
 \tfrac12\frac{\mathrm d}{\mathrm dt}\|h\|_2^2
       +c_R\|h_y\|_2^2
 \leq \tfrac12\int\beta_yh^2
                   +C_R\|h\|_2(|r_b'|+|r_b|).
\]
Now \(\beta_y=F_\delta''(a)a_y\) and
\(\operatorname{TV}a\leq C_R\delta\).
The half-line Sobolev inequality yields
\[
 \left|\int\beta_yh^2\right|
       \leq C_R\delta\|h\|_\infty^2
       \leq\varepsilon\|h_y\|_2^2+C_{R,\varepsilon}\delta^2\|h\|_2^2.
\]
An integrating factor for \(\|h\|_2\), and then the integrated
energy inequality, prove \eqref{eq:early-r-energy}. The factor
is \(e^{C_R\delta^2T}\), which is bounded in the stated range.
Also \(\int r_b^2\leq\sup|r_b|\int|r_b|\leq C_R\delta^2\).
Finally \(A_\delta'(a)=O_R(\delta)\), so Cauchy--Schwarz in time
gives the asserted \(J_r\) bound.
\end{proof}

For example the interval
\(T=C_R\delta^{-1}|\log\delta|\) lies in this range for small
\(\delta\); its displayed flux budget tends to zero.
The initial \(r\) assumption concerns an explicitly chosen scalar
reference and holds for an exact weak profile with an
\(O(\delta)\) modification on a fixed spatial interval.

\subsection{Smoothing by the strong-profile kernel}
Equal-area centering provides a useful positive smoothing kernel.
Let \(\widehat V(\xi;l,m)\) be the strong profile in that centering,
and put
\[
 \Theta(\xi;l,m)=\frac{\widehat V(\xi;l,m)-l}{m-l},
 \qquad k(\xi;l,m)=\Theta_\xi(\xi;l,m).
\]
Then
\[
 k>0,\qquad \int k=1,\qquad \int \xi k(\xi)\,\mathrm d\xi=0.
\]
The first moment identity follows by integration by parts from
\(\int(\Theta-{\bf1}_{\xi>0})=0\).
On the fixed strong-shock parameter neighborhood these kernels
and all fixed-order spatial and parameter derivatives have uniform
exponential bounds.

There is an essential coordinate adjustment when comparing this
construction with the original midpoint-centered data.
Let \(\kappa_R\) be the fixed translation for which
\(\widehat V_{\rm area}(\xi;R,1)
       =V_{1,\rm mid}(\xi-\kappa_R)\).
The initial interface must then be
\(X_0=a_1-\kappa_R\), since
\(\widehat V_{\rm area}(x-X_0;R,1)=V_{1,\rm mid}(x-a_1)\).
The same adjustment works for the velocity.
In applying the preceding interface estimates, replace their
initial interface \(a_1\) by \(X_0\).
The effective gap \(a_2-X_0=d_0+\kappa_R\) can be negative by a
fixed amount depending on \(R\). The tail proofs remain valid after
enlarging their constants, since this only introduces a bounded
factor \(e^{C_R\delta}\).
Thus the equal-area interface represents the prescribed midpoint
profile exactly, including when the original centers coincide.

\begin{lemma}[Exact identities for smoothing with the profile kernel]
\label{lem:profile-kernel}
Let \(P,Q\) be bounded piecewise smooth functions of bounded
variation, with fixed end states, satisfying \(P_t=Q_x\) in
distributions. Let \(k(t)=k(\,\cdot;l(t),m(t))\) and define
\[
 \bar V=k*P,\qquad \bar U=k*Q.
\]
These functions are smooth in space and preserve positive volume
bounds. Define
\[
 M(x,t)=\int_{-\infty}^x\int_{-\infty}^z
                          k_t(y,t)\,\mathrm dy\,\mathrm dz.
\]
Because the integral and first moment of \(k_t\) vanish, \(M\)
is exponentially localized, and
\begin{equation}\label{eq:kernel-mass-primitive}
 \bar V_t-\bar U_x=\partial_x\mathcal F,\qquad
 \mathcal F=M*P_x,\qquad
 \|\mathcal F\|_{H^2}
       \leq C_R(|l'|+|m'|)\operatorname{TV}(P).
\end{equation}
Here \(P_x\) is a finite measure and its jump is included.
In particular the mass defect has zero spatial integral.

For any specified piecewise regular stress \(D\), write
\[
 S=Q_t+\partial_x\{p(P)-D\}.
\]
If \(J(t)=\int S\), \(\rho_t\) has integral one, and
\(\partial_xG_{\rm pw}=S-J(t)\rho_t\), then the exact momentum
identity for the smoothed reference is
\begin{align}
 \bar U_t+p(\bar V)_x-(\bar U_x/\bar V)_x
   &=\partial_x\{M*Q_x+k*G_{\rm pw}+\mathcal C\}
                                      +J(t)(k*\rho_t),\label{eq:kernel-momentum}\\
 \mathcal C&=p(k*P)-k*p(P)+k*D-\frac{k*Q_x}{k*P}.
                    \label{eq:kernel-commutator}
\end{align}
For constant left and right states on the exact strong shock
curve, jumping at \(X\), and \(D=0\), one has
\(\mathcal C=0\) identically: this smoothing inserts the exact
viscous profile.
\end{lemma}
\begin{proof}
Differentiate the convolution and use \(P_t=Q_x\).
Since \(M_{xx}=k_t\), integration by parts in the convolution gives
\(k_t*P=\partial_x(M*P_x)\).
Young's inequality for a finite measure gives
\eqref{eq:kernel-mass-primitive}. The exponential bounds for \(M\)
follow from its two vanishing moments and the parameter bounds.
The same identity with \(Q\), together with the definition of \(S\),
proves \eqref{eq:kernel-momentum} exactly.

For the last assertion \(k*P=\widehat V(x-X)\) and
\(k*Q=\widehat U(x-X)\).
Here \(k*p(P)=p(l)+[p]\Theta\),
\(k*Q_x=[U]k=-\sigma(m-l)k\), and
\([p]=-\sigma^2(m-l)\).
The once-integrated traveling-wave equation is
\[
 p(\widehat V)-p(l)+\sigma^2(\widehat V-l)
                       +\sigma\,\widehat V_\xi/\widehat V=0.
\]
Substitution gives \(\mathcal C=0\).
\end{proof}

For the coupled piecewise fields above,
\(\operatorname{TV}(P)\leq C_R\).
One also has \(\operatorname{TV}(Q)\leq C_R\):
the unweighted version of the Kato inequality for \(Z=a_t\)
gives \(\sup_t\|Z(t)\|_1\leq C_R\delta\), and on the right
\((U_R)_x=Z-\sigma a_y\).
Thus the two terms \(M*P_x,M*Q_x\) have an
\(O_R(\delta)\) time-integrated \(H^2\) budget.
The nonlinear commutator in that formula admits an estimate using
only small exterior variation and its integral near the strong core.
\begin{lemma}[Commutator bound for the strong-profile smoothing]
\label{lem:kernel-commutator}
At a fixed time let \(P_0,Q_0\) be the matched constant-state steps
at \(X\), and write \(P=P_0+e\), \(Q=Q_0+h\).
Assume \(e,h\) are locally absolutely continuous on \(\R\),
their weak derivatives \(e_x,h_x\) belong to \(L^1(\R)\),
they vanish at \(X\), and
\[
 \|e\|_\infty+\|h\|_\infty+
                 \operatorname{TV}(e)+\operatorname{TV}(h)\leq\varepsilon
\]
with \(\varepsilon\) sufficiently small. Use the regular stress
\(D=h_x/P\), with these \(L^1\) derivatives.
Thus the only singular parts of \(P_x,Q_x\) are the matched
step jumps at \(X\). For a fixed \(\gamma_R>0\),
\begin{equation}\label{eq:commutator-local-variation}
 \|\mathcal C\|_{H^2}\leq C_R
 \left\{\int e^{-\gamma_R|x-X|}(|e_x|+|h_x|)\,\mathrm dx
                 +\varepsilon\bigl(\operatorname{TV}(e)
                                      +\operatorname{TV}(h)\bigr)\right\}.
\end{equation}
\end{lemma}
\begin{proof}
Put \(V_0=k*P_0\), \(U_0=k*Q_0\), \(a=k*e\).
Absolute continuity gives \(P_x=(P_0)_x+e_x\,dx\) and
\(Q_x=(Q_0)_x+h_x\,dx\); there are no additional jump measures.
Subtract the zero frozen-profile commutator from
\eqref{eq:kernel-commutator}. The result is
\begin{align*}
 &p(V_0+a)-p(V_0)-k*\{p(P_0+e)-p(P_0)\}\\
 &\quad+k*(h_x/P)-(k*h_x)/(V_0+a)
                   +(U_0)_x\,a/\{V_0(V_0+a)\}.
\end{align*}
The linear pressure term has kernel
\(k(x-y)\{p'(V_0(x))-p'(P_0(y))\}\).
This kernel and its first two \(x\)-derivatives have an exponentially
localized bound in both distances from \(X\).
Since \(e(X)=0\), its \(H^2\) operator bound is at most
\(C_R\int e^{-\gamma_R|y-X|}|e_y|\,\mathrm dy\).

For the nonlinear pressure difference, interpolate between \(P_0\)
and \(P_0+e\) before applying the product rule.
The additional coefficients are bounded by \(C_R\varepsilon\).
The nonlocalized differences involve
\((k*e)(x)-e(y)\); express them as integrals of \(e_x\) between
the two points. The exponentially localized kernel has finite
moments, so Young's inequality bounds their \(L^2\) norms by
\(C_R\operatorname{TV}(e)\).
For the first and second derivatives, move derivatives onto \(k\)
in the convolution terms. This does not require the nonlinear
remainder itself to belong to \(L^2\): if
\[
 H(y)=p(P_0(y)+e(y))-p(P_0(y))-p'(P_0(y))e(y),
\]
then \(H(X-)=H(X+)=0\), since \(e(X)=0\). Thus its derivative
has no jump measure at \(X\), and on either side
\(H_y=[p'(P_0+e)-p'(P_0)]e_y\). Consequently
\[
 \operatorname{TV}(H)\leq C_R\varepsilon\operatorname{TV}(e),
 \qquad
 \|\partial_x^j(k*H)\|_2
       \leq \|\partial_x^{j-1}k\|_2\operatorname{TV}(H),
                  \quad j=1,2.
\]
The derivatives of \(k*e\) are bounded
in both \(L^2\) and \(L^\infty\) by
\(C_R\operatorname{TV}(e)\); products of two such derivatives
are bounded by \(C_R\varepsilon\operatorname{TV}(e)\).
Terms in which the frozen coefficients vary are localized at the
core as in the linear term. This proves the pressure estimate.

In the viscosity term first replace the reciprocal volumes by
\(P_0^{-1},V_0^{-1}\). The resulting kernel
\(k(x-y)\{P_0(y)^{-1}-V_0(x)^{-1}\}\) has the same core
localization and acts on \(h_x\).
The replacement errors and the first two derivatives of their
smoothed coefficients are bounded by \(C_R\varepsilon\);
their \(H^2\) contribution is at most
\(C_R\varepsilon\operatorname{TV}(h)\).
Finally \((U_0)_x\) is exponentially localized, so its term is
controlled by the weighted variation of \(e\).
Combining these bounds proves \eqref{eq:commutator-local-variation}.
\end{proof}

For the coupled exterior fields,
\(\varepsilon\leq C_R\delta\).
The errors obtained by subtracting the matched steps are smooth
on each open half-line and continuous at \(X\), with value zero
there. Their regular derivatives are integrable by the variation
bounds above. They therefore satisfy the local absolute continuity
and \(L^1\)-derivative hypotheses of
Lemma~\ref{lem:kernel-commutator}.
The two spatial weights must be chosen in a compatible order.
Let \(a_*>0\) be a uniform lower bound for \(\beta/\nu(a)\).
Decrease the admissible commutator exponent so that
\(0<\gamma_R<a_*\), and choose the Robin exponent in
Proposition~\ref{prop:robin-trace} with
\(0<\kappa\leq\gamma_R\), in addition to its earlier
smallness requirements. That proposition permits any sufficiently
small fixed positive \(\kappa\); the resulting constants still
depend only on \(R\) and the fixed data bounds.
Writing \(Z=a_t\), the bounded solution of the spatial flux
equation gives
\[
 |a_y(y,t)|\leq C_R\int_y^\infty
                    e^{-a_*(r-y)}|Z(r,t)|\,dr .
\]
Tonelli's theorem therefore yields the explicit comparison
\begin{align*}
 \int_0^\infty e^{-\gamma_R y}|a_y(y,t)|\,dy
 &\leq C_R\int_0^\infty |Z(r,t)|
       \frac{e^{-\gamma_R r}-e^{-a_*r}}{a_*-\gamma_R}\,dr\\
 &\leq C_R\int_0^\infty e^{-\kappa r}|Z(r,t)|\,dr
   =C_R I(t).
\end{align*}
Also \(\int e^{-\gamma_R y}|Z|\,dy\leq I(t)\), so the
same estimate for \((U_R)_x\) follows from
\((U_R)_x=Z-\sigma a_y\).
The explicit left tails have time-integrated weighted variation
\(O_R(\delta)\). Therefore
\begin{equation}\label{eq:early-commutator-budget}
 \int_0^T\|\mathcal C\|_{H^2}\,\mathrm dt
                         \leq C_R(\delta+\delta^2T).
\end{equation}

\subsection{Residual and expansion estimates after smoothing}
\begin{proposition}[Projected residual of the smoothed early reference]
\label{prop:early-projected-reference}
In addition to the preceding auxiliary data bounds, assume
\[
 \int_0^\infty y|a_0'(y)|\,\mathrm dy
                \leq C_R(1+\delta d_0),\qquad \|r(0)\|_2\leq C_R\delta .
\]
For \(0\leq T\leq C_0\delta^{-2}\), choose
\(\rho_t(x)=\delta\rho(\delta(x-a_2-s_\delta t))\), where \(\rho\)
is a fixed smooth rapidly decaying probability density, and define \(J=\int S\) in
\eqref{eq:kernel-momentum}. Then
\begin{align}
 \int_0^T|J(t)|\,\mathrm dt
       &\leq C_{R,C_0}(\delta+\delta^2T),\label{eq:early-mean}\\
 \int_0^T\|M*Q_x+k*G_{\rm pw}+\mathcal C\|_{H^2}\,\mathrm dt
       &\leq C_{R,C_0}
       \left\{\sqrt\delta+
          (\delta+\delta^2T)\sqrt{T+d_0+\delta^{-1}}
                                      +\delta^2T\right\}.
                       \label{eq:early-projected}
\end{align}
The mass primitive has budget \(C_R\delta\).
Bounded changes of \(d_0\) from the centering adjustment are
absorbed in the constants.
\end{proposition}
\begin{proof}
On the right put
\(h_R=A_\delta''(a)a_y r\), so the scalar momentum residual is
\(\partial_xJ_r-h_R\).
The Kato inequality for \(a_y\), multiplied by \(y\), gives
\[
 \int_0^\infty y|a_y(y,t)|\,\mathrm dy
             \leq C_R(1+\delta d_0+\delta t).
\]
The boundary contribution is \(\nu(m)|a_y(0,t)|\), whose time
integral is controlled by \(I\); the interior transport contribution
is bounded by \(C_R\operatorname{TV}(a)\).
Using \(\|a_y\|_\infty\leq C_R\delta\) and
Lemma~\ref{lem:early-r-energy}, it follows that
\[
 \|h_R(t)\|_1\leq C_R\delta^2,\qquad
 \int_0^\infty \sqrt y\,|h_R(y,t)|\,\mathrm dy
       \leq C_R\delta^2\sqrt{t+d_0+\delta^{-1}} .
\]
Extend \(h_R,J_r\) by zero to the left of \(X\). Set
\[
 c_0(t)=\mathcal{R}_L(X(t),t)-[D_{\rm pw}](t)-J_r(X(t)+,t).
\]
The trace identity
\[
 r_y(0,t)=m'(t)+(s_\delta-\sigma)a_y(0,t)
\]
and the earlier trace estimates give
\(\int_0^T|c_0|\,\mathrm dt\leq C_R\delta\).
Writing \(P_\rho(x,t)=\int_{-\infty}^x\rho_t\), the projected
piecewise primitive is exactly
\begin{align*}
 G_{\rm pw}={}&{\bf1}_{x<X}\mathcal{R}_L
                    +{\bf1}_{x>X}J_r
                 +c_0({\bf1}_{x>X}-P_\rho)\\
 &-\left\{\int_{-\infty}^x h_R
                         -\left(\int h_R\right)P_\rho\right\},
 \qquad J=c_0-\int h_R .
\end{align*}
This proves \eqref{eq:early-mean}.
The elementary estimate
\[
 \|{\bf1}_{x>z}-P_\rho(x,t)\|_2
         \leq C\sqrt{|z-a_2-s_\delta t|+\delta^{-1}}
\]
and Minkowski's inequality control both projected terms.
The bound for \(h_R\) just proved controls its first square-root
moment. The time integral of \(\|J_r\|_2\) is given by
Lemma~\ref{lem:early-r-energy}; that of \(\|\mathcal{R}_L\|_2\)
is given by \eqref{eq:left-residual-budget}.
Thus their sum is bounded by the right side of
\eqref{eq:early-projected}. Convolution with \(k\) promotes this
\(L^2\) bound to \(H^2\), with a uniform constant.
Finally add \(M*Q_x\), whose budget is \(C_R\delta\), and
\eqref{eq:early-commutator-budget}.
\end{proof}

For \(T=K\delta^{-1}|\log\delta|\) and
\(d_0\leq K\delta^{-1}|\log\delta|\), the projected momentum
budget is at most
\(C_R\sqrt\delta(1+|\log\delta|)^{3/2}\), which tends to zero.
We retain the mean term \(J(k*\rho_t)\) in
\eqref{eq:kernel-momentum}. The next estimates control the reference
expansion and the correction of this mean.

The early reference expansion can be estimated without a pointwise
estimate for \(m'\). For this purpose use the kernel
\[
 k_e(t)=k(\,\cdot;l(t),m_e(t))
\]
in place of \(k(\,\cdot;l(t),m(t))\), while keeping the actual
piecewise exterior traces \(m,n\).
The kernel parameters now have pointwise derivative bound
\(C_R\delta^2e^{-k_R\delta t}\).
Smooth parameter dependence and
\(\int|m-m_e|\leq C_R\delta\) show that this replacement adds at
most \(C_R\delta\) to the integrated \(H^2\) commutator bound.
For this assertion compare the two kernels in
\eqref{eq:kernel-commutator}; their differences have zero integral,
uniform exponentially localized derivatives bounded by
\(C_R|m-m_e|\), and the piecewise functions have bounded total
variation. All the preceding projected residual bounds therefore
remain valid for \(k_e\).

\begin{lemma}[Expansion budget for the early smoothed reference]
\label{lem:early-expansion}
Suppose additionally
\[
 \|a_0(y)-1-b_\delta(X_0+y-a_2)\|_{L^2(0,\infty)}
       \leq C_R\delta .
\]
For the reference smoothed with \(k_e\), on the classical intervals
with \(\delta^2T\leq C_0\), the volume, spatial derivative, and
time derivative bounds required in
Proposition~\ref{prop:two-defect-validation} have constants
depending only on \(R,C_0\) and the auxiliary data bounds.
Moreover
\begin{equation}\label{eq:early-expansion-budget}
 \int_0^T\|(\bar V_t/\bar V)_+\|_\infty\,\mathrm dt
   \leq C_{R,C_0}
        \{\delta+\delta\sqrt T+\sqrt{\delta T}+\delta^{3/2}T\}.
\end{equation}
\end{lemma}
\begin{proof}
Put
\(S_*(y,t)=1+b_\delta(X(t)+y-s_\delta t-a_2)\).
It solves the same scalar equation as \(a\) in the moving
coordinate. Let \(e=a-S_*\).
Multiplication of their difference equation by \(e\), followed
by the flux integration by parts, gives
\[
 \frac{\mathrm d}{\mathrm dt}\|e\|_2^2+c_R\|e_y\|_2^2
 \leq C_R\delta^2\|e\|_2^2+
 C_R\{|e(0,t)|^2+|e(0,t)|(|a_y(0,t)|+|(S_*)_y(0,t)|)\}.
\]
To check the bulk coefficient, the convective relative-flux
remainder is bounded by \(C_R|(S_*)_y|e^2\).
The diffusion coefficient difference is bounded by
\(\varepsilon e_y^2+C_R|(S_*)_y|^2e^2\).
The profile derivative has supremum \(C_R\delta^2\).
The boundary values obey
\(|e(0,t)|\leq C_R\delta e^{-k_R\delta t}\).
The trace estimates for \(a_y\), and the weak-profile tails,
make the time integral of the boundary expression at most
\(C_R\delta\). Thus
\[
 \sup_{t\leq T}\|e(t)\|_2^2+\int_0^T\|e_y\|_2^2\,\mathrm dt
                  \leq C_{R,C_0}\delta,\qquad
 \int_0^T\|a_y\|_2^2\,\mathrm dt
                  \leq C_{R,C_0}(\delta+\delta^3T).
\]

The jump of the piecewise velocity is negative.
Since \(k_e\) is positive, its convolution with that jump measure
is nonpositive. In
\(\bar V_t=(k_e)_t*P+k_e*Q_x\), discard only that nonpositive
term. The kernel-variation contribution has time integral
\(C_R\delta\), as does the regular left derivative.
On the right,
\((U_R)_x=-s_\delta a_y+r_y\).
Young's inequality followed by Cauchy--Schwarz in time therefore
gives
\[
 \int_0^T\|(\bar V_t)_+\|_\infty\,\mathrm dt
 \leq C_R\delta+
   C_R\sqrt T\left[
      \left(\int_0^T\|a_y\|_2^2\right)^{1/2}
        +\left(\int_0^T\|r_y\|_2^2\right)^{1/2}\right].
\]
Use Lemma~\ref{lem:early-r-energy} and the preceding scalar energy
bound to obtain \eqref{eq:early-expansion-budget}.
Finally convolution of the bounded variation measures \(P_x,Q_x\)
with \(k_e\) and its derivatives gives uniform spatial derivative
bounds. The uniformly bounded parameter derivative of \(k_e\)
also gives a uniform bound for \(\bar V_t\).
Positive volume bounds follow from positivity and normalization
of the kernel.
\end{proof}

On \(T=K\delta^{-1}|\log\delta|\), this known expansion is at most
\(C_R(1+\sqrt{|\log\delta|})\).
For every fixed \(N\), the corresponding comparison factor satisfies
\[
 e^{C_R\sqrt{|\log\delta|}}\sqrt\delta
                       (1+|\log\delta|)^N\longrightarrow0 .
\]
We next estimate the conservation correction and the initial
antiderivative error.

\subsection{Conservation correction on the early interval}
For the early interval a small translation of the whole reference
is available. Its end-state volume jump is of fixed strong size;
there is no division by the weak strength.
Let \(V_0,U_0\) be the smoothed reference, with
\[
 (V_0)_t-(U_0)_x=(F_0)_x,\qquad
 (U_0)_t+p(V_0)_x-\{(U_0)_x/V_0\}_x
                            =(G_0)_x+J(t)\rho_0(x,t),\quad \int\rho_0=1.
\]
Here choose the preceding \(\rho\) to be a Gaussian, so that
\(\rho_0=k_e*\rho_t\), and \(F_0,G_0\) are the primitives
already estimated. Write
\[
 D_v=v_+-v_-=1+\delta-R,\quad D_u=u_+-u_-,
 \qquad \Gamma=c-\frac{D_u}{D_v},\qquad c=\sqrt2.
\]
For each fixed \(R>1\), sufficiently small \(\delta\) gives
\(|D_v|\geq(R-1)/2\) and \(\Gamma\geq(c-s_R)/2>0\).

Let \(M_v\) and \(M_u(0)\) be the initial integrated volume and
velocity differences between \(V_0,U_0\) and the original
two-profile initial data, whenever these differences are integrable.
At later times, excesses are measured relative to the original
moving superposition \((V,U)(t)\), whose two defects have zero
spatial mean. In this sense the volume excess stays \(M_v\). Define
\[
 M_u(t)=M_u(0)+\int_0^tJ(\tau)\,\mathrm d\tau,\qquad
 m(t)=\frac{(D_u/D_v)M_v-M_u(t)}{\Gamma},\qquad
 \xi(t)=\frac{m(t)+M_v}{D_v}.
\]
Use
\[
 \rho^\xi(x,t)=\rho_0(x-\xi(t),t),\qquad
 q_t-cq_x=\tfrac12q_{xx}+m'\rho^\xi,\qquad
 q(x,0)=m(0)\rho^\xi(x,0),\quad w=cq+\tfrac12q_x .
\]
Set \(A=V_0(x-\xi,t)\), \(B=U_0(x-\xi,t)\), and
\(\widetilde V=A+q,\widetilde U=B+w\).
This correction is used on the finite early interval, where its
full nonlinear flux on the strong background is estimated below.

\begin{lemma}[Exact early mean repair]\label{lem:early-mean-repair}
Suppose \(\widetilde V>0\).
The two defects of \(\widetilde V,\widetilde U\) have zero spatial
means, and the initial differences from the target data have zero
means in both components. Let
\(P_\rho(x,t)=\int_{-\infty}^x\rho^\xi(y,t)\,\mathrm dy\), and use
the full nonlinear flux \(\mathcal N\) from
Lemma~\ref{lem:causal-conservation-repair}, with the present \(A,B,q,w\).
The defect primitives are exactly
\begin{align}
 \widetilde F&=F_0(x-\xi,t)+
       m'\left\{P_\rho-\frac{A-v_-}{D_v}\right\},
                                    \label{eq:early-repaired-mass}\\
 \widetilde G&=G_0(x-\xi,t)+
       \xi'\{D_uP_\rho-(B-u_-)\}
          +\tfrac12m'\rho^\xi-\tfrac14q_{xx}+\mathcal N .
                                    \label{eq:early-repaired-momentum}
\end{align}
\end{lemma}
\begin{proof}
The two initial mean identities are
\[
 M_v-D_v\xi+m=0,\qquad M_u-D_u\xi+cm=0.
\]
Their derivatives give \(m'=D_v\xi'\) and
\(J+cm'=D_u\xi'\).
The mass defect of the shifted reference and heat lift is
\((F_0^\xi)_x-\xi'A_x+m'\rho^\xi\), which yields
\eqref{eq:early-repaired-mass}.
The momentum defect is
\[
 (G_0^\xi)_x+J\rho^\xi-\xi'B_x+
       cm'\rho^\xi+\tfrac12m'(\rho^\xi)_x
                              -\tfrac14q_{xxx}+\mathcal N_x.
\]
Use the second derivative identity and take its primitive.
Both displayed primitives decay at both ends.
\end{proof}

If the initial excesses are \(O_R(\delta)\), then
\eqref{eq:early-mean} gives
\[
 |m(0)|+\int_0^T|m'|+\sup_{t\leq T}|\xi(t)|
                +\int_0^T|\xi'|
       \leq C_R(\delta+\delta^2T).
\]
The source is the strong-profile kernel convolved with a
Gaussian of width \(\delta^{-1}\); its \(j\)-th spatial derivative
has \(L^\infty\) norm \(C_R\delta^{j+1}\) and \(L^2\) norm
\(C_R\delta^{j+1/2}\).
Thus the finite-interval heat bounds are available directly by
Duhamel's formula.

\begin{proposition}[The repaired early residual and expansion]
\label{prop:early-repaired-budget}
Fix \(K>0\), put \(L_\delta=1+|\log\delta|\), and take
\[
 T=K\delta^{-1}|\log\delta|,\qquad
             0\leq d_0\leq K\delta^{-1}L_\delta .
\]
Assume the preceding auxiliary data bounds and
\(|M_v|+|M_u(0)|\leq C_R\delta\).
For the reference in Lemma~\ref{lem:early-mean-repair}, sufficiently
small \(\delta\) gives uniform positive volumes and
\begin{align}
 \int_0^T(\|\widetilde F\|_{H^2}
                   +\|\widetilde G\|_{H^2})\,\mathrm dt
             &\leq C_{R,K}\sqrt\delta\,L_\delta^2,
                         \label{eq:early-full-residual}\\
 \int_0^T\|(\widetilde V_t/\widetilde V)_+\|_\infty\,\mathrm dt
             &\leq C_{R,K}(1+\sqrt{L_\delta}).
                         \label{eq:early-full-expansion}
\end{align}
Its spatial derivative bounds in
Proposition~\ref{prop:two-defect-validation} are uniform.
Its time derivative satisfies
\(\|\widetilde V_t\|_\infty\leq C_R+b(t)\), where
\(\int_0^T b(t)\,\mathrm dt\leq C_{R,K}\delta L_\delta\).
\end{proposition}
\begin{proof}
Denote \(|m(0)|+\int_0^T|m'|\) by \(\mathfrak m\).
The mean and shift estimates give
\[
 \mathfrak m+\sup|\xi|+\int_0^T|\xi'|
                                      \leq C_{R,K}\delta L_\delta .
\]
The heat equation, including the time-dependent source kernels,
has the uniform bounds
\[
 \|\partial_x^j q\|_\infty\leq C_R\mathfrak m\delta^{j+1},
 \qquad
 \|\partial_x^j q\|_2\leq C_R\mathfrak m\delta^{j+1/2}
                           \quad(0\leq j\leq4).
\]
Only the uniform spatial kernel bounds and its \(L^1\)
normalization are needed for these estimates.

The two transition brackets in
\eqref{eq:early-repaired-mass}--\eqref{eq:early-repaired-momentum}
have \(H^2\) norms at most
\(C_R\sqrt{T+d_0+\delta^{-1}}\).
For their \(L^2\) bounds, compare the smoothed piecewise fields to
the step at the center of \(\rho^\xi\). The distance from the
strong interface is \(O_R(t+d_0+1)\); the Gaussian transition
has width \(\delta^{-1}\).
The right exterior's first variation moment is
\(C_R(1+\delta d_0+\delta t)\), and the explicit left tails
have the same required bound.
The inequality \(\|h\|_2^2\leq\|h\|_\infty\|h\|_1\)
then gives the claimed estimate.
For the velocity moment use
\((U_R)_x=-s_\delta a_y+r_y\) if estimating derivatives,
and \(U_R=-s_\delta(a-1)+r\) for its undifferentiated part.
Here \(\|r\|_2\leq C_R\delta\).
The first two derivatives of each bracket are bounded by
convolution against \(P_x,Q_x\), whose total variations are
uniformly bounded, and the Gaussian kernel.
Thus the shift terms contribute at most
\[
 C_R\mathfrak m\sqrt{T+d_0+\delta^{-1}}
                         \leq C_{R,K}\sqrt\delta L_\delta^{3/2}.
\]

Unlike the isolated weak-exterior estimate, the coefficient
\(p'(A)+c^2\) is merely bounded on the strong side. Retain it.
The reference and its fixed-order spatial derivatives are
uniformly bounded by convolution, so the product rule for the
exact flux \(\mathcal N\) gives
\[
 \|\mathcal N(t)\|_{H^2}
       \leq C_R\{\|q(t)\|_{H^4}
                       +\|q(t)\|_{W^{2,\infty}}\|q(t)\|_{H^4}\}.
\]
The volume denominators are uniformly positive for small \(\delta\).
Consequently this whole nonlinear flux has finite-interval budget
\[
 \int_0^T\|\mathcal N\|_{H^2}\,\mathrm dt
             \leq C_R T\mathfrak m\sqrt\delta
             \leq C_{R,K}\sqrt\delta L_\delta^2.
\]
This bound is the reason the heat correction may be used here
despite passing through a strong background: the interval is
limited to the specified early scale.
Also
\[
 \int_0^T\bigl(\|m'\rho^\xi\|_{H^2}
                       +\|q_{xx}\|_{H^2}\bigr)\,\mathrm dt
       \leq C_R(\mathfrak m\sqrt\delta
                              +T\mathfrak m\delta^{5/2}).
\]
Together with \eqref{eq:early-projected} these prove
\eqref{eq:early-full-residual}.

For the expansion, translation adds at most
\(C_R\int|\xi'|\) to the raw reference bound. The heat equation gives
\[
 \int_0^T\|q_t\|_\infty\,\mathrm dt
       \leq C_R(T\mathfrak m\delta^2+\delta\mathfrak m).
\]
Combine this with Lemma~\ref{lem:early-expansion} to get
\eqref{eq:early-full-expansion}.
The uniform spatial derivative bounds follow from those of the
raw reference and the heat estimates.
In the time derivative the only terms lacking a uniform
pointwise bound are controlled by
\(b(t)=C_R|\xi'(t)|+C_R\delta|m'(t)|\).
This proves the last assertion.
\end{proof}

\subsection{Initialization and nonlinear comparison}
The initial auxiliary data can now be chosen from the prescribed
profiles rather than imposed as new conditions on the true solution.
Use the equal-area interface \(X_0=a_1-\kappa_R\) fixed above and set
\[
 a_b(y)=1+b_\delta(X_0+y-a_2),\quad m_0=a_b(0),\quad
 l_0=R+b_\delta(X_0-a_2),\quad
 w_0=u_--c\,b_\delta(X_0-a_2).
\]
Let \(\chi_1,\chi_3\) be smooth functions supported in \(0\leq y<1\)
that equal \(y\), \(y^3/6\), respectively, near zero. Put
\[
 a_0=a_b+\gamma_1\chi_1+\gamma_3\chi_3,\qquad
 \gamma_1=\frac{\mathcal{B}(m_0;l_0,w_0)}{\nu(m_0)}-a_b'(0).
\]
This imposes the Robin condition at zero and preserves \(m_0\).
Choose \(\gamma_3\) to impose its once-time-differentiated
compatibility condition. It is a linear equation for \(a_0'''(0)\)
with nonzero coefficient \(\nu(m_0)^2\), because
\[
 Z=\nu(a_0)a_0''+\nu'(a_0)(a_0')^2-\beta a_0',\qquad
 (\nu Z)_y=\mathcal{B}_a Z+\mathcal{B}_l l'+w_L'
                                           \quad\hbox{at }y=0.
\]
All other jets in this equation are already fixed. Smoothness and
the tail bounds imply
\[
 |\gamma_1|+|\gamma_3|
      \leq C_R\delta e^{-k_R\delta d_0}.
\]
Higher corner compatibility, if desired, is obtained by further
odd-jet corrections with the same type of compact support.
Only a fixed finite number is needed for the estimates here.
These data are positive for small \(\delta\), satisfy all earlier
variation and derivative conditions, and differ from \(a_b\)
only by a compactly supported \(O_R(\delta)\) function.
Their first variation moment is
\(O_R(1+\delta d_0)\), \(\|r(0)\|_2=O_R(\delta)\), and
\(\|a_0-a_b\|_2=O_R(\delta)\).

\begin{lemma}[Initial primitive comparison after mean repair]
\label{lem:initial-matched-reference}
For this choice of auxiliary data and the whole-pattern repair,
the difference between
\((\widetilde V,\widetilde U)(0)\) and the original
midpoint-centered composite \((V,U)(0)\) has zero means and
primitive \(H^2\) norm at most \(C_R\sqrt\delta\), uniformly
for \(d_0\geq0\).
In particular the initial excesses used in
Proposition~\ref{prop:early-repaired-budget} obey
\[
 |M_v|+|M_u(0)|\leq C_R\delta e^{-k_R\delta d_0}.
\]
\end{lemma}
\begin{proof}
At time zero, the unsmoothed volume is the strong step at \(X_0\)
plus \(b_\delta(x-a_2)\), apart from the compact correction just
constructed. The unsmoothed velocity equals the analogous
strong step plus \(-s_\delta b_\delta\), apart from a compact
\(O_R(\delta e^{-k_R\delta d_0})\) correction and the left-tail
term \((s_\delta-c)b_\delta{\bf1}_{x<X_0}\).
The latter has amplitude \(O(\delta^2)\) and \(L^1\) norm
\(O(\delta e^{-k_R\delta d_0})\).

The base equal-area kernel maps the strong step at \(X_0\)
exactly to the original midpoint profile at \(a_1\).
Changing its parameters to \(l_0,m_e(0)\) creates an
exponentially localized shape difference of size
\(C_R\delta e^{-k_R\delta d_0}\), with zero integral.
Normalization and zero first moment of the smoothing kernel
preserve all the stated excess integrals. This proves their bounds.

Handle the weak convolution error separately. If
\(k_e-\delta_0=N_{xx}\), its double primitive \(N\) is localized
with uniform norms, because the integral and first moment vanish.
Then
\[
 \partial_x^{-1}(k_e*b_\delta-b_\delta)=N*b_\delta',
\]
whose \(H^2\) norm is \(O_R(\delta^{3/2})\).
This estimate is translation invariant and hence does not grow
with \(d_0\).

The remaining localized and left-tail errors have square-root
weighted \(L^1\) norm at most \(C_R\sqrt\delta\), measured about
\(X_0\), and physical \(H^1\) norm \(C_R\delta\).
The initial repair has
\(|m(0)|+|\xi(0)|\leq C_R\delta e^{-k_R\delta d_0}\).
Its Gaussian part therefore has weighted \(L^1\) norm at most
\[
 C_R\delta e^{-k_R\delta d_0}\sqrt{d_0+\delta^{-1}+1}
                                             \leq C_R\sqrt\delta ;
\]
the profile convolution in that Gaussian adds only a fixed
kernel moment. The translation part has the same bound by
integrating the known spatial derivatives over its short
displacement.
The corrected difference has zero total in each component.
For any integrable zero-mean function \(f\),
\[
 \left\|\int_{-\infty}^x f(y)\,\mathrm dy\right\|_2
       \leq\int |y-X_0|^{1/2}|f(y)|\,\mathrm dy ,
\]
as follows by writing its primitive as
\(\int f(y)({\bf1}_{x>y}-{\bf1}_{x>X_0})\,\mathrm dy\).
Apply this to the remaining difference and add the separately
estimated weak convolution primitive. Its first and second
derivatives are controlled by the physical \(H^1\) bounds.
This proves the lemma.
\end{proof}

\begin{corollary}[Two-size control through the early interaction]
\label{cor:early-nonlinear-approximation}
Fix $R,K$. For the early reference on
$0\leq t\leq T=K\delta^{-1}|\log\delta|$, define
$e_0,n_0$ relative to the original composite as in the main theorem.
With $d_\delta=C_{R,K}\sqrt\delta L_\delta^2$ and
$K_\delta=C_{R,K}e^{C_{R,K}\sqrt{L_\delta}}$, put
$e_*=K_\delta(e_0+d_\delta)$,
$n_*=K_\delta(n_0+e_0+d_\delta)$.
If $e_*n_*^3<\kappa_{R,K}$, then
\begin{equation}\label{eq:early-true-error}
 \sup_{t\leq T}(\|\varphi\|_2+\|\Xi\|_2)\leq C e_*,
 \qquad
 \sup_{t\leq T}(\|q\|_{H^1}+\|w\|_2)\leq C n_*.
\end{equation}
Here the errors are measured from the early reference.
The physical velocity $H^1$ norm is finite, with no smallness claim.
\end{corollary}
\begin{proof}
Lemma~\ref{lem:initial-matched-reference} gives an initial
primitive-$H^2$ reference change $O_R(\sqrt\delta)$.
Such a change adds at most its norm times $C_R$ to each of
$e_0,n_0$: the effective primitive changes by the velocity
primitive difference plus the logarithm of the reference-volume
ratio. Proposition~\ref{prop:early-repaired-budget} gives
$D_T\leq d_\delta$,
$A_T\leq C_R(1+\sqrt{L_\delta})$, and $B_T=O_R(\delta L_\delta)$.
Apply Proposition~\ref{prop:alt-validation}. Its separate
higher-velocity estimate gives the remaining regularity.
\end{proof}

\subsection{Weak exterior data at the matching time}
\begin{lemma}[Small core tail and uniform scaled data at the handoff]
\label{lem:early-weak-data}
Use the compatible initial data and the closed auxiliary evolution
in Lemma~\ref{lem:initial-matched-reference} and
Proposition~\ref{prop:robin-existence}. There are fixed
\(\kappa_0,\lambda_0,\alpha>0\), depending on \(R\), such that
\begin{equation}\label{eq:early-core-tail}
 |a(y,t)-1|\leq
 C_R\delta\min\{1,\exp(\kappa_0\delta(y-d_0)-\lambda_0\delta t)\}.
\end{equation}
The harmless bounded change between midpoint and equal-area
interface coordinates is included in \(C_R\).
For any prescribed integer \(N\), take
\(T_{\rm e}=K\delta^{-1}|\log\delta|\), with \(K=K(R,N)\)
sufficiently large. At this time one can cut off \(a-1\)
on \(0<y<2\) and extend it by zero to \(y<0\).
Let the resulting volume function be \(a_{\rm e}(x)\), and define
\[
 B_0(Z)=\frac{a_{\rm e}(s_\delta T_{\rm e}+a_2+Z/\delta)-1}{\delta}.
\]
Then \(B_0\) satisfies the hypotheses of
Lemma~\ref{lem:burgers-decay}, with constants independent of
\(\delta,d_0\), for
\(0\leq d_0\leq C_K\delta^{-1}(1+|\log\delta|)\).
In particular this includes the fifth-order weighted initial
bound \eqref{eq:burgers-data-five}; it is a property of the
constructed scalar reference, not an additional regularity
assumption on the true Navier--Stokes initial perturbation.
The cut changes the scalar volume and its mass-exact lifted
velocity by at most \(C_R\delta^N\) in every fixed spatial
derivative norm on its support. The data may be nonmonotone.
The comparison of the complete smooth references is given in
Proposition~\ref{prop:complete-reference-handoff}.
\end{lemma}
\begin{proof}
For the explicit compatible data, the estimates entering
\eqref{eq:robin-kato} retain their initial-gap factor:
\[
 I(0)\leq C_R\delta e^{-k_R\delta d_0},\qquad
 |l'|+|w_L'|\leq C_R\delta^2e^{-k_R\delta(d_0+t)} .
\]
Multiplying that differential inequality by
\(e^{\lambda\delta t}\), for sufficiently small fixed
\(\lambda>0\), and using its positive \(I\) term gives
\begin{equation}\label{eq:early-weighted-boundary-variation}
 \int_0^\infty e^{\lambda\delta t}
           (|m'(t)|+I(t))\,\mathrm dt
       \leq C_R\delta e^{-k_R\delta d_0}.
\end{equation}
Constants and \(k_R\) may be decreased here. The root estimate
and \eqref{eq:robin-fast-slow} also give
\(|m(t)-1|\leq C_R\delta e^{-k_R\delta(d_0+t)}\).

On the amplitude strip, compare \(a\) with
\[
 a_\pm(y,t)=1\pm C_R\delta
                 e^{\kappa_0\delta(y-d_0)-\lambda_0\delta t}.
\]
The scalar operator is
\(\partial_t+\beta\partial_y-\partial_y(\nu(a)\partial_y)\),
where \(\beta\) has a fixed positive lower bound.
For \(a_+=1+A\), its value is
\[
 \delta A(-\lambda_0+\kappa_0\beta
                       -\delta\kappa_0^2\nu)
                  -\delta^2\kappa_0^2\nu'(1+A)A^2 .
\]
It is positive when
\(\lambda_0<\kappa_0\inf\beta/2\) and \(\delta\) is small.
The lower barrier gives the opposite sign. The boundary
values are ordered by the preceding estimate for \(m\), and
the initial ordering follows from the weak-profile tail and
the localized compatible correction. Where \(A\) reaches
the global amplitude bound, that bound supplies the other
boundary of the comparison strip. This proves
\eqref{eq:early-core-tail}.

We give the weighted estimate needed to keep the scaled data
constants uniform. Use the smooth weight
\[
 w(x,t)=\exp\{\alpha\sqrt{1+\delta^2(x-s_\delta t-a_2)^2}\}.
\]
In laboratory coordinates the scalar equation has flux
\(F_\delta\), and its derivative has conservative form
\((a_x)_t=(\nu(a)a_x)_{xx}-(F_\delta'(a)a_x)_x\).
On the amplitude band,
\[
 |F_\delta'(a)-s_\delta|\leq C_R\delta,\quad
 |w_x|\leq C\delta w,\quad |w_{xx}|\leq C\delta^2w.
\]
Weighted Kato on \(x>X(t)\) therefore gives
\[
 \frac{\mathrm d}{\mathrm dt}\int_{X(t)}^\infty w|a_x|\,\mathrm dx
 \leq C_R\delta^2\int_{X(t)}^\infty w|a_x|\,\mathrm dx
       +w(X,t)(|m'|+C_R\delta I(t)).
\]
The moving-interface terms cancel by the scalar mass equation;
the remaining boundary diffusion term uses \(|a_y(0,t)|\leq C_RI(t)\).
The initial integral is \(O_R(\delta)\).
Since \(X=X_0-s_Rt+O_R(1)\), choosing \(\alpha\) sufficiently
small lets \eqref{eq:early-weighted-boundary-variation} bound the
time integral of the boundary terms by \(C_R\delta\).
Gronwall's factor is \(e^{C_R\delta^2T_{\rm e}}\), which is
uniform. Consequently
\begin{equation}\label{eq:handoff-weighted-bv}
 \sup_{t\leq T_{\rm e}}
       \int_{X(t)}^\infty w|a_x|\,\mathrm dx\leq C_R\delta .
\end{equation}

Apply Lemma~\ref{lem:uniform-robin-regularity} first for uniform
coefficient bounds. For each fixed \(i\), the chain rule and
its bounds for \(X^{(i)}\) give
\[
 |\partial_t^i(l-R,w_L-u_-)(t)|
       \leq C_{R,i}\delta e^{-k_R\delta(d_0+t)}
       \qquad(t\geq2).
\]
Indeed every term contains an explicit weak tail or a spatial
derivative of that tail, evaluated at \(X(t)\pm c_Lt-a_2\);
the factors involving derivatives of \(X\) are already bounded.
The local tail part of the lemma, applied on a slightly larger
fixed boundary neighborhood, now gives
\begin{equation}\label{eq:handoff-boundary-jets}
 \sup_{0\leq y\leq3}|\partial_y^j(a-1)(y,t)|
       \leq C_{R,j}\delta e^{-k_1\delta d_0-\lambda_1\delta t}
       \qquad(t\geq4)
\end{equation}
for every required fixed \(j\) and smaller \(k_1,\lambda_1>0\).

Here is the weighted interior step explicitly. In the moving
coordinate let \(r=a_y\) and
\(\widehat w(y,t)=w(X(t)+y,t)\). Its equation is
\[
 r_t=\nu r_{yy}+(2\nu_y-\beta)r_y+(\nu_{yy}-\beta_y)r .
\]
The coefficient bounds just proved are uniform. Apply
Lemma~\ref{lem:uniform-robin-regularity} through the fixed
orders needed to differentiate this equation four times;
its coefficient bounds do not depend on the terminal time.
Interior
local estimates for this homogeneous linear equation give,
for \(y\geq2\), \(t\geq4\), and each fixed \(j\geq1\),
\[
 |\partial_y^{j-1}r(y,t)|
 \leq C_{R,j}\int_{t-1}^{t}\int_{y-1}^{y+1}|r(\eta,s)|\,d\eta\,ds .
\]
One obtains this form by the local \(L^1\)-to-supremum estimate
for \(|r|\), followed by interior derivative estimates on
nested smaller cylinders. Bounded zeroth-order coefficients
only change the fixed constant.
The ratios of \(\widehat w\) at any two points of these cylinders
are bounded: \(|\partial_y\log\widehat w|\leq C\delta\) and
\(|\partial_t\log\widehat w|\leq C_R\delta\).
Multiplication by \(\widehat w(y,t)\), integration in \(y\),
and interchange of integrals therefore bound the interior
weighted derivative norm by
\(C_{R,j}\sup_{s\in[t-1,t]}\int\widehat w|a_y|(s)\).

Choose the weight exponent \(\alpha\) above also smaller than
\(k_1/2\) and \(\lambda_1/(2(s+s_R+1))\).
On the remaining fixed boundary interval,
\[
 \widehat w(y,t)\leq
 C_R\exp\{\alpha\delta[d_0+(s+s_R)t]\}.
\]
Thus \eqref{eq:handoff-boundary-jets} bounds its weighted
contribution by \(C_{R,j}\delta\). Together with
\eqref{eq:handoff-weighted-bv} and the uniform supremum estimate,
this proves
\[
 \|\partial_x^j a(T_{\rm e})\|_\infty\leq C_{R,j}\delta,\qquad
 \int w(x,T_{\rm e})|\partial_x^j a(T_{\rm e})|\,\mathrm dx
       \leq C_{R,j}\delta,\qquad 1\leq j\leq5 .
\]
The constants are independent of the length of the early interval.
Only its previously bounded factor \(e^{C_R\delta^2T_{\rm e}}\)
enters the weighted variation estimate.

Choose a fixed cutoff equal to zero for \(y\leq1\) and one
for \(y\geq2\), and multiply \(a-1\) by it.
Increasing \(K\) makes the local changes \(O_R(\delta^N)\);
the same is true after applying the smooth scalar lift
\(-F_\delta(a)+\nu(a)a_x\).
In scaled coordinates, the derivative estimates become
\[
 \|\partial_Z^j B_0\|_\infty\leq C_{R,j}\delta^{-j},\qquad
 \int e^{\alpha|Z|}|\partial_Z^jB_0|\,\mathrm dZ
       \leq C_{R,j}\delta^{1-j},\qquad 1\leq j\leq5.
\]
The weighted contribution of the cut is uniformly bounded:
its exponentially small amplitude offsets the factor
\(e^{\alpha\delta|X(T_{\rm e})-s_\delta T_{\rm e}-a_2|}\),
by the choice of \(\alpha\) above. For the fifth derivative,
the new cutoff terms contain only fixed cutoff derivatives
and derivatives of \(a-1\) through order five on \(1<y<2\).
Equation~\eqref{eq:handoff-boundary-jets} bounds their weighted
physical \(L^1\) norm by \(C_R\delta\), just as for lower orders.
The change of variables contributes \(\delta^{-5}\), giving
the required scaled bound \(C_R\delta^{-4}\).
Choose these finitely many regularity orders and the tail
power before fixing \(K\) and decreasing \(\delta\).
Finally the scaled weighted
variation and the end values \(0,1\) imply
\(|B_0(Z)-{\bf1}_{Z>0}|\leq C_Re^{-\alpha|Z|}\) for \(|Z|\geq1\).
These are precisely the asserted data conditions.
\end{proof}

\section{The weak exterior and its conservation correction}\label{sec:weak-exterior}
\subsection{The Burgers evolution}
We construct a whole-line weak exterior from the data of
Lemma~\ref{lem:early-weak-data}. A stationary correction preserves
the exact weak profile, and a causal heat correction removes both
conservation-defect means.

Write \(s=s_\delta\), \(k=3/(2s)\), and let
\(S(Z)=(1+e^{-2kZ})^{-1}\).
Consider the scalar Burgers problem
\begin{equation}\label{eq:burgers-scaled}
 B_\tau+\{kB(1-B)\}_Z=\tfrac12 B_{ZZ},
 \qquad B(-\infty,\tau)=0,\quad B(+\infty,\tau)=1.
\end{equation}
The coefficient \(k\) stays in a fixed positive compact interval as
\(\delta\downarrow0\). The initial function may be nonmonotone and
may leave the interval \([0,1]\).

\begin{lemma}[Bounds for the auxiliary Burgers evolution]\label{lem:burgers-decay}
Suppose \(B_0\) is smooth, uniformly bounded, has uniformly bounded
exponentially weighted variation, and
\[
 |B_0(Z)-{\bf1}_{Z>0}|\leq C e^{-\lambda|Z|}
       \quad (|Z|\geq1).
\]
Allow a thin initial transition by assuming
\begin{equation}\label{eq:burgers-data-five}
 \int e^{\lambda_0|Z|}|\partial_Z^jB_0|\,\mathrm dZ
       \leq C\delta^{1-j},\qquad 1\leq j\leq5,
\end{equation}
where \(0<\lambda_0\) is fixed and can be smaller than \(\lambda\).
All data constants are independent of \(\delta\).
The fifth derivative supplies weighted pointwise initial
bounds through order four; no fifth-order conclusion for
the evolving Burgers solution is required below.
For sufficiently small \(\delta\), depending only on these data
constants, there is a bounded phase \(\zeta_B\) such that, for some
\(\mu,\lambda_1>0\),
\[
 |\partial_Z^j(B-S(\,\cdot-\zeta_B))|
       \leq C_j e^{-\mu\tau}e^{-\lambda_1|Z|}
       \quad(\tau\geq1,\ 0\leq j\leq4).
\]
For \(0\leq\tau\leq1\), putting \(\theta=\tau+\delta^2\), one has
\begin{equation}\label{eq:burgers-short-derivatives}
 \|\partial_Z^j B\|_2\leq C_j\theta^{-(2j-1)/4},
 \qquad
 \|\partial_Z^j B\|_\infty\leq C_j\theta^{-j/2}
       \quad(1\leq j\leq4).
\end{equation}
More precisely, there is a fixed \(\gamma>0\) such that, with
\(\omega_\gamma(Z)=e^{\gamma\sqrt{1+Z^2}}\), both bounds in
\eqref{eq:burgers-short-derivatives} hold with
\(\partial_Z^jB\) replaced by \(\omega_\gamma\partial_Z^jB\).
The weighted \(L^1\) norm of \(B_Z\), and
\(\|B-{\bf1}_{Z>0}\|_1\), are bounded on \(0\leq\tau\leq1\).
\end{lemma}
\begin{proof}
Set \(U=k(1-2B)\). Then
\(U_\tau+UU_Z=\tfrac12U_{ZZ}\), and
\[
 U=-\partial_Z\log\Phi,\qquad
 \Phi_\tau=\tfrac12\Phi_{ZZ},\qquad
 \Phi_0(Z)=\exp\!\left(-\int_0^Z U_0(r)\,\mathrm dr\right)>0 .
\]
The assumptions imply positive constants \(A_\pm\), bounded above
and below, such that
\[
 \Phi_0(Z)=A_+e^{kZ}+A_-e^{-kZ}+E_0(Z),
 \qquad |E_0(Z)|\leq C e^{\alpha|Z|},
 \quad 0<\alpha<k.
\]
Here choose \(k-\alpha\) smaller than the given tail rate. Also
\(\Phi_0\geq c(e^{kZ}+e^{-kZ})\).
Convolution with the positive heat kernel preserves this lower bound,
with the factor \(e^{k^2\tau/2}\). It gives
\[
 |\partial_Z^j(G_\tau*E_0)(Z)|
       \leq C_j e^{\alpha|Z|+\alpha^2\tau/2}
       \quad(\tau\geq1).
\]
Dividing by the lower bound for \(\Phi\) and differentiating its
logarithm proves exponential convergence to the profile with
\(\zeta_B=(2k)^{-1}\log(A_-/A_+)\), including the asserted derivatives.

We prove the weighted short-time assertions separately, including
the initial time. Fix \(0<\gamma<\lambda_0\), decreasing it later
to be below the stationary and long-time tail rates. The weight
\(\omega=\omega_\gamma\) satisfies
\(|\omega'|+|\omega''|\leq C_\gamma\omega\).
For \(1\leq j\leq4\), \eqref{eq:burgers-data-five} implies that
\(\omega\partial_Z^jB_0\) belongs to \(W^{1,1}(\R)\). Hence
\begin{align}
 \|\omega\partial_Z^jB_0\|_\infty
 &\leq \int\omega\{|\partial_Z^{j+1}B_0|
                         +C_\gamma|\partial_Z^jB_0|\}\,\mathrm dZ
       \leq C_j\delta^{-j},\notag\\
 \|\omega\partial_Z^jB_0\|_1&\leq C_j\delta^{1-j},
 \qquad
 \|\omega\partial_Z^jB_0\|_2\leq C_j\delta^{1/2-j}.
 \label{eq:burgers-weighted-initial}
\end{align}
The last estimate is interpolation between the preceding two
weighted norms. In particular, the first estimate for \(j=4\)
uses the fifth derivative in the data assumption.

The maximum principle gives a uniform bound for \(B\).
For \(q=B_Z\) its conservative equation is
\[
 q_\tau=\tfrac12q_{ZZ}-\{k(1-2B)q\}_Z.
\]
Weighted Kato and integration by parts therefore give
\[
 \frac{d}{d\tau}\int\omega|q|\,\mathrm dZ
 \leq \int\{\tfrac12\omega''+
                         k(1-2B)\omega'\}|q|\,\mathrm dZ
 \leq C\int\omega|q|\,\mathrm dZ.
\]
Consequently \(\sup_{0\leq\tau\leq1}\int\omega|q|\leq C\).
Spatial cutoffs justify these inequalities before taking their
limit; all constants depend only on the fixed data bounds.

First consider \(0\leq\tau\leq\delta^2\). Set
\[
 \mathcal B(\xi,\sigma)=B(\delta\xi,\delta^2\sigma),\qquad
 \Omega(\xi)=\omega(\delta\xi),\qquad 0\leq\sigma\leq1 .
\]
Then
\[
 \mathcal B_\sigma+\delta k(1-2\mathcal B)\mathcal B_\xi
                =\tfrac12\mathcal B_{\xi\xi}.
\]
The initial weighted \(L^1\) and \(L^\infty\) norms of
\(\partial_\xi^j\mathcal B\), \(1\leq j\leq4\), are bounded
uniformly by \eqref{eq:burgers-weighted-initial}.
Also \(|\Omega'|\leq C\delta\Omega\) and
\(|\Omega''|\leq C\delta^2\Omega\).
Writing \(u_j=\partial_\xi^j\mathcal B\), differentiation gives
\[
 (u_j)_\sigma+\delta k(1-2\mathcal B)(u_j)_\xi
 =\tfrac12(u_j)_{\xi\xi}
       +2\delta k\sum_{\ell=1}^j
                       \binom{j}{\ell}u_\ell u_{j+1-\ell}.
\]
For \(j=1\), the unweighted maximum inequality is
\(d\|u_1\|_\infty/d\sigma\leq C\delta\|u_1\|_\infty^2\).
For sufficiently small \(\delta\), depending only on its
uniform initial bound, this controls \(\|u_1\|_\infty\) on
\([0,1]\). At higher orders the terms containing \(u_j\)
have this bounded \(u_1\) as coefficient; all other factors
have strictly lower derivative order.
The weighted maximum and \(L^1\) Kato inequalities, followed
by induction for \(j=1,\ldots,4\), thus give
\[
 \sup_{\sigma\leq1}
   \{\|\Omega u_j\|_\infty+\|\Omega u_j\|_1\}\leq C_j.
\]
In the \(L^1\) product bounds put the weight on one factor
and use the already bounded supremum of the other.
The weight-derivative terms have bounded coefficients and
are absorbed by Gronwall on this unit interval.
Scaling back and interpolating prove the desired bounds
on \(0\leq\tau\leq\delta^2\), since
\(\tau+\delta^2\) is comparable to \(\delta^2\).

For completeness we give the uniform smoothing estimate used
on \(\delta^2\leq\tau\leq1\). On a parabolic cylinder of
spatial radius \(\sqrt{\tau}\), scaled to unit size, the
coefficients of the equation for \(q\) have bounded derivatives
on time levels between \(\tau/4\) and \(\tau\), independently
of the initial derivative norms. This follows directly from
the Cole--Hopf formula: the initial logarithmic derivative
of the rescaled heat potential has size \(C\sqrt{\tau}\).
In each positive spatial derivative of that potential, put
one derivative on its initial value and the others on the
heat kernel. On scaled times bounded away from zero, division
by the positive heat potential bounds every such ratio by
\(C_j\sqrt{\tau}\). The initial logarithmic Lipschitz bound
controls the ratios of potential values in these Gaussian
integrals. The quotient formula for \(B\) cancels the
\(\sqrt{\tau}\) factor, giving uniform fixed-order coefficient
bounds on the smaller cylinder.

The local \(L^1\)-to-supremum estimate for this linear
derivative equation, followed by interior derivative estimates
on nested cylinders, now gives
\[
 |\partial_Z^jB(Z,\tau)|
 \leq C_j\tau^{-(j+2)/2}
       \int_{\tau/2}^{\tau}
       \int_{Z-\sqrt{\tau}}^{Z+\sqrt{\tau}}|q(Y,s)|\,dY\,ds,
       \qquad 1\leq j\leq4.
\]
Here the power consists of the inverse space--time volume
\(\tau^{-3/2}\) and the \(j-1\) derivatives of \(q\).
The weight ratio on the cylinder is uniformly bounded.
Taking a weighted supremum and then, separately, integrating
the same estimate with weight \(\omega(Z)\) yields
\[
 \|\omega\partial_Z^jB(\tau)\|_\infty\leq C_j\tau^{-j/2},
 \qquad
 \|\omega\partial_Z^jB(\tau)\|_1
                         \leq C_j\tau^{-(j-1)/2}.
\]
For the integral estimate, interchange the spatial integrals;
the interval of possible centers \(Z\) has length
\(2\sqrt{\tau}\). Interpolation gives the asserted weighted
\(L^2\) power. Since \(\tau+\delta^2\) is comparable to
\(\tau\) in this range, this completes
\eqref{eq:burgers-short-derivatives}, with and without the weight.
Finally, the weighted variation bound and the end values imply
\(\|B-{\bf1}_{Z>0}\|_1\leq C\).
\end{proof}

\subsection{The stationary profile correction and its residual}
The exact Navier--Stokes weak profile can be retained in this Burgers
construction. There is a smooth exponentially localized
\(\Pi_\delta(Z)\), with uniform bounds on any fixed number of
derivatives, such that
\[
 1+\delta S(Z)+\delta^2\Pi_\delta(Z)
\]
is a translated exact weak profile in the scaled coordinate, and
\(\int\Pi_\delta=0\).
Indeed its scalar profile equation is
\(S_N'=S_N(1-S_N)g_\delta(\delta S_N)\), where the function in the
weak-profile calculation above satisfies
\(g_\delta(\delta z)=2k+O(\delta)\), smoothly for \(0\leq z\leq1\).
Differentiating this profile equation with respect to \(\delta\),
or its separated-variable integral, gives
\[
 |\partial_Z^j(S_N-S)|\leq C_j\delta(1+|Z|^{j+1})
                                      e^{-\lambda_2|Z|}.
\]
An \(O(\delta)\) translation in \(Z\) makes its integral difference
zero, by Lemma~\ref{lem:equal-area}. The polynomial factors can be
absorbed in a smaller fixed exponential rate. This proves the
properties of \(\Pi_\delta\).

Use \(Z=\delta(x-st)\), \(\tau=\delta^2t\), and set
\begin{align*}
 a_0(x,t)&=1+\delta B(Z,\tau),&
 P(x,t)&=\delta^2\Pi_\delta(Z-\zeta_B),\\
 a&=a_0+P,&
 r&=\tfrac12(a_0)_x-k(a_0-1)(\delta-(a_0-1)),&
 b&=-s(a-1)+r.
\end{align*}
The pair \((a,b)\) has the same end states as the weak shock and
satisfies \(a_t-b_x=0\) exactly. It tends to the exact translated
Navier--Stokes weak profile, so its stationary residual vanishes.

\begin{proposition}[A projected residual budget and a small mean budget]
\label{prop:burgers-primitive}
Under the preceding data assumptions, put
\[
 g=b_t+p(a)_x-(b_x/a)_x,\quad
 R_0(t)=\int r\,\mathrm dx,\quad J_0(t)=R_0'(t).
\]
Choose a smooth exponentially localized \(\rho\) of integral one and
write \(\rho_\delta(x,t)=\delta\rho(\delta(x-st)-\zeta_B)\).
Then, uniformly for small \(\delta\),
\begin{align}
 |R_0(0)|+\int_0^\infty|J_0(t)|\,\mathrm dt&\leq C\delta,
 & R_0(t)&\longrightarrow0,\label{eq:burgers-mean-budget}\\
 \int_0^\infty
 \left\|\int_{-\infty}^x
             \{g(y,t)-J_0(t)\rho_\delta(y,t)\}\,\mathrm dy
                                      \right\|_{H^2_x}\mathrm dt
       &\leq C\sqrt\delta .\label{eq:burgers-projected-budget}
\end{align}
The exact pressure \(p(a)=a^{-2}\) is used in \(g\).
Also the known weak reference has a uniform expansion budget
\begin{equation}\label{eq:burgers-expansion}
 \int_0^\infty\|(a_t/a)_+\|_\infty\,\mathrm dt\leq C.
\end{equation}
The mean term is retained and repaired in
Lemma~\ref{lem:causal-conservation-repair}.
\end{proposition}
\begin{proof}
Put \(h=a_0-1\) and define the exact correction
\[
 E=2s\{\nu(a)a_x+A_\delta(a)-r\}.
\]
Using \(a_t+s a_x=r_x\) and the Burgers equation gives exactly
\begin{align*}
 g&=\partial_x\mathcal{J}-2k h_xr,\\
 \mathcal{J}&=\left(\tfrac12-\tfrac1a\right)r_x
                      +(2kh-k\delta)r+E.
\end{align*}
Both \(r\) and \(E\) vanish at the limiting corrected stationary
profile. In particular
\(J_0=-2k\int h_xr\,\mathrm dx\).

In scaled variables let
\(\mathcal R=\tfrac12 B_Z-kB(1-B)\), so that
\(B_\tau=\mathcal R_Z\) and \(r=\delta^2\mathcal R\).
The exact identities imply
\[
 R_0=\delta\int\mathcal R\,\mathrm dZ,\qquad
 J_0=-2k\delta^3\int B_Z\mathcal R\,\mathrm dZ.
\]
For \(0\leq\tau\leq1\), the bounds just proved give
\[
 \|\mathcal R\|_1\leq C,\qquad
 \int |B_Z\mathcal R|\,\mathrm dZ
                         \leq C(\tau+\delta^2)^{-1/2}.
\]
They hold with a small fixed exponential weight as well. For
\(\tau\geq1\) these quantities decay exponentially. This proves
\eqref{eq:burgers-mean-budget}, after changing time variables.

Taylor's formula in the bounded range of \(B\), with its integral
remainder retained, gives
\[
 A_\delta(1+\delta B)
              +k\delta^2B(1-B)=\delta^3 T_\delta(B),
\]
where \(T_\delta\) and its fixed-order derivatives are uniformly
bounded, and \(T_\delta(0)=T_\delta(1)=0\).
It follows that \(E=\delta^3\mathcal E\).
The function \(\mathcal E\) is a smooth expression in \(B,B_Z\)
and the fixed \(\Pi_\delta,\Pi_\delta'\), with bounded coefficients.
It vanishes when \(B=S(\,\cdot-\zeta_B)\).
This use of Taylor's formula is an estimate of an exact remainder;
no term is omitted from \(g\).

The projected primitive in
\eqref{eq:burgers-projected-budget} is \(\delta^3\mathcal K(Z,\tau)\),
where
\begin{align*}
 \mathcal K={}&\left(\tfrac12-\tfrac1a\right)\mathcal R_Z
                   +k(2B-1)\mathcal R+\mathcal E\\
 &-2k\int_{-\infty}^Z
   \left\{B_Z\mathcal R-
       \left(\int B_Z\mathcal R\,\mathrm dZ\right)
                                   \rho(Z-\zeta_B)\right\}\,\mathrm dZ.
\end{align*}
The zero integral of the integrand is essential. Its primitive has
an \(L^2\) bound by its exponentially weighted \(L^1\) norm.
The short-time derivative bounds and the product rule consequently
give
\[
 \|\partial_Z^j\mathcal K\|_2
       \leq C(\tau+\delta^2)^{-(2j+3)/4},
          \quad 0\leq\tau\leq1,\quad j=0,1,2.
\]
For example the leading term for \(j=0\) is
\(\mathcal R_Z\), with exponent \(3/4\); the integral term has the
smaller exponent \(1/2\).
For \(\tau\geq1\), all these norms decay exponentially by
Lemma~\ref{lem:burgers-decay} and the stationary correction.
Scaling back, the time-integrated norm of the \(j\)-th physical
derivative is at most
\[
 C\delta^{j+1/2}
 \left(1+\int_0^1(\tau+\delta^2)^{-(2j+3)/4}\,\mathrm d\tau\right).
\]
These bounds are \(C\sqrt\delta,C\delta,C\delta\) for \(j=0,1,2\).
Their sum proves \eqref{eq:burgers-projected-budget}.

Finally subtract the time derivative of the exact limiting shock.
Its time derivative is nonpositive, and thus
\[
 \|(a_t)_+\|_\infty
 \leq s\delta^2\|B_Z-S'(\,\cdot-\zeta_B)\|_\infty
                                  +\delta^3\|B_\tau\|_\infty.
\]
After rescaling time, the first term is integrable uniformly:
its short-time singularity is at most
\((\tau+\delta^2)^{-1/2}\).
The second contributes at most
\(C\delta\int_0^1(\tau+\delta^2)^{-1}\,\mathrm d\tau+C\delta\).
The positive lower bound for \(a\) proves \eqref{eq:burgers-expansion}.
\end{proof}

Proposition~\ref{prop:burgers-primitive} gives a small projected
primitive residual and an $O(\delta)$ total mean variation.
We now correct this mean while preserving both end states.

\subsection{The causal conservation correction}
The conservation correction consists of a weak-profile translation
and a left-moving heat field. The latter will be matched to the strong
layer in Section~\ref{sec:wave-response}.

Keep the scalar lift $(a,b)$ of Lemma~\ref{lem:scalar-lift}, with end states
$(1,0)$ and $(1+\delta,-s\delta)$. Assume the differentiations and integrals below are justified. Write
\[
 R_0(t)=\int_{\mathbb R}r(x,t)\,\mathrm dx,\quad J(t)=R_0'(t),
 \quad c=\sqrt2,\quad
 m(t)=-\frac{R_0(t)}{c+s},\quad \zeta(t)=\frac{m(t)}{\delta}.
\]
Here $R_0$ denotes an integral of the reference defect and is unrelated to the strong end volume $R$.
Choose a smooth rapidly decaying function $\rho$ with
$\int_{\mathbb R}\rho=1$, and set
\[
 \rho_\delta(x,t)=\delta\rho\big(\delta(x-st-\zeta(t))\big),
 \qquad S(x,t)=m'(t)\rho_\delta(x,t).
\]
Let $q$ solve the prescribed scalar heat equation
\begin{equation}\label{eq:causal-heat-correction}
 q_t-cq_x=\tfrac12q_{xx}+S,\qquad
 q(x,0)=m(0)\rho_\delta(x,0),
 \qquad w=cq+\tfrac12q_x .
\end{equation}
In particular $\int q=m(t)$. Define
\[
 \begin{gathered}
 A(x,t)=a(x-\zeta(t),t),\quad B(x,t)=b(x-\zeta(t),t),\\
 r^\zeta(x,t)=r(x-\zeta(t),t),
 \quad \bar V=A+q,\quad \bar U=B+w .
 \end{gathered}
\]

\begin{lemma}[Exact conservation repair]\label{lem:causal-conservation-repair}
Suppose $\bar V>0$. For this reference, put
\[
 f=\bar V_t-\bar U_x,\qquad
 g=\bar U_t+p(\bar V)_x-(\bar U_x/\bar V)_x .
\]
Both defects have zero spatial integral. More precisely, let
\[
 P_\rho(x,t)=\int_{-\infty}^x\rho_\delta(y,t)\,\mathrm dy,\qquad
 G_0(x,t)=\int_{-\infty}^x
       \{g_{\rm w}(y-\zeta(t),t)-J(t)\rho_\delta(y,t)\}\,\mathrm dy ,
\]
and define the full nonlinear flux difference
\begin{align*}
 \mathcal{N}={}&p(A+q)-p(A)+c^2q\\
 &+\left(1-\frac1{A+q}\right)w_x
       +\frac{B_xq}{A(A+q)} .
\end{align*}
Then the primitives of $f$ and $g$ are exactly
\begin{align}
 \mathcal{F}&=m'(t)\left(P_\rho-\frac{A-1}{\delta}\right),
       \label{eq:causal-mass-primitive}\\
 \mathcal{G}&=G_0-s\mathcal{F}-\zeta'(t)r^\zeta
                      +\tfrac12S-\tfrac14q_{xx}+\mathcal{N}.
       \label{eq:causal-momentum-primitive}
\end{align}
Every displayed term tends to zero at both spatial ends when the stated decays hold. No pressure term has been linearized in \eqref{eq:causal-momentum-primitive}.
\end{lemma}
\begin{proof}
The heat lift satisfies
\[
 q_t-w_x=S,\qquad
 w_t-c^2q_x-w_{xx}=cS+\tfrac12S_x-\tfrac14q_{xxx}.
\]
Thus $f=-\zeta' A_x+S$, giving \eqref{eq:causal-mass-primitive}.
Substitution into the full momentum equation gives
\[
 g=g_{\rm w}^\zeta-\zeta'B_x+cS+\tfrac12S_x
                         -\tfrac14q_{xxx}+\mathcal{N}_x.
\]
Use $J=-(c+s)m'$, $\zeta'=m'/\delta$, and
$B=-s(A-1)+r^\zeta$ to take its primitive. This is
\eqref{eq:causal-momentum-primitive}.
Alternatively the two mean identities follow directly from
\[
 -\zeta'\delta+m'=0,\qquad
 J+s\delta\zeta'+cm'=0.
\]
These identities also explain why a phase change alone would not repair both conservation laws.
\end{proof}

The proof of this lemma only uses \(a_t=b_x\),
\(b=-s(a-1)+r\), and \(\int g_{\rm w}=\mathrm d(\int r)/\mathrm dt\).
It therefore applies without alteration to the Burgers-corrected
pair of Proposition~\ref{prop:burgers-primitive}, when \(g_{\rm w}\)
denotes that pair's exact momentum residual.

\subsection{Estimates for the repaired weak exterior}
\begin{proposition}[Complete residual budget for the weak reference alone]
\label{prop:weak-complete-reference}
Apply the conservation repair to the pair of
Proposition~\ref{prop:burgers-primitive}. Use a Gaussian for \(\rho\),
centered at \(\zeta_B\) in the scaled variable; thus in the present
coordinates
\[
 \rho_\delta(x,t)=\frac{\delta}{\sqrt{2\pi}}
 \exp\!\left[-\frac12
       \{\delta(x-st-\zeta(t))-\zeta_B\}^2\right].
\]
For sufficiently small \(\delta\), the resulting reference satisfies
\begin{align}
 \tfrac12\leq\bar V\leq2,\qquad
 \int_0^\infty\|(\bar V_t/\bar V)_+\|_\infty\,\mathrm dt&\leq C,
                  \label{eq:weak-reference-expansion}\\
 \int_0^\infty
      (\|\mathcal F\|_{H^2}+\|\mathcal G\|_{H^2})\,\mathrm dt
       &\leq C\sqrt\delta .\label{eq:weak-reference-budget}
\end{align}
Both residual means vanish, as in
Lemma~\ref{lem:causal-conservation-repair}.
The constants are independent of \(\delta\), but depend on the
scaled Burgers data bounds. The reference has the two weak-wave end states.
\end{proposition}
\begin{proof}
The previous proposition and its pointwise estimates give
\begin{align*}
 M:=|m(0)|+\int_0^\infty|m'|&\leq C\delta,&
 \sup|m|&\leq C\delta,& m(\infty)&=0,\\
 \int_0^\infty t|m'(t)|\,\mathrm dt&\leq C\delta^{-1},&
 |m'(t)|&\leq C\delta^3e^{-\mu\delta^2t}
                         \quad(t\geq\delta^{-2}).
\end{align*}
In particular \(\zeta=m/\delta\) is bounded and
\(\int|\zeta'|\leq C\). All constants here and below may be enlarged.
The first-moment bound follows by scaling the integrable function
\(\tau|\int B_Z\mathcal R|\).

We record the heat estimates needed for the nonlinear flux.
Put \(\xi=x+ct\). The heat correction is a signed superposition of
Gaussians with masses \(m(0)\) and \(m'(\tau)\,\mathrm d\tau\),
variances \(t-\tau+\delta^{-2}\), and centers
\[
 Y(\tau)=(c+s)\tau+\zeta(\tau)+\zeta_B/\delta.
\]
Its total eventual signed mass is zero, because \(m(\infty)=0\).
For \(j\leq4\) the elementary Gaussian derivative norms imply
\[
 \|\partial_x^j q(t)\|_\infty\leq C\delta^{j+2},
 \qquad
 \|\partial_x^j q(t)\|_2\leq C\delta^{j+3/2}.
\]
For \(t\geq\delta^{-2}\) there are in addition the following two
alternative bounds:
\begin{align*}
 \|\partial_x^j q(t)\|_\infty
 &\leq C\min\{\delta t^{-(j+1)/2},
                    \delta^{-1}t^{-(j+2)/2}\}
                         +C\delta^{j+2}e^{-\mu_1\delta^2t},\\
 \|\partial_x^j q(t)\|_2
 &\leq C\min\{\delta t^{-(2j+1)/4},
                    \delta^{-1}t^{-(2j+3)/4}\}
                         +C\delta^{j+3/2}e^{-\mu_1\delta^2t}.
\end{align*}
To check them, split emission times at \(t/2\). On the earlier part
the heat age is comparable with \(t+\delta^{-2}\), giving the first
bound in each minimum. For the second, subtract the Gaussian with
center \(Y(0)\) and variance \(t+\delta^{-2}\), and use zero total
eventual mass. The center difference is bounded by \(C(1+\tau)\);
the variance difference is \(\tau\). The mean-value formula and
the displayed first moment give the additional spatial derivative
and the factor \(\delta^{-1}\). The un-emitted mass and emission
times greater than \(t/2\) are bounded by the exponentially small
tail, giving the last terms.

These estimates, split into
\([0,\delta^{-2}]\), \([\delta^{-2},\delta^{-4}]\), and
\([\delta^{-4},\infty)\), imply
\begin{equation}\label{eq:heat-quadratic-budget}
 \sum_{i+j\leq4}\int_0^\infty
       \|(\partial_x^i q)(\partial_x^j q)\|_2\,\mathrm dt\leq C\delta,
 \qquad
 \int_0^\infty\|q_t\|_\infty\,\mathrm dt
                         \leq C\delta(1+|\log\delta|).
\end{equation}
For the largest quadratic contribution,
\(\|q^2\|_2\leq\|q\|_\infty\|q\|_2\). Its three integrals are
bounded respectively by \(C\delta^{3/2}\), \(C\delta\), and
\(C\delta\); every differentiated product is smaller.
For the second estimate use \(q_t=cq_x+\tfrac12q_{xx}+S\).
The middle interval for \(q_x\) gives \(\delta|\log\delta|\);
the other terms and intervals have bounded integrals of order
\(\delta\) or smaller.
Ordinary heat smoothing also gives
\begin{equation}\label{eq:heat-linear-budget}
 \int_0^\infty(\|q_{xx}\|_{H^2}+\|S\|_{H^2})\,\mathrm dt
                                      \leq C\delta^{3/2}.
\end{equation}
Indeed the time integral of the \(L^2\) norm of the \(n\)-th
derivative of a Gaussian of initial variance \(\delta^{-2}\)
is \(C_n\delta^{n-3/2}\) for \(n\geq2\). Multiply this by the
total absolute source mass \(M\).
We record this for higher derivatives as well, since the later
velocity commutator needs derivatives through order six:
\begin{equation}\label{eq:heat-all-derivative-budget}
 \int_0^\infty\|\partial_x^nq(t)\|_2\,dt
       \leq C_n M\delta^{n-3/2},\qquad n\geq2.
\end{equation}
For each emission time \(\tau\), translation of its center has
no effect on the spatial norm, and its heat evolution satisfies
\[
 \|\partial_x^nG_{t-\tau+\delta^{-2}}\|_2
       =C_n(t-\tau+\delta^{-2})^{-(2n+1)/4}.
\]
Integrate first over \(t\geq\tau\), then against
\(|m'(\tau)|\,d\tau\), and include the initial mass \(|m(0)|\).
Minkowski's inequality and Tonelli's theorem prove
\eqref{eq:heat-all-derivative-budget}. This estimate uses
absolute source mass and requires no cancellation at infinite time.

There is a better bound for the overlap with the right-moving weak
wave than the product of global suprema. For a fixed sufficiently
small \(\gamma>0\), put
\[
 W_\gamma(x,t)=e^{\gamma\{\delta(x-st)-\zeta_B\}} .
\]
Choose \(\gamma\) smaller than the weight exponent in
Lemma~\ref{lem:burgers-decay} and the exponential rates of the
stationary correction and limiting profile. The weighted
variation controls the left tail of \(B\) itself, by integration
of \(B_Z\) from \(-\infty\). The weighted pointwise estimates
proved using \eqref{eq:burgers-data-five} control its derivatives
through order four. They give
\[
 |A-1|+\sum_{j=1}^3|\partial_x^j A|
               +\sum_{j=1}^3|\partial_x^j B|
                         \leq C\delta W_\gamma .
\]
Here \(B(x,t)\) denotes the shifted reference velocity from the
conservation-repair construction, not the scaled Burgers unknown.
These derivatives also have unweighted bounds \(C\delta\).
To check the highest derivative here, return temporarily to the
scaled Burgers notation
\(\mathcal R=\tfrac12 B_Z-kB(1-B)\).
The third physical derivative of its flux
\(r=\delta^2\mathcal R\) contains
\(\tfrac12\delta^5\partial_Z^4B\). On \(0\leq\tau\leq1\),
its weighted supremum is bounded by
\[
 C\delta^5(\tau+\delta^2)^{-2}\leq C\delta.
\]
Every other term in that third derivative contains
derivatives of \(B\) with total order at most three, and has
bound \(C\delta^5(\tau+\delta^2)^{-3/2}\leq C\delta^2\).
The product \(B(1-B)\) has zero end values and the same
one-sided tail control. The exact stationary correction
has uniform exponential derivative bounds.
For \(\tau\geq1\), use the limiting profile and exponentially
decaying remainder instead. The bounded phases change these
weighted estimates only by fixed factors.
Thus the displayed velocity bound includes the highest
derivative needed in the twice-differentiated viscosity flux.
Multiplying each heat kernel by \(W_\gamma\) completes a square.
The relative velocity \(c+s>0\) gives, for small \(\delta\),
\[
 \|W_\gamma\partial_x^j q(t)\|_2
 \leq C\delta^{j+1/2}
   \left\{|m(0)|e^{-\kappa\delta t}
       +\int_0^t e^{-\kappa\delta(t-\tau)}|m'(\tau)|\,\mathrm d\tau
   \right\}.
\]
For derivatives, transfer them to the initial Gaussian before
applying the weighted heat bound. The harmless diffusion factor
\(e^{C\delta^2(t-\tau)}\) is absorbed by the relative-motion decay.
Consequently
\begin{equation}\label{eq:heat-transverse-budget}
 \int_0^\infty\|W_\gamma\partial_x^j q\|_2\,\mathrm dt
                                    \leq C\delta^{j+1/2}.
\end{equation}

In the exact nonlinear flux \(\mathcal N\), write the pressure term
as \([p'(A)+c^2]q\) plus its full quadratic Taylor remainder.
The coefficient of the first term and its first two derivatives
are bounded by \(C\delta W_\gamma\); all volume denominators stay
away from zero. Equations
\eqref{eq:heat-quadratic-budget}--\eqref{eq:heat-transverse-budget}
and the product rule now give
\[
 \int_0^\infty\|\mathcal N\|_{H^2}\,\mathrm dt\leq C\delta .
\]
This includes the terms \(q w_x\), \((A-1)w_x\), and \(B_xq\).
The product bounds through total derivative order four control
the differentiated products with \(w_x=cq_x+\tfrac12q_{xx}\).
Thus viscosity has
not been dropped from this estimate.

The shifted projected primitive \(G_0\) has the same
\(L^1_tH^2_x\) bound as in
Proposition~\ref{prop:burgers-primitive}.
Moreover the transition bracket in
\eqref{eq:causal-mass-primitive} has \(H^2\) norm at most
\(C\delta^{-1/2}\), uniformly in time, and
\(\sup_t\|r(t)\|_{H^2}\leq C\delta\).
Both statements follow from
\eqref{eq:burgers-short-derivatives} and scaling; in the bracket
the two end values cancel. Hence
\[
 \int\|\mathcal F\|_{H^2}\,\mathrm dt\leq C\sqrt\delta,
 \qquad
 \int|\zeta'|\|r^\zeta\|_{H^2}\,\mathrm dt\leq C\delta .
\]
Substitute all these bounds into
\eqref{eq:causal-momentum-primitive} to prove
\eqref{eq:weak-reference-budget}.
Finally, \(a=1+O(\delta)\), \(q=O(\delta^2)\), and
\(\int|\zeta'|\|a_x\|_\infty\leq C\delta\).
Combine \eqref{eq:burgers-expansion} and
\eqref{eq:heat-quadratic-budget} to obtain
\eqref{eq:weak-reference-expansion}.
\end{proof}

\subsection{The incoming trace along the strong core}
There is a useful bound for the part of this known correction that reaches the strong core. It involves a time integral along the core path, rather than the time integral of a spatial supremum.
\begin{lemma}[Small cumulative incoming signal for the prescribed correction]\label{lem:causal-trace}
Let
$M=|m(0)|+\int_0^\infty|m'(t)|\,\mathrm dt<\infty$,
$0<\delta\leq1$, and $x_{\rm c}(t)=a_1-s_Rt$.
For each fixed integer $j\geq0$,
\begin{align}
 \sup_{t\geq0}\|\partial_x^j q(t)\|_\infty
       &\leq C_j\delta^{j+1}M,\label{eq:causal-sup}\\
 \int_0^\infty|\partial_x^j q(x_{\rm c}(t),t)|\,\mathrm dt
       &\leq\frac{C_j\delta^j M}{c-s_R}.
       \label{eq:causal-trace}
\end{align}
In particular
\begin{equation}\label{eq:causal-trace-variation}
 \int_0^\infty
 \left|\frac{\mathrm d}{\mathrm dt}q(x_{\rm c}(t),t)\right|
          \,\mathrm dt\leq C_R\delta M .
\end{equation}
The same trace-variation bound holds with $q$ replaced by $w$.
All constants here are independent of the source location $st+\zeta(t)$.
\end{lemma}
\begin{proof}
The heat semigroup is a contraction in $L^\infty$, and
$\|\partial_x^j\rho_\delta\|_\infty
       =\delta^{j+1}\|\rho^{(j)}\|_\infty$,
which gives \eqref{eq:causal-sup} by Duhamel's formula.
For the trace estimate, put $h=c-s_R>0$ and denote the heat kernel of
$\partial_t-\tfrac12\partial_{xx}$ by $K(t,x)$.
For every real $y$ one has
\[
 \int_0^\infty K(t,y+ht)\,\mathrm dt
       =\frac1h\exp\{-h(y+|y|)\}\leq\frac1h .
\]
This follows by integrating
$(2\pi t)^{-1/2}\exp(-(y+ht)^2/(2t))$.
The same bound holds for a source emitted at any time $\tau$, after translating time and the initial offset. Apply it to the absolute values in Duhamel's formula for $\partial_x^j q$ and use
$\|\partial_x^j\rho_\delta\|_1=\delta^j\|\rho^{(j)}\|_1$.
Tonelli's theorem proves \eqref{eq:causal-trace}.
Finally, along this path,
\[
 \frac{\mathrm d}{\mathrm dt}q(x_{\rm c}(t),t)
   =(c-s_R)q_x+\tfrac12q_{xx}+S .
\]
Use the trace estimates for $j=1,2$ and
$\int|S(x_{\rm c}(t),t)|\,\mathrm dt
\leq\delta\|\rho\|_\infty\int|m'|$.
Differentiate the same identity in $x$ to treat
$w=cq+\tfrac12q_x$. This proves \eqref{eq:causal-trace-variation}.
\end{proof}

For $M\leq C_R\delta$, the returning correction has amplitude
$O_R(\delta^2)$, cumulative core trace $O_R(\delta)$, and total
trace variation $O_R(\delta^2)$. These bounds provide the data for
the strong-layer response in the next section. The complete initial
matching is established in Proposition~\ref{prop:complete-reference-handoff}.

\section{The returning and outgoing responses}\label{sec:wave-response}
The heat correction is coupled to the strong layer on its right.
The resulting outgoing wave is then transferred to an evolution
adapted to the weak shock. Both steps retain the conservation defects.

\subsection{The strong-layer boundary response}
We retain the incoming heat field to the right of the strong core
and determine its outgoing response by a half-line boundary problem.

\begin{proposition}[A strong-core response to a prescribed returning correction]
\label{prop:strong-return-robin}
Fix \(R>1\), \(c=\sqrt2\), and put
\[
 n(m)=u_--f(R,m),\qquad
 \sigma(m)=-\sqrt{\frac{p(m)-p(R)}{R-m}} .
\]
Let \(q_t-cq_x=\tfrac12q_{xx}+S\) be a smooth causal correction
as in Lemma~\ref{lem:causal-trace}, with total source
mass variation at most \(M\). Its density is a fixed
Schwartz function at scale \(\delta^{-1}\).
Prescribe \(X(0)=X_0\). On \(y>0\) consider
\begin{align}
 z_t+(c-\sigma(m))z_y&=\tfrac12z_{yy},\notag\\
 X'&=\sigma(m),\qquad m=1+q(X,t)+z(0,t), \label{eq:return-robin-evolution}\\
 \tfrac12z_y(0,t)&=\mathcal{B}(z(0,t);\eta(t)),\qquad
 \eta(t)=(q(X,t),q_x(X,t)), \label{eq:return-robin-boundary}\\
 \mathcal{B}(z;\eta)&=n(1+\eta_1+z)+cz-c\eta_1-\tfrac12\eta_2 .
 \notag
\end{align}
Assume smooth compatible initial \(z\) with
\(\|z(0)\|_{W^{2,1}}+\|z(0)\|_{W^{1,\infty}}+
\|z(0)\|_{H^1}\leq C_0\delta M\).
For \(0<\delta\leq\delta_R\) and sufficiently small
\(M\leq M_*(R,C_0)\) this system has
a global classical solution, with
\begin{align}
 \sup_t\bigl(\|z\|_\infty+\|z_y\|_\infty+\operatorname{TV}_y z\bigr)
       &\leq C_R\delta M, \label{eq:return-small-shape}\\
 \sup_t\|z\|_1+\int_0^\infty |z(0,t)|\,\mathrm dt
       +\sup_t|X(t)-X_0+s_Rt|&\leq C_R M, \label{eq:return-mass-phase}\\
 \int_0^\infty\left\{|m'|+|z_y(0,t)|
       +\int_0^\infty e^{-\kappa y}|z_y(y,t)|\,\mathrm dy\right\}\mathrm dt
       &\leq C_R\delta M, \label{eq:return-core-budget}\\
 \int_0^\infty\|z_{yy}(t)\|_2^2\,\mathrm dt
       &\leq C_R\delta^2 M^2. \label{eq:return-second-derivative}
\end{align}
Here \(\kappa>0\) is fixed depending on \(R\).
The right states
\[
 P=1+q(x,t)+z(x-X,t),\quad
 Q=cq+\tfrac12q_x-cz+\tfrac12z_y,\qquad x>X(t),
\]
match \((R,u_-)\) at \(X(t)\) by the exact nonlinear
Rankine--Hugoniot conditions.
This proposition constructs a prescribed reference response;
it makes no assumption about a trace of the true solution.
\end{proposition}
\begin{proof}
At the base state let \(s=s_R\). Direct differentiation gives
\[
 n'(1)=\frac{s^2+c^2}{2s},\qquad
 \mathcal{B}_z-(c-\sigma)
       =n'(m)+\sigma(m)=\frac{c(m)^2-\sigma(m)^2}{-2\sigma(m)}>0.
\]
The last quantity is bounded below by a fixed positive constant
near \(m=1\). The boundary root \(z_e(\eta)\) is smooth and
\(|z_e|\leq C_R|\eta|\).
The scalar maximum principle and
\(\|q\|_\infty+\|q_x\|_\infty\leq C\delta M\)
give \(\|z\|_\infty\leq C_R\delta M\), initially on the
local classical interval. Differentiating in \(y\), the same
maximum principle bounds \(z_y\): its Dirichlet value is
\(2\mathcal{B}\), of size \(C_R\delta M\).

Bootstrap \(|X-X_0+st|\leq1\). The straight-path occupation
estimate used in Lemma~\ref{lem:causal-trace} remains
valid in this tube. To see this without assuming a constant
interface speed, majorize each translated initial or source
density by
\(\sup_{|h|\leq1}|\partial_x^j\rho_\delta(\,\cdot+h)|\).
Its \(L^1\) norm is at most \(C_j\delta^j\), so Tonelli's
argument gives
\[
 \int_0^\infty|\partial_x^j q(X(t),t)|\,\mathrm dt
       \leq C_R\delta^j M,\qquad 0\leq j\leq3.
\]
Along this path
\[
 \eta_1'=(c+X')q_x+\tfrac12q_{xx}+S,\qquad
 \eta_2'=(c+X')q_{xx}+\tfrac12q_{xxx}+S_x.
\]
The source supremum bounds then give
\(\int|\eta|\leq C_R M\) and
\(\operatorname{TV}_t\eta\leq C_R\delta M\).

Kato's inequality for \(z\) gives
\[
 \frac{\mathrm d}{\mathrm dt}\|z\|_1
       +d_R|z(0,t)|\leq C_R|\eta(t)|.
\]
Hence \(\sup\|z\|_1+\int|z(0,t)|\leq C_R M\).
Since \(|\sigma(m)+s|\leq C_R(|\eta_1|+|z(0,t)|)\),
the phase bound improves the tube bootstrap for small \(M\).
For \(J=z_y\), the boundary identity and the equation imply
\[
 \frac{\mathrm d}{\mathrm dt}
       \{\operatorname{TV}_y z+|z(0,t)-z_e(\eta(t))|\}
       \leq |z_e'(\eta(t))|.
\]
Indeed the boundary term in the Kato inequality for \(J\)
is \(-\operatorname{sgn}(J(0,t))z_t(0,t)\), and
\(\operatorname{sgn}J(0,t)=\operatorname{sgn}(z(0,t)-z_e)\).
This proves the total variation bound in
\eqref{eq:return-small-shape}.

For the stronger local estimate put \(Z=z_t\), with time
derivatives taken at fixed \(y\), and
\(I(t)=\int_0^\infty e^{-\kappa y}|Z|\,\mathrm dy\).
The differentiated problem is
\[
 Z_t+\beta Z_y=\tfrac12Z_{yy}+\sigma'(t)z_y,\qquad
 \tfrac12Z_y(0)=\mathcal{B}_z Z(0)+\mathcal{B}_\eta\eta',
 \quad \beta=c-\sigma,\quad
 \sigma'=\sigma_m(\eta_1'+Z(0)).
\]
Weighted Kato, a sufficiently small fixed \(\kappa\), and
\(\operatorname{TV}_y z\leq C_R\delta M\) give
\[
 I'+a_R I+d_R|Z(0,t)|\leq C_R|\eta'(t)|.
\]
The term \(C_R\delta M|Z(0,t)|\) has been absorbed here.
The assumed initial norms give \(I(0)\leq C_R\delta M\).
Moreover, at each time
\[
 z_y(y,t)=-2\int_y^\infty e^{-2\beta(t)(r-y)}Z(r,t)\,\mathrm dr .
\]
This follows by solving
\(\tfrac12(z_y)_y-\beta z_y=Z\), with the bounded solution at
infinity. It bounds both \(|z_y(0,t)|\) and the weighted
integral of \(|z_y|\) by \(C_R I(t)\). Time integration proves
\eqref{eq:return-core-budget}.

The unweighted Kato calculation for the same \(Z\) also gives
\[
 \sup_{t\geq0}\|z_t(t)\|_1\leq C_R\delta M .
\]
Its boundary damping is \(\mathcal{B}_z-\beta\), and the term
\(|\sigma'|\operatorname{TV}z\) is absorbed as above.
Consequently \(\sup_t\|z_{yy}(t)\|_1\leq C_R\delta M\),
by \(z_{yy}=2z_t+2\beta z_y\).
In particular
\(\operatorname{TV}(-cz+\tfrac12z_y)\leq C_R\delta M\).

For \eqref{eq:return-second-derivative}, multiply the
differentiated spatial equation by \(z_y\). With
\(z_b=z(0,t)\), \(J_b=z_y(0,t)\), one obtains
\[
 \tfrac12\frac{\mathrm d}{\mathrm dt}\|z_y\|_2^2
       +\tfrac12\|z_{yy}\|_2^2
       +\tfrac{\beta}{2}J_b^2=-J_b z_b'.
\]
Let \(\mathcal{E}(z_b,\eta)=2\int_0^{z_b}\mathcal{B}(r;\eta)\,\mathrm dr\).
Then
\(-J_bz_b'=-\frac{\mathrm d}{\mathrm dt}\mathcal{E}
+\mathcal{E}_\eta\eta'\),
where \(\mathcal{E}\geq-C_R|\eta|^2\) and
\(|\mathcal{E}_\eta|\leq C_R|z_b|\).
The amplitude and total-variation bounds above make the
time integral of the right side \(O_R(\delta^2M^2)\).
The initial gradient norm has the same squared bound.
This proves \eqref{eq:return-second-derivative}.

Local existence and continuation follow by the boundary-flow
change of variables in Proposition~\ref{prop:robin-existence},
here with constant diffusion and the known smooth function \(q\).
The uniform amplitude and gradient bounds, and finite-time
smoothness of the prescribed source, prevent a finite continuation
failure. Finally \eqref{eq:return-robin-boundary} is precisely
\(Q(X+,t)=n(m)\). Together with \(P(X+,t)=m\) and
\(X'=\sigma(m)\), this verifies both nonlinear jump conditions.
\end{proof}

There is useful conservation information in this construction.
Let \(z^e(x,t)={\bf1}_{x>X(t)}z(x-X(t),t)\),
\(w^e={\bf1}_{x>X(t)}(-cz+\tfrac12z_y)\), and write
\[
 e(t)=(c-X')z(0,t)-\tfrac12z_y(0,t),\qquad
 Z_b(t)=\frac{\mathrm d}{\mathrm dt}z(0,t).
\]
As distributions, exactly,
\begin{align}
 z^e_t-w^e_x&=e(t)\delta_{X(t)}, \label{eq:return-emission-mass}\\
 z^e_t+cz^e_x-\tfrac12z^e_{xx}
       &=e(t)\delta_{X(t)}-\tfrac12z(0,t)\delta'_{X(t)}, \label{eq:return-emission-scalar}\\
 w^e_t-c^2z^e_x-w^e_{xx}
       &=\partial_x\!\left\{-\tfrac14{\bf1}_{x>X}z_{yy}
            +(cz(0,t)-\tfrac12z_y(0,t))\delta_X\right\}
          +(-ce-\tfrac12 Z_b)\delta_X .
          \label{eq:return-emission-momentum}
\end{align}
Here \(\delta_X\) is a Dirac measure, not the weak strength.
These distributions will only be used to calculate smoothed
reference defects. The preceding bounds give
\[
 \int|e|\leq C_R M,\qquad
 \operatorname{TV}_t z(0,t)\leq C_R\delta M.
\]
In particular a construction which keeps only \(e\delta_X\)
in the scalar emission and drops the dipole in
\eqref{eq:return-emission-scalar} changes the local matching.
The dipole has zero total mass but is retained below.

\subsection{The mean flux of the weak response}
We propagate the outgoing response by the equation obtained by
linearizing Burgers about its stationary weak profile. The estimates
below control the mean flux and the full nonlinear Navier--Stokes
defect of the lifted response.

\begin{lemma}[Variation of the mean flux of a linear Burgers response]
\label{lem:burgers-response-mean}
Let \(S(Z)=(1+e^{-2kZ})^{-1}\), \(k>0\), and solve
\[
 b_\tau+\{k(1-2S)b\}_Z=\tfrac12b_{ZZ},\qquad b(0)=b_0\in L^1(\R).
\]
Put \(r=\tfrac12 b_Z-k(1-2S)b\) and
\(\mu(\tau)=\int_\R r(Z,\tau)\,\mathrm dZ\), initially interpreting
these expressions for smooth data. Then
\begin{equation}\label{eq:burgers-response-mean}
 |\mu(0)|+\operatorname{TV}_{[0,\infty)}\mu
       \leq C_k\|b_0\|_1,\qquad \lim_{\tau\to\infty}\mu(\tau)=0.
\end{equation}
The constant is independent of the location and width of \(b_0\).
For a source \(f\in L^1_\tau L^1_Z\), the same estimate holds with
\(\|b_0\|_1+\int_0^\infty\|f(\tau)\|_1\,\mathrm d\tau\) on the right.
For the physical scaling \(Z=\delta(x-st)\), \(\tau=\delta^2t\),
the mean of the correction flux \(\delta^2r\) consequently has
initial size plus total variation at most \(C_k\delta\|b_0\|_1\).
\end{lemma}
\begin{proof}
Let \(P_0(Z)=\int_{-\infty}^Z b_0\), and denote by \(G_\tau\)
the heat kernel with diffusivity \(1/2\). The integrated equation
is \(P_\tau=\tfrac12P_{ZZ}+k\tanh(kZ)P_Z\). Direct substitution,
or conjugation by \(\cosh(kZ)\), gives
\[
 P(Z,\tau)=S(Z)(G_\tau*P_0)(Z+k\tau)
       +(1-S(Z))(G_\tau*P_0)(Z-k\tau),\qquad b=P_Z.
\]
Since \(r=P_\tau\), integration by parts gives the convergent formula
\[
 \mu(\tau)=k\int_\R b_0(y)
 \left\{(G_\tau*S^2)(y-k\tau)
       -(G_\tau*(1-S)^2)(y+k\tau)\right\}\,\mathrm dy .
\]
Each expression in braces tends to zero at fixed \(y\), by
Gaussian concentration in the corresponding drift direction.
Both are bounded by one, so dominated convergence proves the limit.
At zero this formula gives
\(\mu(0)=k\int(2S-1)b_0\).

Write \(L_\pm=\tfrac12\partial_{ZZ}\pm k\partial_Z\).
The occupation bound
\[
 \int_0^\infty G_\tau(z-y\pm k\tau)\,\mathrm d\tau\leq k^{-1}
\]
and Tonelli's theorem imply
\[
 \int_0^\infty|\mu'(\tau)|\,\mathrm d\tau
 \leq\bigl(\|L_-S^2\|_1+
                 \|L_+(1-S)^2\|_1\bigr)\|b_0\|_1.
\]
For example,
\(L_-S^2=4k^2S^2(1-S)(1-3S)\), which is integrable;
the other term is its reflection. This proves the uniform bound.
Approximation extends the formula and its variation bound to
\(L^1\) data. Duhamel's formula proves the sourced assertion:
each impulse has the same variation bound, and starting the impulse
adds at most its initial mean. The limit follows by first retaining
a finite source interval and then making the remaining
\(L^1_\tau L^1_Z\) tail small.
Finally, \(\int\delta^2r(\delta(x-st),\delta^2t)\,\mathrm dx
=\delta\mu(\delta^2t)\).
\end{proof}

\subsection{The nonlinear defect of the lifted weak response}
\begin{proposition}[A finite-time weak response with its full nonlinear defect]
\label{prop:secondary-weak-reference}
Let \(V_{\rm N}(Z)=1+\delta S(Z)+\delta^2\Pi_\delta(Z)\)
be the exactly centered weak Navier--Stokes profile constructed
above, and \(U_{\rm N}=-s(V_{\rm N}-1)\), \(s=s_\delta\).
Assume
\[
 \|b_0\|_1+\|b_0\|_{H^5}\leq M,\qquad 0<M\leq C_0\delta ,
\]
and let \(b,r\) be the homogeneous evolution of
Lemma~\ref{lem:burgers-response-mean}. Define
\[
 A(x,t)=V_{\rm N}(Z)+\delta b(Z,\tau),\qquad
 B(x,t)=-s(A(x,t)-1)+\delta^2r(Z,\tau).
\]
Then \(A_t-B_x=0\) exactly. For \(T\leq C_1\delta^{-3}\),
the momentum defect admits
\[
 B_t+p(A)_x-(B_x/A)_x=\partial_x \mathcal{G}+J(t)\rho_\delta(x-st),
 \qquad \rho_\delta(x)=\delta\rho(\delta x),\quad \int\rho=1,
\]
where \(\rho\) is any fixed smooth rapidly decreasing density, and
\begin{align}
 \int_0^T\|\mathcal{G}(t)\|_{H^2}\,\mathrm dt
   &\leq C T(\delta^{5/2}M+\delta^{3/2}M^2)
       \leq C\sqrt\delta, \label{eq:secondary-projected-budget}\\
 \int_0^\infty |J(t)|\,\mathrm dt
   &\leq C\delta M\leq C\delta^2. \label{eq:secondary-mean-budget}
\end{align}
Its positive reference expansion on this interval is bounded by
\(C T\delta^2M\leq C\). The volume bounds and fixed-order spatial
bounds required for nonlinear validation are uniform.
These are estimates for an isolated weak response; matching its
incoming data to the strong core is not part of this proposition.
\end{proposition}
\begin{proof}
The explicit potential formula in the preceding proof gives
\[
 \sup_{\tau\geq0}\bigl(\|b(\tau)\|_{H^5}
                    +\|b(\tau)\|_{W^{4,\infty}}\bigr)\leq C M.
\]
For \(0\leq\tau\leq1\), this also follows from the differentiated
linear equation and Sobolev interpolation. For \(\tau\geq1\),
differentiate the formula for \(P\): derivatives on \(S\) have
exponentially localized \(L^2\) norms and multiply bounded
convolutions of \(P_0\); all other terms are heat convolutions
of \(b_0\), whose required norms are bounded by \(C\|b_0\|_1\).
This argument allows translated or very broad initial pulses.
It bounds the required derivatives of \(r\) as well.

Put \(a_S=k(1-2S)\), so
\[
 b_\tau=r_Z,\qquad r_\tau=\tfrac12r_{ZZ}-a_S r_Z.
\]
The first identity proves the mass equation. Substitution into
the full momentum equation, without a pressure truncation, gives
\begin{align*}
 g&=\partial_x\!\left\{E+
       \delta^3(\tfrac12-A^{-1})r_Z-\delta^3a_Sr\right\}
                         +\delta^4a_S' r,\\
 E&=s^2(A-1)+p(A)-1+sA_x/A-2s\delta^2r .
\end{align*}
The exact profile equation makes the value of \(E\) at \(b=0\)
zero. Using \(2sk=3\) and \(s^2=2-3\delta+O(\delta^2)\),
its linear terms of order \(\delta^2\) cancel. Taylor's formula
with an integral remainder, on the fixed positive volume interval,
therefore gives
\[
 \|E\|_{H^2_x}\leq
     C(\delta^{5/2}M+\delta^{3/2}M^2).
\]
For clarity, the uncancelled linear terms have size
\(\delta^3(b,b_Z)\) in the scaled variable; the pressure
remainder has size \(\delta^2b^2\).
The bounded exponentially localized derivatives of
\(\Pi_\delta\) obey the same estimate. Scaling
\(\|h(\delta x)\|_2=\delta^{-1/2}\|h\|_2\), and differentiating
twice, proves the stated norm bound. The other displayed
divergence terms have norm at most \(C\delta^{5/2}M\).

The nondivergence term has mean
\[
 J(t)=\delta^3\int a_S'r\,\mathrm dZ
      =\delta^3\mu'(\delta^2t).
\]
Its mean-zero primitive after subtracting \(J\rho_\delta\)
has \(H^2_x\) norm at most \(C\delta^{5/2}M\).
Indeed \(a_S'\) is exponentially localized and \(r\) and its
needed derivatives are bounded by \(CM\); integrating in \(Z\)
and removing the mean preserves the required \(L^2_Z\) bounds.
These estimates prove \eqref{eq:secondary-projected-budget},
and Lemma~\ref{lem:burgers-response-mean} proves
\eqref{eq:secondary-mean-budget}.
Finally the profile contribution to \(A_t\) is nonpositive,
whereas the correction has supremum at most \(C\delta^2M\).
The asserted expansion and uniform bounds follow.
\end{proof}

\subsection{Conservative transfer of the outgoing response}
The preceding construction also accepts the outgoing signal of
Proposition~\ref{prop:strong-return-robin}. A distributed source
is needed, since that signal is emitted over a long interval.

\begin{proposition}[Conservative transfer from the strong response to the weak response]
\label{prop:return-to-weak-transfer}
Use \(z^e,w^e,e,z_b=z(0,t)\) from
Proposition~\ref{prop:strong-return-robin}. Fix a smooth positive
rapidly decreasing density \(\rho\) of integral one, and a smooth
exponentially decreasing kernel \(K\), also of integral one,
whose width is independent of \(\delta\).
Put \(Z=\delta(x-st-a_2)\), \(\tau=\delta^2t\),
\(\lambda(x,t)=s+\delta k(1-2S(Z))\), and solve
\begin{align}
 \widetilde z_t+(\lambda\widetilde z)_x
       &=\tfrac12\widetilde z_{xx}+f_\delta,\notag\\
 f_\delta(x,t)&=e(t)\rho_\delta(x-X(t))
                  -\tfrac12z_b(t)\rho_\delta'(x-X(t)),\label{eq:outgoing-smoothed-source}\\
 \widetilde z(0)&=\rho_\delta*z^e(0),\qquad
 \widetilde w=-\lambda\widetilde z+\tfrac12\widetilde z_x.\notag
\end{align}
Then the following statements hold.

First, the replacement preserves volume mass at every time:
\begin{equation}\label{eq:transfer-volume-mean}
 \int_\R(\widetilde z-K*z^e)\,\mathrm dx=0.
\end{equation}
The velocity excess \(D_u(t)=\int(\widetilde w-K*w^e)\) satisfies
\begin{equation}\label{eq:transfer-velocity-mean}
 |D_u(0)|+\operatorname{TV}_{[0,\infty)}D_u\leq C_R\delta M.
\end{equation}
Second, the difference of the mass defects has a primitive
\(\mathcal{F}_{\rm tr}\) with
\begin{equation}\label{eq:transfer-mass-budget}
 \int_0^\infty\|\mathcal{F}_{\rm tr}(t)\|_{H^2}\,\mathrm dt
       \leq C_R M/\sqrt\delta.
\end{equation}

To quantify the momentum difference, set
\[
 A=V_{\rm N}(Z)+\widetilde z,\qquad
 B=U_{\rm N}(Z)+\widetilde w,\qquad
 \mathcal{D}= B_t+p(A)_x-(B_x/A)_x
       -K*(w^e_t-c^2z^e_x-w^e_{xx}).
\]
There is a primitive \(\mathcal{G}_{\rm tr}\) such that
\(\mathcal{D}=\partial_x\mathcal{G}_{\rm tr}+D_u'(t)K(x-X(t))\).
If \(D_T=\sup_{t\leq T}|X(t)-st-a_2|\), then
\begin{align}
 \int_0^T\|\mathcal{G}_{\rm tr}\|_{H^2}\,\mathrm dt
 \leq C_R\bigl\{&
 T(\delta^{5/2}M+\delta^{3/2}M^2)
       +\delta M\sqrt T+M/\sqrt\delta+M \notag\\
 &+\delta M\sqrt{1+D_T+\delta^{-1}}\bigr\}.
 \label{eq:transfer-momentum-budget}
\end{align}
Thus for fixed integers \(j\geq0\), \(L=1+|\log\delta|\),
\(M\leq C\delta L^j\), and
\(T+D_T\leq C\delta^{-3}L\), these budgets tend to zero.
The nonlinear interaction of the transferred component with the
other reference fields is estimated in Section~\ref{sec:late-reference}.
\end{proposition}
\begin{proof}
Write \(\widetilde z=\delta b(Z,\tau)\). The equation for \(b\)
is the sourced linear equation in
Lemma~\ref{lem:burgers-response-mean}. Scaling and convolution
give, for \(0\leq j\leq5\),
\[
 \|b(0)\|_1+\|b(0)\|_{H^5}
   +\int_0^\infty\bigl(\|f_{\rm sc}\|_1+
                             \|f_{\rm sc}\|_{H^5}\bigr)\,\mathrm d\tau
 \leq C_R\left(\|z^e(0)\|_1+
                \int(|e|+\delta|z_b|)\,\mathrm dt\right)\leq C_R M ,
\]
where \(f_{\rm sc}=\delta^{-3}f_\delta\) in scaled coordinates.
The explicit semigroup formula and Duhamel's formula therefore
give uniform \(H^5\) and \(W^{4,\infty}\) bounds \(C_RM\) for \(b\).
The dipole in \eqref{eq:outgoing-smoothed-source} is included
in these estimates.

Both volume masses have derivative \(e(t)\) and have equal
initial values, proving \eqref{eq:transfer-volume-mean}.
Let \(M_z(t)=\int z^e\) and
\(\mu(\tau)=\int(\tfrac12b_Z-k(1-2S)b)\,\mathrm dZ\).
The exact velocity difference is
\[
 D_u(t)=(c-s)M_z(t)+\delta\mu(\delta^2t)+\tfrac12z_b(t).
\]
Use \(M_z'=e\), \(c-s=O(\delta)\),
Lemma~\ref{lem:burgers-response-mean}, and
\(\operatorname{TV}z_b\leq C_R\delta M\).
This proves \eqref{eq:transfer-velocity-mean}, including
its initial value.

Let \(P_\rho(x)=\int_{-\infty}^x\rho_\delta\) and
\(P_K(x)=\int_{-\infty}^x K\).
The mass-defect primitive is exactly
\[
 \mathcal{F}_{\rm tr}
       =e(t)(P_\rho-P_K)(x-X(t))
                  -\tfrac12z_b(t)\rho_\delta(x-X(t)).
\]
Here \(\|P_\rho-P_K\|_{H^2}\leq C\delta^{-1/2}\) and
\(\|\rho_\delta\|_{H^2}\leq C\delta^{1/2}\).
The emission estimates prove \eqref{eq:transfer-mass-budget}.

For momentum put \(a_S=k(1-2S)\) and
\(r=\tfrac12b_Z-a_Sb\). The full nonlinear computation in
Proposition~\ref{prop:secondary-weak-reference} now gives
\[
 g=\partial_x\{E+\delta^3(\tfrac12-A^{-1})r_Z-\delta^3a_Sr
                                      +\tfrac12 f_\delta\}
       +\delta^4a_S'r-\lambda f_\delta ,
\]
with the same exact \(E\). In fact
\(r_\tau=\tfrac12r_{ZZ}-a_Sr_Z+
\tfrac12(f_{\rm sc})_Z-a_S f_{\rm sc}\), which verifies
the two additional source terms without dropping them.
The first three fluxes have total \(H^2\) budget
\(CT(\delta^{5/2}M+\delta^{3/2}M^2)\).
The source flux \(f_\delta/2\) has budget at most \(C\sqrt\delta M\).

Subtract \eqref{eq:return-emission-momentum}, convolved with \(K\).
The old dispersive flux is bounded by
\[
 C\int_0^T\|z_{yy}\|_2\,\mathrm dt
       \leq C_R\delta M\sqrt T,
\]
and its boundary flux has budget
\(C_R\int(|z_b|+|z_y(0,t)|)\leq C_R M\).
For the remaining sources, write
\[
 -\lambda f_\delta+ceK(\,\cdot-X)
       =ce(K-\rho_\delta)(\,\cdot-X)
           -(\lambda-c)e\rho_\delta(\,\cdot-X)
           +\tfrac12\lambda z_b\rho_\delta'(\,\cdot-X).
\]
The first mean-zero primitive costs \(CM/\sqrt\delta\).
For the last two terms, remove their means at \(X(t)\).
Their primitive norms are at most
\(C\sqrt\delta(|e|+|z_b|)\): use
\(|\lambda-c|\leq C\delta\),
\(|\lambda_x|\leq C\delta^2\), and the spatial scale
\(\delta^{-1}\). Their means are retained in \(D_u'\).
The term \(\tfrac12 Z_b K(\,\cdot-X)\) is also retained there.

The mean-zero part of \(\delta^4a_S'r\), projected at the
weak center, costs \(CT\delta^{5/2}M\).
Its mean \(j_h(t)=\delta^3\int a_S'r\) obeys
\(\int|j_h|\leq C\delta M\). Indeed
\[
 \mu'(\tau)=\int a_S'r-\int a_S f_{\rm sc},
\]
and the mean-variation lemma bounds both terms on the right
after time integration. Moving its projection from the weak
center to \(X(t)\) costs at most
\[
 C\int_0^T |j_h(t)|
              \sqrt{1+|X(t)-st-a_2|+\delta^{-1}}\,\mathrm dt .
\]
This gives the last term of
\eqref{eq:transfer-momentum-budget}.
All omitted means are exactly \(D_u'\), since spatial fluxes
have zero integral and both end states are unchanged.
\end{proof}

\subsection{The outgoing field near the strong core}
\begin{lemma}[Small cumulative response on the strong side]
\label{lem:outgoing-strong-side}
For the outgoing response \(\widetilde z\) of
Proposition~\ref{prop:return-to-weak-transfer}, choose a fixed
sufficiently small \(\epsilon>0\). For \(0\leq j\leq4\),
\begin{equation}\label{eq:outgoing-strong-side}
 \int_0^\infty
  \|e^{-\epsilon\delta(x-X(t))}
                \partial_x^j\widetilde z(x,t)\|_2\,\mathrm dt
       \leq C_R M\delta^{j-1/2}.
\end{equation}
Here the source density \(\rho\) may be chosen Gaussian;
more generally it suffices that its required exponentially
weighted derivative norms are finite.
In particular
\[
 \int_0^\infty\|\widetilde z(t)\|_{H^2(x<X(t)+L)}
                  \,\mathrm dt\leq C_{R,L}M/\sqrt\delta
\]
for every fixed \(L\). This controls the linear pressure
coefficient error on the whole strong-side half-line,
not just on a fixed core.
\end{lemma}
\begin{proof}
In coordinates \(y=x-X(t)\), the conservative transport
velocity is \(\beta(y,t)=\lambda(X(t)+y,t)-X'(t)\).
For small \(\delta,M\),
\(\beta\geq h_R>0\),
\(|\beta_y|\leq C\delta^2\), and its \(j\)-th spatial
derivative is \(O(\delta^{j+1})\), \(j\geq1\).
Set \(u(y,t)=\widetilde z(X(t)+y,t)\) and
\(Y_j=\|e^{-\epsilon\delta y}\partial_y^j u\|_2\).
Multiplication of the equation for \(u\) by
\(e^{-2\epsilon\delta y}u\) gives
\[
 \tfrac12(Y_0^2)'
 \leq\int e^{-2\epsilon\delta y}
       (\epsilon^2\delta^2-\epsilon\delta\beta
                                     -\tfrac12\beta_y)u^2\,\mathrm dy
       +Y_0\|e^{-\epsilon\delta y}f_\delta\|_2 .
\]
The omitted diffusion term is nonpositive. Hence, for a fixed
\(\kappa_R>0\),
\[
 Y_0'+\kappa_R\delta Y_0
       \leq\|e^{-\epsilon\delta y}f_\delta\|_2 .
\]
Weighted approximation justifies this calculation for the
unbounded weight; its finite initial and source norms give
the required limit.
The source is centered at \(y=0\), so
\[
 \int_0^\infty
 \|e^{-\epsilon\delta y}\partial_y^j f_\delta\|_2\,\mathrm dt
 \leq C\delta^{j+1/2}\int(|e|+\delta|z_b|)\,\mathrm dt
 \leq C_R M\delta^{j+1/2}.
\]
Its initial smoothed pulse satisfies
\(Y_j(0)\leq C\delta^{j+1/2}\|z^e(0)\|_1\):
the unsmoothed pulse is supported on \(y\geq0\), where
the weight is at most one.
Time integration proves the assertion for \(j=0\).

Differentiate the conservative equation \(j\) times.
The additional coefficient multiplying \(\partial_y^j u\)
is \(O(\delta^2)\) and is absorbed by the same damping.
Every lower derivative of order \(\ell<j\) is multiplied
by a coefficient \(O(\delta^{j-\ell+2})\). Thus
\[
 Y_j'+\kappa_R\delta Y_j
 \leq\|e^{-\epsilon\delta y}\partial_y^j f_\delta\|_2
        +C_j\sum_{\ell<j}\delta^{j-\ell+2}Y_\ell .
\]
Induction and time integration prove
\eqref{eq:outgoing-strong-side}. Restricting the weight to
\(x<X(t)+L\) gives the stated half-line estimate.
\end{proof}

The crude expansion estimate \(CT\delta^2M\) is not needed on
the longer time interval. Compression of the main weak profile
absorbs the localized part of the response.
\subsection{Expansion over the late comparison interval}
\begin{lemma}[Expansion bound on polynomially long response intervals]
\label{lem:secondary-expansion}
For the sourced weak reference \(A\) in
Proposition~\ref{prop:return-to-weak-transfer}, and any fixed
\(N>0\), \(T\leq\delta^{-N}\), there are fixed \(C,c_0>0\)
such that, for sufficiently small \(M\),
\[
 \int_0^T\|(A_t/A)_+\|_\infty\,\mathrm dt
 \leq C M\{1+\log(1+\delta^2T)\}
               +C\delta^2T M e^{-c_0/\sqrt\delta}.
\]
In particular this bound tends to zero when
\(M\leq C\delta(1+|\log\delta|)^j\), with \(j,N\) fixed.
\end{lemma}
\begin{proof}
For one impulse of \(L^1\cap H^5\) size \(m\), differentiate
the explicit potential formula of
Lemma~\ref{lem:burgers-response-mean}. Writing
\(g_\pm=(G_\tau*b_0)(Z\pm k\tau)\), one has
\[
 b_Z=S''(G_\tau*P_0(Z+k\tau)-G_\tau*P_0(Z-k\tau))
       +2S'(g_+-g_-)+S(g_+)_Z+(1-S)(g_-)_Z .
\]
The first two terms are bounded by \(CmS'\).
The remaining terms are bounded by \(Cm/(1+\tau)\).
Differentiation once more, or use of the linear equation,
gives the same decomposition for \(b_\tau\), with a localized
bound \(CmS'\) and a remainder \(Cm/(1+\tau)\).
These estimates hold also at small \(\tau\) by the \(H^5\) bound.
Duhamel's formula sums them for the source impulses, whose
total \(L^1\cap H^5\) norm is at most \(CM\).

On \(|Z|\leq\delta^{-1/2}\), the exact weak profile ODE gives
\(V_{{\rm N},Z}\geq\frac12\delta S'\) for small \(\delta\).
For completeness, integrate the logarithmic profile-ratio
equation: its coefficients differ from those of \(S\) by
\(O(\delta)\), and its centered initial value by \(O(\delta)\);
the derivative ratio is \(1+O(\delta+\delta|Z|)\) on this strip.
Consequently the term \(-s\delta V_{{\rm N},Z}\) in \(A_t\)
absorbs every localized contribution of size \(C\delta^2MS'\)
when \(M\) is small. Outside the strip those contributions
are at most \(C\delta^2M e^{-c_0/\sqrt\delta}\).
The remaining contribution of an impulse of age \(\tau\)
is at most \(C\delta^2m/(1+\tau)\).
Integrate with \(\mathrm dt=\delta^{-2}\mathrm d\tau\) and
sum the impulses. The direct source contribution
\(\delta^3 f_{\rm sc}\) costs at most \(C\delta M\).
Uniform positive volume bounds complete the proof.
\end{proof}

The transfer produces a velocity excess with total variation
\(O(\delta M)\). The two phase equations are nonsingular:
if a replacement has zero volume mean and velocity mean \(D_u\),
adding translations \(\xi_1,\xi_2\) of the two base profiles
with
\[
 \xi_1=-\frac{D_u}{(s_R+s_\delta)(R-1)},\qquad
 \xi_2=-\frac{D_u}{(s_R+s_\delta)\delta}
\]
cancels both means exactly. Their total variations are
\(O(\delta M)\) and \(O(M)\), respectively. The primitive
cost of joining the two moving mass sources is bounded by
\(C\delta M\sqrt{1+D_T+\delta^{-1}}\).
Proposition~\ref{prop:late-mean-repair} estimates the full nonlinear
flux created by these translations.

\section{The complete late reference}\label{sec:late-reference}
\subsection{Assembly and conserved excesses}
We now assemble the late reference and check its two
conservation means before estimating its full nonlinear residual.

Let \((a,b)\) be the primary weak exterior of
Proposition~\ref{prop:burgers-primitive}, so
\(b=-s(a-1)+r_{\rm w}\).
Use its causal repair from
Proposition~\ref{prop:weak-complete-reference}, writing the heat
mass as \(\mathfrak m(t)\) to distinguish it from the core state:
\[
 \begin{gathered}
 R_{\rm w}(t)=\int r_{\rm w},\qquad
 \mathfrak m=-R_{\rm w}/(c+s),\quad
 \zeta=\mathfrak m/\delta,\\
 q_t-cq_x=\tfrac12q_{xx}+S_q,\quad
 S_q=\mathfrak m'\rho_\delta,\quad
 w_q=cq+\tfrac12q_x .
 \end{gathered}
\]
In particular \(\int q=\mathfrak m\).
Drive Proposition~\ref{prop:strong-return-robin} by this \(q\),
and transfer its outgoing component as in
Proposition~\ref{prop:return-to-weak-transfer}.
For this late construction choose the transfer density \(\rho\)
to be the fixed Gaussian as well. This permitted choice gives
the exponential moments used in the relaxation estimates below.
Let \(H_X={\bf1}_{x>X(t)}\), and let \(K(t)\) be the
equal-area kernel for the instantaneous strong shock with
states \(R,m(t)\). It has integral one and first moment zero.
Define
\begin{align}
 V_{\rm L}&=K(t)*\{R+(1-R)H_X+H_Xq\}
                      +(a^\zeta-1)+\widetilde z,\notag\\
 U_{\rm L}&=K(t)*\{u_-(1-H_X)+H_Xw_q\}
                      +b^\zeta+\widetilde w .
 \label{eq:assembled-late-reference}
\end{align}
The old outgoing heat \(K*z^e,K*w^e\) has been replaced everywhere
by \(\widetilde z,\widetilde w\), which respond to the weak profile.

\begin{proposition}[Exact means of the assembled late reference]
\label{prop:late-reference-means}
Write \(X_{\rm ref}(t)=X_{\rm ref}(0)-s_Rt\) for the equal-area
location of the original strong profile,
\(D=X-X_{\rm ref}\), \(Q_\ell=\int_{-\infty}^{X(t)}q\), and
\(M_z=\int z^e\). Let
\[
 M_a=\int(a-V_2)\,\mathrm dx
\]
where \(V_2\) is the original moving weak profile; this number
is constant. Let \(E_v,E_u\) be the spatial integrals of
\((V_{\rm L}-V,U_{\rm L}-U)\), with the original composite
\((V,U)\) as reference. Then, exactly,
\begin{align}
 E_v&=(R-1)D-Q_\ell+M_z+M_a,\label{eq:assembled-volume-mean}\\
 E_u&=u_-D-cQ_\ell-\tfrac12q(X,t)
                    -sM_z+\delta\mu(\delta^2t)-sM_a .
                    \label{eq:assembled-velocity-mean}
\end{align}
Their variations obey
\begin{align}
 E_v'&=-\int_{-\infty}^{X(t)}S_q(x,t)\,\mathrm dx,
                        \label{eq:assembled-volume-variation}\\
 \operatorname{TV}_{[0,T]} E_u
       &\leq C_R\delta M+
          C_R\int_0^T\int_{-\infty}^{X(t)}|S_q|\,\mathrm dx\,\mathrm dt .
                        \label{eq:assembled-velocity-variation}
\end{align}
The constants do not grow with \(T\).
For the Gaussian primary source, if the initial gap at this
late stage is at least \(K_0\delta^{-1}|\log\delta|\), its
left-source integral in these bounds is at most
\(C_N M\delta^N\) for every fixed \(N\), for small \(\delta\).
\end{proposition}
\begin{proof}
Convolution with \(K(t)\) preserves the mass of integrable
functions and the excess mass of a step: the latter uses its
zero first moment. The corresponding assertion for velocity
uses the same kernel, since the profile velocity is affine
in its volume. Also
\[
 \int(a^\zeta-V_2)=M_a-\mathfrak m,\qquad
 \int(b^\zeta-U_2)=-sM_a-c\mathfrak m .
\]
For the second identity use
\((c+s)\mathfrak m+R_{\rm w}=0\).
The outgoing transfer has \(\int\widetilde z=M_z\) and
\(\int\widetilde w=-sM_z+\delta\mu\).
Finally \(\int_{X}^\infty w_q=c(\mathfrak m-Q_\ell)-q(X,t)/2\).
These facts give both mean formulas.

For a direct derivative check, let \(q_0=q(X,t)\),
\(q_{x0}=q_x(X,t)\), \(z_b=z(0,t)\), and \(z_{yb}=z_y(0,t)\).
Then
\[
 Q_\ell'=(c+X')q_0+\tfrac12q_{x0}+\int_{-\infty}^X S_q,
 \quad M_z'=(c-X')z_b-\tfrac12z_{yb},\quad D'=X'+s_R.
\]
The nonlinear mass jump condition cancels every term in
\eqref{eq:assembled-volume-mean} except the left-source integral.

It is useful to compute the velocity mean before the outgoing
transfer:
\[
 E_u^{\rm free}=u_-D-cQ_\ell
                -\tfrac12q_0-cM_z-\tfrac12z_b-sM_a,
 \qquad E_u=E_u^{\rm free}+D_u .
\]
Put \(m=1+q_0+z_b\), \(\sigma=X'\), and
\(\mathcal{N}(m)=p(m)-p(1)+c^2(m-1)\).
The two exact jump conditions give
\begin{equation}\label{eq:assembled-mean-cancellation}
 (E_u^{\rm free})'
 =-\mathcal{N}(m)
       +\tfrac12(\sigma-c)q_{x0}
       +\tfrac12(\sigma+c)z_{yb}
       -\tfrac12m'
       -c\int_{-\infty}^{X}S_q .
\end{equation}
For example substitute the preceding formulas for \(Q_\ell'\)
and \(M_z'\), and use
\(\sigma(n(m)-u_-)=p(m)-p(R)\) and
\(s_Ru_-=p(1)-p(R)\). This verifies the sign and retains
the quadratic pressure remainder.
Now \(|\mathcal{N}(m)|\leq C_R|m-1|^2\),
\(\sup|m-1|\leq C_R\delta M\), and
\(\int|m-1|\leq C_RM\).
The other trace integrals in
\eqref{eq:assembled-mean-cancellation} are \(O_R(\delta M)\).
Add \(\operatorname{TV}D_u\leq C_R\delta M\) to prove
\eqref{eq:assembled-velocity-variation}.

For the final assertion, the source is centered at the weak
wave, up to its bounded causal shift. The strong path has a
bounded \(O_R(M)\) displacement and travels to the left.
Consequently the source left tail is bounded by
\[
 C|\mathfrak m'(t)|
   \exp\{-c\delta^2(d_{\rm late}+(s+s_R)t-C_R)^2\}.
 \]
Integrate \(|\mathfrak m'|\leq M\).
If \(\delta d_{\rm late}\geq K_0|\log\delta|\), this Gaussian
tail is smaller than \(C_N\delta^N\) for every fixed \(N\).
\end{proof}

\subsection{The nonlinear interaction flux}
\begin{lemma}[The full flux cross term in the assembled reference]
\label{lem:assembled-flux-cross}
Use the components of \eqref{eq:assembled-late-reference}.
Let \(N=(V_{\rm N},(U_{\rm N})_x)\) denote the final exact
weak profile of the primary exterior, and set
\[
 \mathcal J(v,d)=p(v)-d/v,\qquad {\bf e}=(1,0).
\]
In this lemma each pair has volume as its first component and
the spatial velocity derivative as its second. Define
\begin{align*}
 C&=(K*P,(K*Q)_x),&
 W&=(a^\zeta+q,(b^\zeta+w_q)_x),\\
 O&=(V_{\rm N}+\widetilde z,(U_{\rm N}+\widetilde w)_x),&
 h&=(q+K*z^e,(w_q+K*w^e)_x),\\
 A_{\rm L}&=(V_{\rm L},(U_{\rm L})_x).
\end{align*}
The exact flux discrepancy is
\begin{equation}\label{eq:assembled-cross-definition}
 \mathcal{C}_{\rm L}=\mathcal J(A_{\rm L})-\mathcal J(C)
       -\mathcal J(W)-\mathcal J(O)+\mathcal J(N)
       +\mathcal J({\bf e})+D\mathcal J({\bf e})h .
\end{equation}
Let \(d_{\rm L}\) be the distance from \(X(0)\) to the final
weak-profile center at time zero of this late construction.
For \(T\geq1\), sufficiently small \(\delta,M\), and a
nonnegative \(d_{\rm L}\) large enough to dominate the bounded
scaled phase offsets, one has
\begin{equation}\label{eq:assembled-cross-budget}
 \int_0^T\|\mathcal{C}_{\rm L}\|_{H^2}\,\mathrm dt
 \leq C_R\left\{\delta^{-1/2}e^{-\kappa_R\delta d_{\rm L}}
                 +M/\sqrt\delta+T\delta^{3/2}M^2\right\}.
\end{equation}
This estimates the pressure and viscosity together, with the
full nonlinear constitutive functions.
\end{lemma}
\begin{proof}
Put \(t_o=(\widetilde z,\widetilde w_x)\),
\(z_o=(K*z^e,(K*w^e)_x)\), and \(D=C-{\bf e}-h\).
The volume and derivative components in these definitions obey
\(A_{\rm L}=W+t_o+D\) exactly. Therefore
\begin{equation}\label{eq:assembled-flux-decomposition}
\begin{aligned}
 \mathcal{C}_{\rm L}={}&
 \{\mathcal J(W+t_o+D)-\mathcal J(W+t_o)
              -\mathcal J({\bf e}+h+D)+\mathcal J({\bf e}+h)\}\\
 &+\{\mathcal J(W+t_o)-\mathcal J(W)
              -\mathcal J(N+t_o)+\mathcal J(N)\}\\
 &-\{\mathcal J({\bf e}+h)-\mathcal J({\bf e})
                                      -D\mathcal J({\bf e})h\}.
\end{aligned}
\end{equation}
All intervening volumes stay in a fixed positive interval.
Their spatial derivatives through order two, and the second
components and their derivatives, are uniformly bounded.
Each line of \eqref{eq:assembled-flux-decomposition} is estimated
by the following mixed-difference bound.
For pairs \(B,F,G\), write
\[
 \mathfrak M(B;F,G)=\mathcal J(B+F+G)-\mathcal J(B+F)
                         -\mathcal J(B+G)+\mathcal J(B).
\]
It is exactly the integral of
\(D^2\mathcal J(B+\theta F+\eta G)[F,G]\) over
\(0\leq\theta,\eta\leq1\). In the present case
\[
 \mathcal J_{vv}=6v^{-4}-2dv^{-3},\qquad
 \mathcal J_{vd}=v^{-2},\qquad \mathcal J_{dd}=0.
\]
The derivatives of these coefficients through spatial order two
are bounded on the stated positive volume and derivative range.
Consequently, with the Euclidean norm for pairs,
\begin{equation}\label{eq:assembled-mixed-product}
 |\partial_x^j\mathfrak M(B;F,G)|
   \leq C_R\sum_{r+s\leq j}
           |\partial_x^rF|\,|\partial_x^sG|,
             \qquad 0\leq j\leq2.
\end{equation}
The coefficient derivatives here involve at most fourth partial
derivatives of \(\mathcal J\), all bounded on this range.
The same bound with \(F=G\) holds for the quadratic remainder
\(\mathcal J(B+F)-\mathcal J(B)-D\mathcal J(B)F\), by its
integral Taylor formula. Thus a global bound is
\(C_R\|F\|_{W^{2,\infty}}\|G\|_{H^2}\), or the bound with
\(F,G\) interchanged. Local versions follow by integrating
\eqref{eq:assembled-mixed-product} on the indicated half-line
or with the indicated weight. These are estimates of the exact
flux, including its mixed volume--velocity-derivative terms.

Here are the norms needed in applying that formula. Convolution,
the outgoing variation bounds, and the heat estimates give
\[
 \|h\|_{W^{2,\infty}}+\|t_o\|_{W^{2,\infty}}\leq C_R\delta M,
 \qquad \|h\|_{H^2}+\|t_o\|_{H^2}\leq C_R\sqrt\delta M .
\]
For example the unintegrated outgoing velocity has supremum
\(C_R\delta M\), \(L^1\) norm \(C_RM\), and total variation
\(C_R\delta M\); derivatives after convolution can be placed
on \(K\). These observations give the asserted bounds also
for the velocity-derivative component of \(h\).
It follows that the last line of
\eqref{eq:assembled-flux-decomposition} contributes at most
\(C_RT\delta^{3/2}M^2\).

The primary weak transient satisfies
\begin{equation}\label{eq:primary-transient-integral}
 \int_0^\infty\left(
   \|a^\zeta-V_{\rm N}\|_{H^2}
      +\|b^\zeta-U_{\rm N}\|_{H^3}\right)\mathrm dt
       \leq C\delta^{-3/2}.
\end{equation}
To check the powers, the undifferentiated volume term has
norm \(O(\delta^{1/2})\) over a time \(O(\delta^{-2})\).
For its \(j\)-th derivative on \(0\leq\tau\leq1\), use
\(\delta^{j+1/2}(\tau+\delta^2)^{-(2j-1)/4}\)
from Lemma~\ref{lem:burgers-decay}.
The derivatives in the lifted velocity require \(j\leq4\);
their time integrals are no larger than the displayed bound.
After \(\tau=1\), the exponential estimates apply.
The bounded phase \(\zeta\), with its exponentially decaying
late tail, satisfies the same estimate.
Multiplying \eqref{eq:primary-transient-integral} by
\(\|t_o\|_{W^{2,\infty}}\leq C_R\delta M\) treats the
transient part of \(W-N\) in the second line of
\eqref{eq:assembled-flux-decomposition}.
Its remaining part is \((q,(w_q)_x)\), whose \(H^2\) norm
is \(O(\sqrt\delta M)\). Thus that line costs
\(C_R(M/\sqrt\delta+T\delta^{3/2}M^2)\).

The first line of \eqref{eq:assembled-flux-decomposition}
requires spatial localization, since the strong plateau is
bounded but does not belong to \(L^2(\R)\). Write
\[
 \Sigma=K*\{R+(1-R)H_X\},\qquad
 \Upsilon=K*\{u_-(1-H_X)\}.
\]
Then
\[
 D=(\Sigma-1,\Upsilon_x)
       +((K-I)q,(K-I)(w_q)_x)
       -(K*((1-H_X)q),(K*((1-H_X)w_q))_x).
\]
The first term is bounded on \(x<X\) and decreases
exponentially on \(x>X\); its derivatives have the same
core localization. On the strong side the other terms are
uniformly bounded, and
\[
 W+t_o-{\bf e}-h=(a^\zeta-1,(b^\zeta)_x)+t_o-z_o .
\]
The primary weak part has integrated \(H^2\) norm
\(C\delta^{-1/2}e^{-\kappa_R\delta d_{\rm L}}\) on this
side and in the exponentially weighted core.
Indeed its one-sided scaled exponential bounds give
\(C\sqrt\delta e^{-\kappa_R\delta(d_{\rm L}+(s+s_R)t)}\)
for the needed physical norms. The small-time derivative
bounds in Lemma~\ref{lem:burgers-decay} preserve this upper
bound through the fixed derivative orders used here.
More explicitly, in the coordinate \(Z=\delta(x-Y(t))\),
choose a fixed small \(\gamma>0\). The weighted short-time
bounds, followed by the long-time exponential bounds, give
\[
 \sup_{t\geq0}\left\{
   \|e^{-\gamma Z}(a^\zeta-1)\|_{H^2_x}
       +\|e^{-\gamma Z}(b^\zeta)_x\|_{H^2_x}
                  \right\}\leq C_R\sqrt\delta .
\]
For a volume derivative of order \(j\geq1\), the largest
short-time norm is
\(\delta^{j+1/2}(\delta^2)^{-(2j-1)/4}=\delta\).
The lifted velocity uses derivatives of \(B\) through order
four; its flux part of derivative order \(j\leq3\) has
largest norm
\(\delta^{j+3/2}(\delta^2)^{-(2j+1)/4}=\delta\).
Both are smaller than \(\sqrt\delta\).
On \(x<X(t)+O_R(1)\), extraction of the weight gives the
displayed tail factor. An exponentially weighted core is
handled by splitting its right tail and decreasing \(\gamma\).
Time integration supplies the factor \(\delta^{-1}\).
Lemma~\ref{lem:outgoing-strong-side} bounds the corresponding
time integral for \(t_o\) by \(C_RM/\sqrt\delta\).
For \(z_o\) it is at most \(C_RM\): use
\[
 |z(y,t)|\leq |z(0,t)|+\int_0^y|z_y(r,t)|\,\mathrm dr
\]
inside the exponential kernel, and then
\eqref{eq:return-mass-phase}--\eqref{eq:return-core-budget};
the same calculation for the lifted velocity uses
the weighted \(z_t\) estimate.

On the right side, the nonlocalized remainder of \(D\)
has an integrable \(H^2\) norm at most \(C_RM\).
For \((K-I)q\), the zero first moment represents it as
a localized convolution of \(q_{xx}\). More precisely, write
\(K-I=N_{xx}\) in distributions; the two vanishing moments
give a uniformly exponentially localized \(N\). Since
\(w_q=cq+q_x/2\), Young's inequality gives
\[
 \|(K-I)q\|_{H^2}+
        \|(K-I)(w_q)_x\|_{H^2}
       \leq C_R\sum_{n=2}^6\|\partial_x^nq\|_2.
\]
Equation~\eqref{eq:heat-all-derivative-budget} bounds its time
integral by \(C_RM\sqrt\delta\). In particular the highest
derivative in this use of the viscosity is accounted for.
The portion convolved from \(x<X\)
has an exponential kernel at the core. The causal heat
occupation estimate bounds its time integral by \(C_RM\),
including derivatives placed on \(K\).
Finally
\(\|W+t_o-{\bf e}-h\|_{W^{2,\infty}}\leq C_R\delta\).
Apply the mixed Taylor formula on the two half-lines,
with a fixed smooth partition at the core. To collect the
estimates explicitly, denote the three braced expressions
in \eqref{eq:assembled-flux-decomposition} by
\(\mathcal C_1,\mathcal C_2,\mathcal C_3\),
respectively, so that
\(\mathcal C_{\rm L}=\mathcal C_1+\mathcal C_2-\mathcal C_3\).
The preceding bounds and
\eqref{eq:assembled-mixed-product} give
\begin{align*}
 \int_0^T\|\mathcal C_1\|_{H^2}\,dt
   &\leq C_R\{\delta^{-1/2}e^{-\kappa_R\delta d_{\rm L}}
                   +M/\sqrt\delta+M+\delta M\},\\
 \int_0^T\|\mathcal C_2\|_{H^2}\,dt
   &\leq C_R(\delta M)
                         \{\delta^{-3/2}+T\sqrt\delta M\},\\
 \int_0^T\|\mathcal C_3\|_{H^2}\,dt
   &\leq C_RT(\delta M)(\sqrt\delta M).
\end{align*}
In the first line the four terms are, in order, the primary
tail, the transferred outgoing wave on the strong side,
the old outgoing core contribution, and the right-side
remainder of \(D\). In the second line the two terms are
the primary transient and the incoming heat component.
Since \(0<\delta\leq1\), their sum proves
\eqref{eq:assembled-cross-budget}.
\end{proof}

\subsection{The projected residual of the complete reference}
\begin{proposition}[Projected full nonlinear residual of the late reference]
\label{prop:late-projected-residual}
For the reference \eqref{eq:assembled-late-reference}, let
\(K_X(x,t)=K(x-X(t),t)\). There exist primitives \(F_{\rm L},G_{\rm L}\)
such that its full Navier--Stokes defects are
\[
 (V_{\rm L})_t-(U_{\rm L})_x=(F_{\rm L})_x+E_v'K_X,\qquad
 (U_{\rm L})_t+p(V_{\rm L})_x-
        ((U_{\rm L})_x/V_{\rm L})_x=(G_{\rm L})_x+E_u'K_X .
\]
For \(T\geq1\), put
\(D_T=\sup_{t\leq T}|X(t)-Y(t)|\), where \(Y(t)\) is the
final weak-profile center. If
\(\delta d_{\rm L}\geq K_0|\log\delta|\), the total budget is
\begin{align}
 \int_0^T(\|F_{\rm L}\|_{H^2}+\|G_{\rm L}\|_{H^2})\,\mathrm dt
 \leq C_R\bigl\{&
 \sqrt\delta+M/\sqrt\delta
       +T(\delta^{5/2}M+\delta^{3/2}M^2)\notag\\
 &+\delta M\sqrt{1+T+D_T+\delta^{-1}}
       +\delta^{-1/2}e^{-\kappa_R\delta d_{\rm L}}\bigr\}.
 \label{eq:late-projected-full-budget}
\end{align}
An arbitrarily small algebraic Gaussian leakage term has
been absorbed in this bound. The reference has uniform
positive volume and the spatial bounds required for
Proposition~\ref{prop:two-defect-validation}.
On polynomial time intervals \(T\leq\delta^{-N}\),
its accumulated positive expansion is bounded by
\[
 C_R+C_RM\{1+\log(1+\delta^2T)\}
                     +C_R\delta^2TM e^{-c_R/\sqrt\delta}.
 \]
This proposition leaves the explicitly displayed mean sources;
they cannot be omitted in applying nonlinear validation.
\end{proposition}
\begin{proof}
Let \(P,Q\) be the strong piecewise fields, now including
both \(q\) and the outgoing free heat \(z\), and let
\(h_R=q+z\) on \(x>X(t)\).
They satisfy \(P_t-Q_x=H_XS_q\).
Using only the regular stress on each side, their exact
momentum residual is
\[
 Q_t+\partial_x\{p(P)-D_{\rm reg}\}
       =cH_XS_q+\partial_x(H_XL_R)+j_0(t)\delta_X ,
\]
where
\begin{align*}
 L_R&=\tfrac12S_q-\tfrac14(h_R)_{xx}
      +p(1+h_R)-p(1)+c^2h_R
                        +(1-(1+h_R)^{-1})Q_x,\\
 j_0&=-\mathcal{N}(m)+\tfrac12(\sigma-c)q_x(X,t)
             +\tfrac12(\sigma+c)z_y(0,t)-\tfrac12m'.
\end{align*}
To verify the interface coefficient, first integrate the
regular exterior flux to \(X+\). The stress jump contributes
\(-Q_x(X+)/m\). The mass equations and both nonlinear jump
conditions then give the displayed \(j_0\); it is the same
cancellation as \eqref{eq:assembled-mean-cancellation}.
Here is the explicit trace calculation. With all right-hand
traces evaluated at \(X+\),
\[
 j_0=-\frac{Q_x}{m}-L_R(X+)
     =-\mathcal{N}(m)-cq_x+cz_y
                       -\tfrac14(q_{xx}+z_{yy})-\tfrac12 S_q.
\]
On the moving interface the two scalar equations give
\[
 m'=(c+\sigma)q_x+(\sigma-c)z_y
                         +\tfrac12(q_{xx}+z_{yy})+S_q .
\]
Substitution proves the stated formula: the source trace and
the second spatial derivatives combine into the term \(-m'/2\).
In particular \(\int|j_0|\leq C_R\delta M\).

Apply the profile-kernel identity, now retaining \(K*(H_XS_q)\)
in mass and \(cK*(H_XS_q)\) in momentum.
To specify its primitives, let \(\mathcal M\) be the localized
double primitive of \(K_t\), as in
Lemma~\ref{lem:profile-kernel}, and denote the strong smoothing
commutator by \(\mathcal C_{\rm core}\). Set
\[
 F_C=\mathcal M*P_x,\qquad
 G_C=\mathcal M*Q_x+K*(H_XL_R)+\mathcal C_{\rm core}.
\]
Thus, with \(V_C=K*P\) and \(U_C=K*Q\), exactly
\begin{align*}
 (V_C)_t-(U_C)_x&=(F_C)_x+K*(H_XS_q),\\
 (U_C)_t+\partial_x\mathcal J(V_C,(U_C)_x)
   &=(G_C)_x+cK*(H_XS_q)+j_0K_X.
\end{align*}
The parameter-derivative primitives cost
\(C_R\int|m'|\leq C_R\delta M\).
The commutator in Lemma~\ref{lem:kernel-commutator} costs
\(C_R(\delta M+T\delta^2M^2)\). Its hypotheses hold because
subtracting the matched steps leaves continuous exterior errors,
smooth on each side of \(X\), with integrable regular derivatives;
in particular these errors are locally absolutely continuous.
Moreover,
the regular exterior volume and velocity both have variation
\(C_R\delta M\), including the unweighted \(z_t\) estimate
proved above. Its core variation budget follows from the
weighted \(z_t,z_y\) estimates and the incoming heat traces.
The \(L_R\) flux after convolution has budget at most
\[
 C_R\{M\sqrt\delta+\delta M\sqrt T+T\delta^{3/2}M^2\}.
\]
Here the pressure remainder is bounded by
\(\|h_R\|_\infty\|h_R\|_2\leq C_R\delta^{3/2}M^2\).
The viscosity product uses the same small supremum and
the \(L^2\) derivative estimates; \(z_{yy}\) is integrated
by Cauchy--Schwarz using
\eqref{eq:return-second-derivative}.
Spatial derivatives through \(H^2\) may be placed on \(K\).

We now assemble the remaining defect primitives. Write
\((V_W,U_W)=(a^\zeta+q,b^\zeta+w_q)\), and denote its
two defect primitives from
Lemma~\ref{lem:causal-conservation-repair} by \(F_W,G_W\).
The incoming heat pair satisfies
\begin{equation}\label{eq:late-incoming-linear-defect}
 \begin{aligned}
 q_t-(w_q)_x&=S_q,\\
 (w_q)_t-c^2q_x-(w_q)_{xx}&=cS_q+\partial_x H_q,
       \qquad H_q=\tfrac12S_q-\tfrac14q_{xx}.
 \end{aligned}
\end{equation}
Both terms in \(H_q\) follow by differentiating
\(w_q=cq+q_x/2\) and using the heat equation.

Let \(F_{\rm tr},G_{\rm tr}\) be the primitives in
Proposition~\ref{prop:return-to-weak-transfer}, with the
current kernel \(K(t)\). That proposition places \(K\)
outside the time derivative of the old outgoing pair.
Differentiating the actual convolution therefore also requires
\[
 B_v=\partial_x^{-1}(K_t*z^e)=\mathcal M_x*z^e,\qquad
 B_u=\partial_x^{-1}(K_t*w^e)=\mathcal M_x*w^e.
\]
The zero integral of \(K_t\) makes these localized primitives.
The uniform kernel bounds and the outgoing \(L^1\) bounds give
\[
 \|B_v\|_{H^2}+\|B_u\|_{H^2}\leq C_RM|m'|,
 \qquad
 \int_0^T(\|B_v\|_{H^2}+\|B_u\|_{H^2})\,dt
                                      \leq C_R\delta M^2.
\]
The transfer estimates hold with this current kernel because
their bounds use uniform spatial kernel norms; its time
variation has been isolated in \(B_v,B_u\).

The remaining distributed source is
\(K*(H_XS_q)-S_q\). Put
\[
 I_\ell(t)=\int_{-\infty}^{X(t)}S_q(x,t)\,dx,\qquad
 \Phi_S=\partial_x^{-1}
       \{K*(H_XS_q)-S_q-E_v'K_X\},\qquad E_v'=-I_\ell.
\]
The integrand defining \(\Phi_S\) has zero integral.
Adding the strong, weak, and transferred defects, and subtracting
the incoming pair in \eqref{eq:late-incoming-linear-defect}, gives
the following exact choices:
\begin{equation}\label{eq:late-assembled-primitives-explicit}
 \begin{aligned}
 F_{\rm L}&=F_C+F_W+F_{\rm tr}-B_v+\Phi_S,\\
 G_{\rm L}&=G_C+G_W+G_{\rm tr}-B_u-H_q
                                  +\mathcal C_{\rm L}+c\Phi_S,\\
 E_u'&=j_0+D_u'+cE_v'.
 \end{aligned}
\end{equation}
Here \(\mathcal C_{\rm L}\) is precisely the full flux
difference in \eqref{eq:assembled-cross-definition}:
the flux of the subtracted linear increment is
\(D\mathcal J({\bf e})(q,(w_q)_x)=-c^2q-(w_q)_x\),
and the same formula applies to the old outgoing increment.
The last line of \eqref{eq:late-assembled-primitives-explicit}
also agrees with the independent mean calculation in
Proposition~\ref{prop:late-reference-means}.

The cancellation of \(H_q\) follows from the causal-repair
formula \eqref{eq:causal-momentum-primitive}, which reads
in the present notation
\[
 G_W=G_{W,0}-sF_W-\zeta' r_{\rm w}^{\zeta}
                                      +H_q+\mathcal N_W,
\]
where \(G_{W,0}\) is its shifted projected primitive and
\(\mathcal N_W\) is its full nonlinear flux correction.
Thus the two heat-flux terms cancel exactly in \(G_W-H_q\).
The heat estimates also give the separate bound
\[
 \int_0^T\|H_q\|_{H^2}\,dt\leq C_RM\sqrt\delta,
\]
using \eqref{eq:heat-all-derivative-budget} for \(q_{xx}\)
and the source-density bounds for \(S_q\). Hence estimating
these terms separately yields the same claimed budget.

The mean-zero part of \((K-I)S_q\) has an integrable
primitive bounded by \(CM\delta^{3/2}\), by the two
vanishing moments of \(K-I\). Projecting the Gaussian
left tail at \(X\) costs at most its exponentially small
weighted mass times \(C\delta^{-1/2}\).
These estimates control \(\Phi_S\). Finally apply
Lemma~\ref{lem:assembled-flux-cross} to \(\mathcal C_{\rm L}\).
Collecting the weak-reference and transfer budgets with
the preceding bounds in
\eqref{eq:late-assembled-primitives-explicit} proves
\eqref{eq:late-projected-full-budget}.

For the geometric bounds, the strong convolution has positive
volume, while every added component is \(O(\delta)\) or
\(O(\delta M)\); its fixed spatial derivatives are bounded.
The translated strong step has a nonpositive time derivative
after convolution, apart from kernel variation
\(C_R|m'|\). The truncated incoming heat contributes at most
\(\|q_t\|_\infty+C_R|q(X,t)|+C_RM|m'|\) to the positive
time derivative; its time integral is bounded by
\(C_R\delta(1+|\log\delta|)+C_RM\).
Combine the stationary weak compression with
\(\widetilde z_t\) using Lemma~\ref{lem:secondary-expansion}.
The remaining primary weak transient has
\[
 \int_0^\infty
       \|\partial_t(a^\zeta-V_{\rm N})\|_\infty\,\mathrm dt\leq C.
\]
Indeed its translating derivative gives the integrable scaled
bound \((\tau+\delta^2)^{-1/2}\) up to \(\tau=1\);
the diffusion term gives
\(\delta\int_0^1(\tau+\delta^2)^{-1}\mathrm d\tau\).
The later terms decay exponentially, and the causal shift
is controlled by \(\int|\mathfrak m'|\).
This proves the expansion estimate. Any unbounded-in-time
pointwise parameter speed enters only through an integrable
term \(C_R(|m'|+|\mathfrak m'|)\), as permitted by the
validation variant following
Proposition~\ref{prop:two-defect-validation}.
\end{proof}

The mean repair must use profiles based at the current core
locations. Let \((S_1,T_1)(x-X(t))\) be the fixed \(R\)-to-\(1\)
profile, centered by equal area, and let
\((S_2,T_2)(x-Y(t))=(V_{\rm N},U_{\rm N})\).
Define
\[
 \xi_1=-\frac{E_u+sE_v}{(s_R+s)(R-1)},\qquad
 \xi_2=\frac{s_RE_v-E_u}{(s_R+s)\delta}.
\]
For \(i=1,2\), let \((\Delta S_i,\Delta T_i)\) denote the
difference between this profile translated by \(\xi_i(t)\)
and the profile at its unshifted current location. Put
\begin{equation}\label{eq:late-mean-repaired-reference}
 V_{\rm R}=V_{\rm L}+\Delta S_1+\Delta S_2,\qquad
 U_{\rm R}=U_{\rm L}+\Delta T_1+\Delta T_2 .
\end{equation}
The two excess means are then exactly zero. Basing the first
translation at a different, fixed phase instead of \(X(t)\)
would leave a persistent strong-profile shape discrepancy;
that is why its location is specified here.

\subsection{Removal of the two excess means}
\begin{proposition}[Nonlinear cost of the two mean-removing translations]
\label{prop:late-mean-repair}
Let \(A_1=\sup_{t\leq T}|\xi_1(t)|\),
\(A_2=\sup_{t\leq T}|\xi_2(t)|\), and
\(\Lambda=\int_0^T\int_{-\infty}^{X(t)}|S_q|\,\mathrm dx\,\mathrm dt\).
Assume \(A_1+\delta A_2\) is sufficiently small depending on \(R\).
Let \(\varepsilon_{\rm L}\) denote the right side of
\eqref{eq:late-projected-full-budget}.
Both defects of \eqref{eq:late-mean-repaired-reference}
have zero means and primitives with total budget at most
\begin{align}
 \varepsilon_{\rm R}\leq C_R\bigl\{
 \varepsilon_{\rm L}
   &+(\delta M+\Lambda)
                 \sqrt{1+D_T+\delta^{-1}+A_2}\notag\\
   &+A_1M/\sqrt\delta
                 +A_2\sqrt\delta+T\delta^{5/2}A_2M\bigr\}.
 \label{eq:late-repaired-full-budget}
\end{align}
The reference retains uniform positive volume and spatial
bounds. Its accumulated positive expansion on polynomial
time intervals is bounded by the bound in
Proposition~\ref{prop:late-projected-residual} plus
\(C_RM+C_R(\delta M+\Lambda)\).
In particular, if
\[
 M\leq C\delta,\quad A_1\leq C\delta,\quad A_2\leq C,\qquad
 T+D_T\leq C\delta^{-3}(1+|\log\delta|),
\]
and \(d_{\rm L}\geq K_0\delta^{-1}|\log\delta|\) with \(K_0\)
large enough, then
\begin{equation}\label{eq:late-repaired-log-budget}
 \varepsilon_{\rm R}\leq C_R\sqrt\delta(1+|\log\delta|),
 \qquad
 \int_0^T\|((V_{\rm R})_t/V_{\rm R})_+\|_\infty\,\mathrm dt\leq C_R .
\end{equation}
These bounds concern the entire nonlinear residual, including
the translation cross terms.
\end{proposition}
\begin{proof}
The variation formulas in
Proposition~\ref{prop:late-reference-means} give
\[
 \operatorname{TV}\xi_1+\delta\operatorname{TV}\xi_2
       \leq C_R(\delta M+\Lambda).
\]
Let \(\Theta_1=(S_1(x-X-\xi_1)-R)/(1-R)\),
\(\Theta_2=(S_2(x-Y-\xi_2)-1)/\delta\), and
\(P_K(x,t)=\int_{-\infty}^xK_X\).
The primitive added by the time derivatives in the mass
equation is exactly
\[
 (R-1)\xi_1'(\Theta_1-P_K)
       -\delta\xi_2'(\Theta_2-P_K)
       -(X'+s_R)\Delta S_1 .
\]
For momentum it is
\[
 s_R(R-1)\xi_1'(\Theta_1-P_K)
       +s\delta\xi_2'(\Theta_2-P_K)
       -(X'+s_R)\Delta T_1 .
\]
Here \(E_v'K_X,E_u'K_X\) have been included and canceled
using the differentiated mean equations.
The strong profile follows the moving location \(X(t)\);
the last term in each expression is its retained speed
mismatch. Since \(\int|X'+s_R|\leq C_RM\), it costs
\(C_RA_1M\).
The two transition differences have \(H^2\) norms at most
\(C_R\sqrt{1+D_T+\delta^{-1}+A_2}\).
This proves the joining contribution in
\eqref{eq:late-repaired-full-budget}.

It remains to estimate the nonlinear flux change. Continue
to use volume--velocity-derivative pairs and \(\mathcal J\)
from Lemma~\ref{lem:assembled-flux-cross}.
Write \(S=(S_1,(T_1)_x)\), \(N=(S_2,(T_2)_x)\),
\(\Delta S=(\Delta S_1,(\Delta T_1)_x)\), and analogously
\(\Delta N\). If \(A_{\rm L}=(V_{\rm L},(U_{\rm L})_x)\),
the exact extra flux is
\begin{align*}
 \mathcal{C}_{\rm sh}={}&
 \{\mathcal J(A_{\rm L}+\Delta S+\Delta N)
        -\mathcal J(A_{\rm L}+\Delta S)
        -\mathcal J(N+\Delta N)+\mathcal J(N)\}\\
 &+\{\mathcal J(A_{\rm L}+\Delta S)-\mathcal J(A_{\rm L})
        -\mathcal J(S+\Delta S)+\mathcal J(S)\}.
\end{align*}
No frozen-profile flux is left over, since the two subtracted
profile differences are exact traveling-wave differences;
their speed mismatch was accounted for in the preceding
primitive formulas.

For the second line, \(\Delta S\) and its fixed derivatives
are exponentially localized at \(X\), with norm at most
\(C_RA_1\). On this core, \(A_{\rm L}-S\) consists of
the primary weak tail, the small strong-kernel parameter
change, the incoming heat, and \(\widetilde z,\widetilde w_x\).
Their integrated local \(H^2\) norm is bounded by
\[
 C_R\{\delta^{-1/2}e^{-\kappa_R\delta d_{\rm L}}
                                    +M/\sqrt\delta\}.
\]
For the parameter change use \(\int|m-1|\leq C_RM\);
for the outgoing component use
Lemma~\ref{lem:outgoing-strong-side}. The incoming component
uses the causal core trace estimate.
The mixed Taylor formula thus gives
\(C_RA_1M/\sqrt\delta\), apart from a term already covered
by the profile-tail budget.

For the first line,
\(\|\Delta N\|_{W^{2,\infty}}\leq C\delta^2A_2\).
The part of \(A_{\rm L}+\Delta S-N\) belonging to the
primary weak transient has integrated \(H^2\) norm
\(C\delta^{-3/2}\), by
\eqref{eq:primary-transient-integral}. Its product costs
\(C A_2\sqrt\delta\).
The remaining small incoming and outgoing components have
uniform \(H^2\) norm \(C_R\sqrt\delta M\), so their
contribution is at most \(C_RT\delta^{5/2}A_2M\).
The strong plateau and its translated core are treated
by the exponential left tail of \(\Delta N\);
their time integral is bounded by
\(C_R\delta A_2\delta^{-1/2}
e^{-\kappa_R\delta d_{\rm L}}\).
All these estimates apply to the viscosity as well, since
it is included in the same smooth function \(\mathcal J\).
This proves the full flux part of
\eqref{eq:late-repaired-full-budget}.

For expansion, combine the strong base and its correction
as the single profile \(S_1(x-X-\xi_1)\).
The contribution from \(X'<0\) is nonpositive; its possible
additional positive part has time integral
\(C_R\operatorname{TV}\xi_1\).
The difference between the strong convolution kernel
profile and \(S_1(x-X)\) costs
\(C_R\int(|m-1|+|m'|)\leq C_RM\).
The weak base is now \(S_2(x-Y-\xi_2)\).
Since \(\delta A_2\) is small, its negative derivative
still absorbs the localized \(C M S'\) terms in the proof
of Lemma~\ref{lem:secondary-expansion}; the comparison
on \(|Z|\leq\delta^{-1/2}\) changes only its fixed constant.
Its varying shift contributes at most
\(C\delta^2\operatorname{TV}\xi_2\).
The other terms are the ones already estimated for
\(V_{\rm L}\). The pointwise time-derivative bound may
include the integrable addition
\(C_R(|\xi_1'|+\delta^2|\xi_2'|)\), allowed by the
two-defect validation variant.
Positivity and spatial bounds follow from
\(A_1+\delta A_2\) being small.
Substitution of the final stated scales gives
\eqref{eq:late-repaired-log-budget}.
\end{proof}

\subsection{Matching the early and late references}
\begin{proposition}[Primitive-norm handoff with the original two means]
\label{prop:complete-reference-handoff}
Take \(T_{\rm e}=K_{\rm e}\delta^{-1}|\log\delta|\), with
\(K_{\rm e}\) sufficiently large, and
\(d_0\leq C_{K_{\rm e}}\delta^{-1}(1+|\log\delta|)\).
Use the early reference of
Proposition~\ref{prop:early-repaired-budget}.
The data in Lemma~\ref{lem:early-weak-data} define a primary
weak exterior for which the late reference
\eqref{eq:late-mean-repaired-reference} can be initialized at
the same physical time \(T_{\rm e}\).
Its parameters satisfy
\[
 M\leq C_R\delta,\qquad
 \sup_t|\xi_1(t)|\leq C_R\delta,\qquad
 \sup_t|\xi_2(t)|\leq C_R .
\]
The late-stage initial gap is at least
\(c_RK_{\rm e}\delta^{-1}|\log\delta|-C_R\delta^{-1}\).
Both complete references have zero excess volume and velocity
relative to the original composite at their common time.
Writing \(L=1+|\log\delta|\), their difference satisfies
\begin{equation}\label{eq:complete-handoff-bound}
 \left\|\partial_x^{-1}
       \bigl((V_{\rm R},U_{\rm R})(0)
                 -(\bar V_{\rm e},\bar U_{\rm e})(T_{\rm e})\bigr)
       \right\|_{H^2\times H^2}
       \leq C_R\sqrt\delta L^{3/2}.
\end{equation}
The primitive is taken from \(-\infty\) in each component.
No true solution is restarted or altered in this handoff.
\end{proposition}
\begin{proof}
First consider the early smoothed reference before its
whole-pattern mean repair, denoted \((V_0,U_0)\).
Its volume excess relative to the original composite is
constant and \(O_R(\delta)\): the piecewise construction
is mass exact, and the variable kernel has zero derivative
of both its integral and first moment.
The early interface satisfies
\[
 |X(T_{\rm e})-X_{\rm ref}(T_{\rm e})|
       \leq C_R\delta+C_Re^{-\kappa_R\delta T_{\rm e}}.
\]
Indeed the terminal phase estimate in
Corollary~\ref{cor:closed-robin}, together with the
exponential bounds for \(l-R,m-1\), also bounds the
remaining integral of its speed from \(T_{\rm e}\) to infinity.
Increase \(K_{\rm e}\) so that this phase difference is
\(O_R(\delta)\) and all local tail errors used below are
smaller than any prescribed fixed power of \(\delta\).

Let \(a_{\rm e}\) be the cut scalar data in
Lemma~\ref{lem:early-weak-data}, and
\(b_{\rm e}=-F_\delta(a_{\rm e})+\nu(a_{\rm e})(a_{\rm e})_x\).
The reference \((V_0,U_0)(T_{\rm e})\) differs from
\[
 (S_1,T_1)(x-X(T_{\rm e}))+(a_{\rm e}-1,b_{\rm e})
\]
by negligible tail terms and convolution errors.
The latter preserve both excess means: the kernel has
unit mass and zero first moment. It follows in particular that
\begin{equation}\label{eq:handoff-small-weak-area}
 \left|\int(a_{\rm e}-V_2(T_{\rm e}))\,\mathrm dx\right|
       \leq C_R\delta .
\end{equation}
This conclusion follows from the volume mean and the strong phase.

The scalar velocity also has only an \(O(\delta)\) extra mean.
The convergent integral
\(\int[b_{\rm e}+s(a_{\rm e}-1)]\,\mathrm dx\)
is the integral of
\(r_{\rm sc}=\nu(a_{\rm e})(a_{\rm e})_x+A_\delta(a_{\rm e})\).
Its first term integrates to \(\tfrac12\log(1+\delta)\).
Its second has absolute integral \(C\delta\):
write \(a_{\rm e}=1+\delta B_0\), use
\(|A_\delta(a_{\rm e})|\leq C\delta^2|B_0(1-B_0)|\),
and use the uniform scaled tails.
This also bounds the velocity mean of the un-repaired
early reference by \(C_R\delta\).

Construct the primary Burgers exterior from \(B_0\), including
the stationary correction \(\delta^2\Pi_\delta\), and then
its causal heat repair. The correction has zero volume mean.
The heat repair also preserves the volume mean, because
\(\delta\zeta=\mathfrak m\).
The primary weak pair including \(q,w_q\) has volume and
velocity means \(M_a,-sM_a\) relative to the original weak
profile, with \(|M_a|\leq C_R\delta\) by
\eqref{eq:handoff-small-weak-area}.
Its total heat-source variation is \(M\leq C_R\delta\).
At the strong initial location, this Gaussian heat pulse
and all needed derivatives are smaller than every fixed
power of \(\delta\), because the scaled gap is a large
multiple of \(|\log\delta|\).
Choose the compatible outgoing initial data by localized
linear and cubic jet corrections as in the earlier Robin
initialization, now with these small incoming traces.
They are negligible in all the norms required by
Proposition~\ref{prop:strong-return-robin}.
Smoothing their outgoing emission gives equally small
initial transfer data.

The exact mean formulas
\eqref{eq:assembled-volume-mean}--\eqref{eq:assembled-velocity-mean}
therefore give \(|E_v(0)|+|E_u(0)|\leq C_R\delta\).
Their subsequent variation is \(O_R(\delta M)\), apart from
the negligible Gaussian leakage. The formulas for
\(\xi_1,\xi_2\) prove their stated bounds. The weak
scaled phase from \(B_0\) is bounded, so converting its
center to physical coordinates changes the gap by at most
\(C_R\delta^{-1}\); this proves the gap assertion.

For completeness, all comparisons can be made in a
weighted physical norm before taking primitives.
Use the weight \((1+|x-X(T_{\rm e})|)^{1/2}\).
The early whole-pattern repair has total heat mass variation
\(C_R\delta L\). Its Gaussian centers, their drift over
\([0,T_{\rm e}]\), and the two interfaces lie within
\(C_R\delta^{-1}L\) of this origin; its Gaussian widths
are \(O(\delta^{-1})\). Thus its weighted \(L^1\) norm
is at most \(C_R\sqrt\delta L^{3/2}\).
Its whole-pattern translation has size \(C_R\delta L\)
and obeys the same, or a smaller, bound.

The remaining changes have weighted \(L^1\) norm at most
\(C_R\sqrt\delta L^{1/2}\). The stationary weak correction
has physical \(L^1\) norm \(C\delta\); a bounded weak
translation and the new heat pulse have the same bound.
For the change of scalar lift to Burgers lift, the
uncorrected difference has \(L^1\) norm \(C\delta^2\):
it is bounded by \(C\delta|(a_{\rm e})_x|\) plus
\(C\delta^3|B_0(1-B_0)|\).
The strong and weak mean-removing translations have
sizes \(C_R\delta\) and \(C_R\), giving physical
\(L^1\) changes \(C_R\delta\).
Here is a quantitative check of the convolution and translation
steps in this weighted comparison. Put
\(X_{\rm H}=X(T_{\rm e})\) and
\(w_{\rm H}(x)=(1+|x-X_{\rm H}|)^{1/2}\).
For any bounded-variation field \(f\), possibly with unequal
end values, the measure form of the fundamental theorem of
calculus and
\(w_{\rm H}(y+r)\leq w_{\rm H}(y)+|r|^{1/2}\) imply
\begin{align}
 \|w_{\rm H}[f(\,\cdot-r)-f]\|_1
   &\leq |r|(1+|r|^{1/2})
                       \int w_{\rm H}\,d|Df|,\notag\\
 \|w_{\rm H}(k*f-f)\|_1
   &\leq C_k\int w_{\rm H}\,d|Df|,
       \quad C_k=\int |k(r)||r|(1+|r|^{1/2})\,dr.
       \label{eq:handoff-weighted-translation-convolution}
\end{align}
The kernels used here have uniformly bounded \(C_k\).
Apply this estimate to the weak exterior fields after removing
the exact strong step and its profile convolution. For
\(Z=\delta(x-s_\delta T_{\rm e}-a_2)\), the gap bound gives
\[
 w_{\rm H}(x)\leq C_R\delta^{-1/2}L^{1/2}e^{\alpha|Z|},
 \qquad
 \int e^{\alpha|Z|}\bigl(|(a_{\rm e})_x|+
                                      |(b_{\rm e})_x|\bigr)\,dx
       \leq C_R\delta .
\]
For the velocity use
\((b_{\rm e})_x=-F_\delta'(a_{\rm e})(a_{\rm e})_x
 +\nu(a_{\rm e})(a_{\rm e})_{xx}
 +\nu'(a_{\rm e})(a_{\rm e})_x^2\),
the weighted derivative bounds of
Lemma~\ref{lem:early-weak-data}, and the bounded gradient.
The weighted variation in
\eqref{eq:handoff-weighted-translation-convolution} is therefore
at most \(C_R\sqrt\delta L^{1/2}\).
The fixed strong-profile convolution error is negligible by
its parameter tail at \(T_{\rm e}\); no \(O(1)\) strong jump
is included in the small exterior variation estimate.
All tail and compatible-jet modifications are negligible.

For the physical \(H^1\) comparison one may use, for each
absolutely continuous exterior field,
\[
 \|k*f-f\|_{H^1}
       \leq C_R\{\operatorname{TV}(f)+\|f_x\|_2\},
 \qquad
 \|f(\,\cdot-r)-f\|_{H^1}
       \leq |r|\|f_x\|_{H^1}.
\]
The first zeroth-order bound follows from
\(\|f(\,\cdot-r)-f\|_2\leq |r|^{1/2}\operatorname{TV}(f)\);
its derivative uses Young's inequality. The exterior norms
on the right are \(O_R(\delta)\), using the weighted derivative
bounds through order three for the lifted velocity.
The whole-pattern shift instead has size \(O_R(\delta L)\)
and uniformly bounded \(H^1\) norms of its spatial derivatives.
Together with the Gaussian estimates and the explicit lift
difference above, these bounds give a physical \(H^1\) change
of at most \(C_R\delta L\).

Finally, the difference of the two complete references has
zero integral in both components. For any such scalar
difference \(f\),
\[
 \|\partial_x^{-1}f\|_2
       \leq\int_\R |x-X(T_{\rm e})|^{1/2}|f(x)|\,\mathrm dx .
\]
This follows by writing its primitive as an integral of
differences of two step functions and applying Minkowski's
inequality. Its first and second primitive derivatives
are \(f,f_x\).
The preceding weighted \(L^1\) and physical \(H^1\) bounds
give \eqref{eq:complete-handoff-bound}.
\end{proof}

\begin{corollary}[Two-size control through the late interaction]
\label{cor:nonlinear-late-interval}
With the construction above, set
$T_{\rm e}=K_{\rm e}\delta^{-1}|\log\delta|$ and
$T_{\rm L}=K_{\rm L}\delta^{-3}|\log\delta|$.
After increasing $C_R$ in $\mathcal K_\delta,d_\delta$, the
late-reference errors satisfy
\[
 \sup_{t\leq T_{\rm L}}(\|\varphi\|_2+\|\Xi\|_2)
        \leq\mathcal K_\delta(e_0+d_\delta),\qquad
 \sup_{t\leq T_{\rm L}}(\|q\|_{H^1}+\|w\|_2)
        \leq\mathcal K_\delta(n_0+e_0+d_\delta),
\]
provided \eqref{eq:main-large-test} holds with a sufficiently
small fixed right side. Higher velocity norms remain finite
without entering this test.
\end{corollary}
\begin{proof}
Use Corollary~\ref{cor:early-nonlinear-approximation} and
Proposition~\ref{prop:complete-reference-handoff}.
The primitive-$H^2$ handoff adds at most
$C_R\sqrt\delta L_\delta^{3/2}$ to each size, by the same
logarithm identity used in the early comparison.
Proposition~\ref{prop:late-mean-repair} gives
$D_{T_{\rm L}}\leq C_R\sqrt\delta L_\delta$ and bounded
$A_{T_{\rm L}}+B_{T_{\rm L}}$.
Proposition~\ref{prop:alt-validation} therefore supplies a
bounded further comparison factor. The displayed envelopes
absorb both the handoff and that factor.
\end{proof}

\section{Relaxation and identification of the final phases}\label{sec:relaxation}
\subsection{Decay of the incoming field and the strong core}
\begin{lemma}[Exponentially weighted incoming and core estimates]
\label{lem:late-incoming-relaxation}
For the late construction initialized in
Proposition~\ref{prop:complete-reference-handoff}, there is
\(\kappa_R>0\), independent of \(\delta\), such that the
following estimates hold after enlarging the common bound
\(M\) to \(C_R\delta\).
For \(0\leq j\leq4\),
\begin{align}
 \int_0^\infty e^{\kappa_R\delta^2t}
       |\partial_x^j q(X(t),t)|\,\mathrm dt
             &\leq C_R\delta^j M, \label{eq:weighted-return-trace}\\
 \|e^{\epsilon_R\delta^2(x-X(t))}
                   \partial_x^j q(t)\|_2
             &\leq C_R\delta^{j+1/2}M e^{-\kappa_R\delta^2t},
                  \label{eq:incoming-right-relaxation}
\end{align}
where \(\epsilon_R>0\) is fixed and small.
The outgoing emission and its boundary trace satisfy
\[
 \int_0^\infty e^{\kappa_R\delta^2t}
      (|e(t)|+|z(0,t)|)\,\mathrm dt\leq C_RM,\qquad
 \int_0^\infty e^{\kappa_R\delta^2t}
      (|m'|+|z_t(0,t)|)\,\mathrm dt\leq C_R\delta M.
\]
Moreover
\[
 |m(t)-1|+|z(0,t)|\leq C_R\delta M e^{-\kappa_R\delta^2t}.
\]
The limits \(D_\infty=\lim(X-X_{\rm ref})\) and
\(M_{\rm out}=\lim M_z\) exist, with tails bounded by
\(C_RM e^{-\kappa_R\delta^2t}\).
\end{lemma}
\begin{proof}
The primary Burgers estimates imply, for a fixed
\(\kappa_0>0\),
\[
 |\mathfrak m(0)|+
 \int_0^\infty e^{\kappa_0\delta^2t}|\mathfrak m'(t)|\,\mathrm dt
       \leq C_R\delta .
\]
On \(t\leq\delta^{-2}\) use its unweighted variation bound;
on the remaining interval use
\(|\mathfrak m'|\leq C\delta^3e^{-\mu\delta^2t}\).
The source center is \(Y(t)+\zeta(t)\), with bounded \(\zeta\),
and \(X(t)=X(0)-s_Rt+O_R(M)\).
The initial gap satisfies
\(\delta^2d_{\rm L}=O_R(\delta|\log\delta|)\).

The occupation calculation remains valid with a small
positive time exponent. For \(a<h^2/2\),
\[
 \int_0^\infty e^{at}G_t(z+ht)\,\mathrm dt
 =\frac{\exp\{-hz-\sqrt{h^2-2a}\,|z|\}}
                              {\sqrt{h^2-2a}} .
\]
Take \(h=c-s_R\), \(a=\kappa\delta^2\).
For a pulse emitted at time \(\tau\), its negative spatial
offset has magnitude at most
\(d_{\rm L}+(s+s_R)\tau+C_R\).
The extra exponential factor is therefore bounded by
\(\exp\{C_R\kappa\delta^2(d_{\rm L}+\tau+1)\}\).
The Gaussian density and its derivatives have the required
exponential moments uniformly after scaling.
The bounded tube argument from
Proposition~\ref{prop:strong-return-robin} still applies to
the moving path. Choose \(\kappa\) sufficiently small
compared with \(\kappa_0\), and integrate the source variation.
This proves \eqref{eq:weighted-return-trace}.

For \eqref{eq:incoming-right-relaxation}, use the moving
coordinate \(y=x-X(t)\). The incoming transport velocity
is \(-c-X'(t)\leq-h_R<0\).
The \(L^2\) energy with weight \(e^{2\epsilon_R\delta^2 y}\)
has damping \(c_R\delta^2\).
The weighted \(j\)-th source norm is at most
\[
 C\delta^{j+1/2}|\mathfrak m'(t)|
       e^{\epsilon_R\delta^2(d_{\rm L}+(s+s_R)t+C_R)} .
\]
Choose \(\epsilon_R\) and then the temporal exponent small
enough for the preceding source integral.
The equation is spatially constant-coefficient, so its
spatial derivatives satisfy the same estimate. Integrating
the norm inequality proves
\eqref{eq:incoming-right-relaxation}.
The weaker spatial weight \(\delta^2 y\), rather than
\(\delta y\), is essential here because the source continues
to move to the right.

The trace identities for
\(\eta=(q(X,t),q_x(X,t))\) now imply
\(\int e^{\kappa_R\delta^2t}|\eta'|\leq C_R\delta M\).
Apply this weight to the local \(Z=z_t\) Kato inequality
in Proposition~\ref{prop:strong-return-robin}.
Its fixed positive damping absorbs the added
\(\kappa_R\delta^2 I\), giving the asserted weighted
\(I,|Z(0,t)|\) integrals and the pointwise bound
\(I(t)\leq C_R\delta M e^{-\kappa_R\delta^2t}\).
The integrable trace and its finite variation have limit zero;
thus
\(|\eta(t)|\leq\int_t^\infty|\eta'|
\leq C_R\delta M e^{-\kappa_R\delta^2t}\).
The boundary root and
\(|z(0,t)-z_e(\eta(t))|\leq C_RI(t)\)
give the pointwise core bound.
Their weighted \(L^1\) bounds also give
\(\int e^{\kappa_R\delta^2t}|m-1|\leq C_RM\).
Finally use \(e=(c-X')z(0,t)-z_y(0,t)/2\),
the spatial flux formula for \(z_y(0,t)\), and
\(|X'+s_R|\leq C_R|m-1|\).
Integration proves all remaining statements and their tails.
\end{proof}

\subsection{Absorption of a translated pulse}
\begin{lemma}[Uniform absorption of a translated Burgers pulse]
\label{lem:translated-burgers-semigroup}
Let \(k\) range in a fixed compact interval
\([k_-,k_+]\subset(0,\infty)\), and fix \(\lambda>0\).
For a smooth pulse \(f\) and a center \(Z_f\), define
\[
 \begin{aligned}
 \mathcal{N}_{\lambda,Z_f}(f)
 &=\sum_{j=0}^5\left\{
   \|e^{\lambda|Z-Z_f|}\partial_Z^j f\|_1+
   \|e^{\lambda|Z-Z_f|}\partial_Z^j f\|_2\right\},\\
 \mathcal{X}(f)&=\|f\|_{H^5}
       +\sum_{j=0}^4\|(1+|Z|)\partial_Z^j f\|_1 .
 \end{aligned}
\]
Let \(\mathcal{T}_u\) be the linear Burgers semigroup in
Lemma~\ref{lem:burgers-response-mean}, and \(m_f=\mathcal{N}_{\lambda,Z_f}(f)\).
There are constants \(C,C_0,c>0\), depending only on the fixed
interval for \(k\) and on \(\lambda\), such that
\begin{align}
 \mathcal{X}\bigl(\mathcal{T}_u f-(\textstyle\int f)S'\bigr)
   &\leq C m_f(1+|Z_f|+u),\qquad u\geq0,
       \label{eq:burgers-pulse-all-ages}\\
 \mathcal{X}\bigl(\mathcal{T}_u f-(\textstyle\int f)S'\bigr)
   &\leq C m_f e^{-cu},\qquad
       u\geq C_0(1+|Z_f|).
       \label{eq:burgers-pulse-absorbed}
\end{align}
In particular the constants do not depend on the center.
\end{lemma}
\begin{proof}
Put \(P_0(Z)=\int_{-\infty}^Zf\), \(m_0=\int f\),
\(H_\pm=(G_u*P_0)(Z\pm ku)\), and
\(F_\pm=(G_u*f)(Z\pm ku)\). Differentiating the explicit
potential formula gives the exact remainder
\begin{equation}\label{eq:burgers-pulse-exact-remainder}
 \mathcal{T}_u f-m_0S'
       =S'\{H_+-m_0-H_-\}+S F_++(1-S)F_- .
\end{equation}
Both primitives are bounded by \(m_f\). Their one-sided tails obey
\[
 |P_0(Z)|\leq m_f e^{-\lambda(Z_f-Z)}\quad(Z\leq Z_f),
 \qquad
 |P_0(Z)-m_0|\leq m_f e^{-\lambda(Z-Z_f)}
                                      \quad(Z\geq Z_f).
\]
All fixed derivatives of \(S'\), and of \(1-S\) on the right
or \(S\) on the left, have exponential bounds uniform in \(k\).

First consider arbitrary \(u\). Heat contraction bounds the
\(H^5\) norms of \(G_u*f\) by \(\|f\|_{H^5}\).
Derivatives of \(H_\pm\) of positive order are convolutions
with derivatives of \(f\); their needed suprema follow from
\(H^5(\R)\), while the undifferentiated primitives are bounded.
The exponentially localized factors multiplying these terms
therefore give a uniform \(H^5\) bound in
\eqref{eq:burgers-pulse-exact-remainder}.
For \(0\leq j\leq4\), positivity of the heat kernel gives
\[
 \int(1+|Z|)|(G_u*\partial_Z^jf)(Z\pm ku)|\,dZ
 \leq C\int(1+|y|+ku+\sqrt u)|\partial_Z^jf(y)|\,dy
 \leq C m_f(1+|Z_f|+u).
\]
The remaining factors involving derivatives of \(S\) have
bounded weighted integrals. The product rule proves
\eqref{eq:burgers-pulse-all-ages}, including \(u=0\).

For the exponential bound take \(u\geq1\) and then increase
\(C_0\) so that \(|Z_f|\leq ku/8\).
For \(0\leq j\leq5\), splitting the initial integral into
\(|y-Z_f|\geq|Z\pm ku-Z_f|/2\) and its complement gives
\begin{equation}\label{eq:burgers-pulse-gaussian-tail}
 |\partial_Z^jF_\pm|
 \leq C_jm_f\left\{
 e^{-\lambda|Z\pm ku-Z_f|/2}
       +e^{-|Z\pm ku-Z_f|^2/(C_j u)}\right\}.
\end{equation}
Here derivatives may be placed on the Gaussian, whose
derivative suprema are bounded for \(u\geq1\).
For the undifferentiated primitives the same splitting,
using the preceding one-sided tail bounds, implies
\[
 |H_+-m_0|+|H_-|\leq C m_f e^{-c u}
                         \qquad(|Z|\leq ku/4).
\]
Their positive derivatives satisfy the same bound there by
\eqref{eq:burgers-pulse-gaussian-tail}.
Consequently all derivatives of the remainder through order
five are \(O(m_fe^{-cu})\) in this central interval.
Its length and its first spatial moment cost only powers
of \(1+u\).

On \(Z\geq ku/4\), the terms containing \(S'\) or \(1-S\)
and their derivatives are bounded by \(C_jm_f e^{-2kZ}\).
The remaining terms contain \(F_+\), for which
\(Z+ku-Z_f\geq Z+7ku/8\).
The two terms of \eqref{eq:burgers-pulse-gaussian-tail}
are then bounded by \(C_jm_fe^{-c u}e^{-cZ}\), with smaller
fixed \(c>0\). This proves both the \(L^2\) derivative bounds
and the first-moment \(L^1\) bounds on this half-line.
The left half-line is identical with the signs reversed.
Absorb the central polynomial factors by decreasing \(c\).
This proves \eqref{eq:burgers-pulse-absorbed}.
\end{proof}

\subsection{The continuously emitted outgoing field}
\begin{lemma}[Absorption of a slowly emitted outgoing response]
\label{lem:secondary-relaxation}
For the sourced linear Burgers response of the late
construction, one may take \(J=2\): there are fixed
\(\kappa_R,C_R>0\) such that
\begin{align}
 &\|b(\tau)-M_{\rm out}S'\|_{H^5}
   +\sum_{j=0}^4\int_\R(1+|Z|)
       |\partial_Z^j(b(\tau)-M_{\rm out}S')|\,\mathrm dZ
       \notag\\
 &\hspace{35mm}\leq C_R M\delta^{-2}
                                      e^{-\kappa_R\delta\tau}.
 \label{eq:secondary-slow-relaxation}
\end{align}
The same estimate, with \(H^4\) and derivatives through
order three, holds for \(r=\tfrac12b_Z-k(1-2S)b\).
The physical relaxation rate is therefore
\(e^{-\kappa_R\delta^3t}\).
\end{lemma}
\begin{proof}
Write \(L=1+|\log\delta|\). The initialization in
Proposition~\ref{prop:complete-reference-handoff} uses compactly
supported compatible jets at the strong core, convolved with
the Gaussian of physical width \(\delta^{-1}\). Consequently
the scaled initial response satisfies
\[
 \mathcal{N}_{\lambda,Z_0}(b(0))\leq C_RM,\qquad
 Z_0=-\delta d_{\rm L}+O(1),\qquad |Z_0|\leq C_RL,
\]
for a fixed \(\lambda>0\). Derivatives fall on the Gaussian;
the initial physical \(L^1\) norm controls this estimate.
The scaled source, with \(t=\sigma/\delta^2\), is exactly
\begin{equation}\label{eq:secondary-scaled-source-explicit}
 f_{\rm sc}(Z,\sigma)
   =\delta^{-2}e(t)\rho(Z-Z_{\rm s}(\sigma))
       -\frac{z_b(t)}{2\delta}\rho'(Z-Z_{\rm s}(\sigma)),
\end{equation}
centered at
\[
 Z_{\rm s}(\sigma)=
       \delta(X(\sigma/\delta^2)-Y(\sigma/\delta^2)),\qquad
 |Z_{\rm s}(\sigma)|\leq C_R(1+|\log\delta|+\sigma/\delta).
\]
Set
\[
 g(\sigma)=C_{\lambda,R}
      \{\delta^{-2}|e(\sigma/\delta^2)|
                    +\delta^{-1}|z_b(\sigma/\delta^2)|\}.
\]
Gaussian moments give
\(\mathcal{N}_{\lambda,Z_{\rm s}(\sigma)}(f_{\rm sc}(\sigma))
\leq g(\sigma)\).
Lemma~\ref{lem:late-incoming-relaxation} and the change
\(d\sigma=\delta^2dt\) give, for some fixed \(\kappa_0>0\),
\begin{equation}\label{eq:secondary-source-weighted-budget}
 \int_0^\infty e^{\kappa_0\sigma}g(\sigma)\,d\sigma
       \leq C_R\int_0^\infty e^{\kappa_0\delta^2t}
                         (|e(t)|+\delta|z_b(t)|)\,dt
       \leq C_RM.
\end{equation}
Thus the dipole has been retained in the same data norm as
the monopole; no time derivative of either coefficient is
required for this Duhamel estimate.

Let \(m_0=\int b(0)\) and \(h(\sigma)=\int f_{\rm sc}(\sigma)\).
Mass conservation gives
\(M_{\rm out}=m_0+\int_0^\infty h(\sigma)\,d\sigma\).
The exact remainder is
\begin{align*}
 b(\tau)-M_{\rm out}S'={}&
 \mathcal{T}_\tau b(0)-m_0S'\\
 &+\int_0^\tau\{
        \mathcal{T}_{\tau-\sigma}f_{\rm sc}(\sigma)-h(\sigma)S'\}\,d\sigma
       -S'\int_\tau^\infty h(\sigma)\,d\sigma .
\end{align*}
This also retains the mass of sources not yet emitted.

Choose fixed \(A\) sufficiently large and \(\theta>0\)
sufficiently small. If \(\tau\geq AL\) and
\(\sigma\leq\theta\delta\tau\), then
\[
 \tau-\sigma\geq\tau/2,\qquad
 C_0(1+|Z_{\rm s}(\sigma)|)
       \leq C_R C_0(L+\theta\tau)\leq\tau/2.
\]
For example, choose \(A\geq4C_RC_0\) and
\(\theta\leq(4C_RC_0)^{-1}\), increasing the first
constant to cover the initial center as well.
Lemma~\ref{lem:translated-burgers-semigroup} bounds these
earlier sources and the initial pulse by \(C_RM e^{-c_R\tau}\).
For \(\theta\delta\tau<\sigma\leq\tau\), its all-age bound
and \eqref{eq:secondary-source-weighted-budget} give
\[
 C_R(L+\tau/\delta)\int_{\theta\delta\tau}^\tau g(\sigma)\,d\sigma
       \leq C_RM(L+\tau/\delta)e^{-\kappa_0\theta\delta\tau}.
\]
The future mass term is bounded by \(C_RM e^{-\kappa_0\tau}\).
Hence, for \(\tau\geq AL\),
\[
 \mathcal{X}(b(\tau)-M_{\rm out}S')
 \leq C_RM\{e^{-c_R\tau}
          +(L+\tau/\delta)e^{-\kappa_0\theta\delta\tau}
          +e^{-\kappa_0\tau}\}.
\]
The elementary inequalities \(L\leq C\delta^{-1}\) and
\[
 (\tau/\delta)e^{-a\delta\tau}
       \leq C_a\delta^{-2}e^{-a\delta\tau/2}
\]
give the claimed bound with \(J=2\), after decreasing
\(\kappa_R\). On \(0\leq\tau\leq AL\), the all-age
estimate instead gives \(C_RM L/\delta\leq C_RM\delta^{-2}\);
the factor \(e^{-\kappa_R\delta\tau}\) is bounded below there,
because \(\delta L\) is bounded. This proves
\eqref{eq:secondary-slow-relaxation} on the whole time axis.
Finally \(\tfrac12(S')'-k(1-2S)S'=0\);
applying this differential expression to the remainder
gives the stated estimate for \(r\).
\end{proof}

\subsection{Identification of the final phases}
\begin{proposition}[Fixed-phase entry of the late reference]
\label{prop:late-fixed-phase-entry}
For the late construction in
Proposition~\ref{prop:complete-reference-handoff}, choose
\(K_{\rm L}\) sufficiently large depending on \(R\) and the
fixed data bounds. At
\(T_{\rm L}=K_{\rm L}\delta^{-3}|\log\delta|\),
\begin{equation}\label{eq:late-reference-entry}
 \left\|\partial_x^{-1}
   \{(V_{\rm R},U_{\rm R})(T_{\rm L})
            -(V,U)(T_{\rm e}+T_{\rm L})\}\right\|_{H^2\times H^2}
       \leq C_R\delta^{3/2}.
\end{equation}
The original fixed phases occur on the right. No unprescribed
phase is left in this estimate.
\end{proposition}
\begin{proof}
Let \(M_a\) be the weak area in
\eqref{eq:handoff-small-weak-area}. The primary weak exterior
converges exponentially in \(\delta^2t\) to its exact
weak profile centered at \(Y(t)\).
If \(Y_{\rm orig}(t)\) is the equal-area location of the
original weak profile at this same physical time, conservation
of its scalar volume gives
\begin{equation}\label{eq:primary-phase-from-area}
 Y(t)-Y_{\rm orig}(t)=-M_a/\delta .
\end{equation}
This statement uses equal-area coordinates for both profiles;
the original midpoint-centered profile itself is unchanged.

By Lemma~\ref{lem:late-incoming-relaxation},
\(D(t)\to D_\infty\), \(M_z(t)\to M_{\rm out}\),
and \(m(t)\to1\).
The signed left mass \(Q_\ell\) also tends to zero:
\(\int q=\mathfrak m(t)\to0\), and the right mass tends
to zero by \eqref{eq:incoming-right-relaxation}.
Indeed Cauchy--Schwarz with its spatial weight bounds
the right \(L^1\) norm by
\(C_R\delta^{-1/2}M e^{-\kappa_R\delta^2t}\).
The core trace tends to zero, and
\(\mu(\delta^2t)\to0\) by
Lemma~\ref{lem:secondary-relaxation}.
The exact two means consequently have limits
\[
 E_v^\infty=(R-1)D_\infty+M_{\rm out}+M_a,\qquad
 E_u^\infty=s_R(R-1)D_\infty-s(M_{\rm out}+M_a).
\]
Substitution into the exact repair formulas gives
\begin{equation}\label{eq:final-phase-cancellation}
 \xi_1^\infty=-D_\infty,\qquad
 \xi_2^\infty=(M_{\rm out}+M_a)/\delta .
\end{equation}
In particular the final strong profile is exactly the
original strong profile.

There is one small, explicitly controlled difference on
the weak side, since the secondary response used a tangent
profile. Write \(Z=\delta(x-Y_{\rm orig}(t))\), and let
\(V_*(Z)=1+\delta S(Z)+\delta^2\Pi_\delta(Z)\)
be the equal-area exact weak profile.
The limiting weak part of the repaired reference is
\[
 V_*(Z-M_{\rm out})
                  +\delta M_{\rm out}S'(Z+M_a),
\]
with velocity \(-s\) times its volume minus one.
Its difference \(E_*(Z)\) from \(V_*(Z)\) has exactly zero
physical volume and velocity integrals: the profile shift
contributes \(-M_{\rm out}\) and the tangent contributes
\(M_{\rm out}\).
Taylor's integral formula gives a localized primitive
whose scaled \(H^3\) norm is bounded by
\[
 C\{\delta M_{\rm out}^2+
        \delta|M_{\rm out}M_a|+\delta^2|M_{\rm out}|\}.
\]
For the last term use the exact correction
\(V_*'=\delta S'+\delta^2\Pi_\delta'\).
Thus its physical primitive \(H^2\) norm is at most
\begin{equation}\label{eq:stationary-tangent-entry-error}
 C\delta^{-1/2}
       \{M_{\rm out}^2+|M_{\rm out}M_a|+\delta|M_{\rm out}|\}
       \leq C_R\delta^{3/2}.
\end{equation}
This is an estimate of a retained error, not an identification
of the tangent profile with an exact traveling wave.

We finally check that the time-dependent remainders are
smaller than this error at a specified finite time.
The primary transient, core parameters, core phase tail,
and truncated incoming pulse have exponentially small
bounds in \(\delta^2t\), with only fixed powers of
\(\delta^{-1}\) lost in the needed physical norms.
For the incoming pulse, in addition to its \(L^1\) bound,
\eqref{eq:incoming-right-relaxation} gives
\[
 \int_{X(t)}^\infty(1+x-X(t))^{1/2}|q(x,t)|\,\mathrm dx
       \leq C_R\delta^{-3/2}M e^{-\kappa_R\delta^2t}.
\]
The corresponding derivative and lifted-velocity estimates
follow from the same lemma; convolution does not change
their order except for fixed kernel constants.
The secondary remainder and \(r\), including their first
moments, are bounded by
\eqref{eq:secondary-slow-relaxation}.
We make the polynomial losses explicit. Decrease a common
\(\kappa_R>0\) if necessary, and write
\[
 E_2(t)=e^{-\kappa_R\delta^2t},\qquad
 E_3(t)=e^{-\kappa_R\delta^3t},\qquad
 \|f\|_{\mathcal{Y}_t}
  =\|f\|_{H^1_x}+
        \int(1+|x-X(t)|)^{1/2}|f(x)|\,dx .
\]
Use the sum of these norms for a volume--velocity pair.
Only \(\delta^{-2}\leq t\leq\delta^{-4}\) is needed for this
calculation. On this interval the gap and all limiting
profile centers have distance at most \(C_R\delta^{-4}\)
from \(X(t)\). Hence for \(Z=\delta(x-Y(t))\),
\begin{equation}\label{eq:entry-weight-conversion}
 (1+|x-X(t)|)^{1/2}
       \leq C_R\delta^{-2}(1+|Z|).
\end{equation}
The constants include the already fixed bound
\(d_{\rm L}\leq C_R\delta^{-1}L\);
\(L\leq C\delta^{-1}\) makes this smaller than the chosen
distance bound.

For the primary transient, the scaled exponential estimates
for \(\tau=\delta^2t\geq1\), including the decaying shift
\(\zeta\), give
\[
 \|(a^\zeta-V_{\rm N},b^\zeta-U_{\rm N})(t)\|_{\mathcal{Y}_t}
        \leq C_R\delta^{-2}E_2(t).
\]
Here physical \(L^1\) scaling of a term \(\delta f(Z)\)
costs no power, while its \(H^1\) norm is at most
\(C\sqrt\delta\|f\|_{H^1_Z}\).
For the incoming pulse restricted to \(x>X(t)\), Cauchy--Schwarz
against its weight \(e^{\epsilon_R\delta^2(x-X)}\) costs
\(C_R\delta^{-2}\) in the weighted \(L^1\) part.
Together with \eqref{eq:incoming-right-relaxation}, this gives
\[
 \|(K*(H_Xq),K*(H_Xw_q))(t)\|_{\mathcal{Y}_t}
        \leq C_RM\delta^{-3/2}E_2(t).
\]
Convolution preserves this bound because \(K\) and its spatial
derivatives have uniformly bounded weighted moments.
It also gives the physical \(H^1\) estimates without
differentiating the discontinuity of \(H_X\).
The core kernel and core position errors have norm at most
\(C_R(|m-1|+|D-D_\infty|)\leq C_RM E_2\), by smooth
parameter dependence and localization of the profile derivatives.

For the secondary remainder use the explicit exponent \(J=2\)
from Lemma~\ref{lem:secondary-relaxation}. The change of variables
and \eqref{eq:entry-weight-conversion} give
\begin{equation}\label{eq:entry-secondary-conversion}
 \|(\delta(b-M_{\rm out}S'),
            -s\delta(b-M_{\rm out}S')+\delta^2r)(t)\|_{\mathcal{Y}_t}
       \leq C_RM\delta^{-4}E_3(t).
\end{equation}
Indeed the first-moment norms in that lemma lose only the
factor \(\delta^{-2}\) in
\eqref{eq:entry-weight-conversion}; the \(H^1_x\) conversion
costs less. The term \(\delta^2r\) gains a further factor
\(\delta\) in its physical \(L^1\) norm.

The exact mean formulas give equally explicit phase bounds.
Since \(Q_\ell=\mathfrak m-\int_{X(t)}^\infty q\),
\[
 |Q_\ell|\leq C_RM\delta^{-1/2}E_2,\qquad
 |\mu(\delta^2t)|\leq C_RM\delta^{-2}E_3 .
\]
Use also the bounds for \(D-D_\infty\), \(M_z-M_{\rm out}\)
and \(q(X(t),t)\) in Lemma~\ref{lem:late-incoming-relaxation}.
Substitution in the two mean equations and their inverse yields
\begin{equation}\label{eq:entry-phase-tail-powers}
 |\xi_1-\xi_1^\infty|
       +\delta|\xi_2-\xi_2^\infty|
 \leq C_RM\{\delta^{-1/2}E_2+\delta^{-1}E_3\}
 \leq C_RM\delta^{-1}E_3 .
\end{equation}
For a strong profile, translation is Lipschitz in
\(\mathcal{Y}_t\) near its core with a fixed constant.
For a weak profile in the present gap range,
the same constant is at most \(C_R\delta^{-1}\):
its total variation is \(\delta\), its distance weight
is at most \(C_R\delta^{-2}\), and its internal tail moment
has a smaller cost. The mean-value formula for translations
therefore gives the following sufficient bounds:
\[
 \begin{array}{c|c}
 \text{contribution to the current minus limiting reference}
       & \mathcal{Y}_t\text{ bound}\\ \hline
 \text{primary weak transient} & C_R\delta^{-2}E_2\\
 \text{core parameters and core phase} & C_RM E_2\\
 \text{retained incoming pulse} & C_RM\delta^{-3/2}E_2\\
 \text{secondary transient} & C_RM\delta^{-4}E_3\\
 \text{strong repair translation tail} & C_RM\delta^{-1}E_3\\
 \text{weak repair translation tail} & C_RM\delta^{-3}E_3 .
 \end{array}
\]
The small changes of the strong translation's anchor are
included using \(D-D_\infty\).
Since \(M\leq C_R\delta\) and \(E_2\leq E_3\), their sum
is bounded by
\begin{equation}\label{eq:entry-explicit-polynomial-loss}
 C_R\delta^{-4}e^{-\kappa_R\delta^3t}.
\end{equation}
Thus \(J_R=4\) is a sufficient, deliberately nonoptimal
choice fixed before choosing \(K_{\rm L}\).
This difference has zero volume and velocity integrals:
both the current repaired reference and the limiting
expression have zero excess means relative to the original
composite, as proved above.
The same primitive inequality as in
Proposition~\ref{prop:complete-reference-handoff}
therefore gives this bound in primitive \(H^2\).
Choose \(K_{\rm L}\) so that
\(\kappa_RK_{\rm L}>7\).
For small \(\delta\), \(T_{\rm L}\leq\delta^{-4}\), and
this remainder is \(O_R(\delta^3)\).
Combine it with \eqref{eq:stationary-tangent-entry-error}
to prove \eqref{eq:late-reference-entry}.
\end{proof}

\section{Proof of Result A: integrable large perturbations}
\label{subsec:strong-weak-closing}
\begin{proof}[Proof of Theorem~\ref{thm:strong-weak}]
Fix $R$. Choose the far-gap threshold $K_*$, the early time
constant $K_{\rm e}$, and the auxiliary tail powers as in the
reference construction. The fifth-order weak-data estimates
concern prescribed scalar solutions, not the true perturbation.
The relaxation rate in Proposition~\ref{prop:late-fixed-phase-entry}
is then fixed. Choose $K_{\rm L}$ so that
$\kappa_R K_{\rm L}>7$; the polynomial loss in
\eqref{eq:entry-explicit-polynomial-loss} is $\delta^{-4}$.
All these choices precede $\delta$, $e_0$, and $n_0$.

For $d_0\leq K_*\delta^{-1}L_\delta$, use the early, late, and
original-composite references on three successive intervals.
Their cumulative expansion and additional time-derivative
budgets satisfy
\[
 \sum(A+B)\leq C_R(1+\sqrt{L_\delta}).
\]
Their defect budgets and the primitive-$H^2$ reference changes
satisfy
\[
 \sum D+\sum j\leq C_R\sqrt\delta L_\delta^2=d_\delta.
\]
Indeed the initial change is $O_R(\sqrt\delta)$, the early
defect is $O_R(\sqrt\delta L_\delta^2)$, the handoff is
$O_R(\sqrt\delta L_\delta^{3/2})$, the late defect is
$O_R(\sqrt\delta L_\delta)$, and the final change is
$O_R(\delta^{3/2})$. The remaining composite defect is bounded by
\[
 C_R\delta^{-1/2}
 e^{-\kappa_R\delta[d_0+(s_R+s_\delta)(T_{\rm e}+T_{\rm L})]}.
\]
The last quantity is absorbed in $d_\delta$.

For clarity, at any reference change write subscripts $-$ and
$+$ for its two sides. If the reference difference has
primitive-$H^2$ norm $j$, then
\[
 \|\varphi_+-\varphi_-\|_2\leq j,\qquad
 \Xi_+-\Xi_-=(\theta_+-\theta_-)
                    +\log(\bar v_+/\bar v_-),
\]
and hence $|\Delta e|+|\Delta n|\leq C_Rj$. No norm of the
true solution multiplies this reference-change bound.
Iterating Proposition~\ref{prop:alt-validation} over the fixed
three intervals gives envelopes
\[
 e\leq\mathcal K_\delta(e_0+d_\delta),\qquad
 n\leq\mathcal K_\delta(n_0+e_0+d_\delta).
\]
Condition \eqref{eq:main-large-test} closes each pointwise
bootstrap. Initial and intermediate $w_x$ norms may be large;
\eqref{eq:alt-high-bound} keeps them finite without inserting
them into the next smallness test. On the final infinite
interval the same proposition proves physical $H^1$ convergence.

For $d_0>K_*\delta^{-1}L_\delta$, take $K_*$ large enough
that $C_R\delta^{-1/2}e^{-\kappa_R\delta d_0}\leq d_\delta$.
The original composite can then be used from time zero, with
$A=B=0$. This covers every nonnegative initial gap.

All reference volumes remain in a fixed positive range. The
two-size interpolation keeps their true volume errors uniformly
small, giving the asserted bounds. Finite-time existence and
uniqueness follow from Proposition~\ref{prop:existence}.
For general $H^2$ primitives, approximate in $H^2$ by smooth
compactly supported primitives. The strict two-size condition
and positive initial volume persist; the estimates pass to the
unique strong solution. This proves the theorem.
\end{proof}

\subsection{Uniformity of the long-time estimates}
The contributions on the longest comparison interval can be
recorded separately. In the late construction,
\[
 M\leq C_R\delta,\quad A_1\leq C_R\delta,\quad
 A_2\leq C_R,\quad
 T+D_T\leq C_R\delta^{-3}L,\qquad L=1+|\log\delta|.
\]
The non-tail terms in
\eqref{eq:late-projected-full-budget} and
\eqref{eq:late-repaired-full-budget} have the bounds
\[
\begin{array}{c|c}
 \text{term}&\text{upper bound}\\ \hline
 M/\sqrt\delta & C_R\sqrt\delta\\
 T\delta^{5/2}M & C_R\sqrt\delta L\\
 T\delta^{3/2}M^2 & C_R\sqrt\delta L\\
 \delta M\sqrt{1+T+D_T+\delta^{-1}+A_2}
       & C_R\sqrt{\delta L}\\
 A_1M/\sqrt\delta & C_R\delta^{3/2}\\
 A_2\sqrt\delta & C_R\sqrt\delta\\
 T\delta^{5/2}A_2M & C_R\sqrt\delta L .
\end{array}
\]
The Gaussian leakage has arbitrarily high algebraic order
in \(\delta\), and the profile tail is small by the already
chosen \(K_{\rm e}\). The late expansion bound is
\(C_R+O_R(\delta L)\); its validation factor is therefore
uniform. The only unbounded validation factor in the
construction is \(e^{C_R\sqrt L}\) from the early interval.
For every fixed \(C_R\) and fixed power \(j\),
\[
 \sqrt\delta L^j e^{C_R\sqrt L}\longrightarrow0 .
\]
Thus the residuals remain small after all comparison times and
reference constants have been fixed. The expansion factors involve
only the prescribed references, and every scalar approximation
contributes its full nonlinear conservation defect to the estimate.

\section{Integrable examples with unbounded amplitude and energy}
\label{sec:large-family}
For the exact strong shock, $\bar v=V(x-st)$,
$\bar u=U(x-st)$, we have $\mathcal F=\mathcal G=0$,
$\bar v_t=-sV'<0$, and may take $b=0$. Thus
Proposition~\ref{prop:alt-validation} gives a stability criterion
\begin{equation}\label{eq:single-large-criterion}
 e_0(1+\|q_0\|_{H^1}+\|w_0\|_2+e_0)^3<c_R
\end{equation}
for any fixed $R>1$. This criterion includes genuinely large physical
energies, not just large derivatives of a small-energy perturbation.

To verify that assertion, fix $F_*\in C_c^\infty(\R)$ with
$F_*'\not\equiv0$, let $A\to\infty$, and put
\begin{equation}\label{eq:large-pulse}
 \ell=A^{-3/2},\qquad
 v_0=V,\qquad
 u_0=U+A F_*'((x-x_0)/\ell).
\end{equation}
The center $x_0$ is arbitrary, including the shock core.
Both excess integrals vanish and
\[
 \varphi_0=0,\qquad
 \theta_0=\Xi_0=A\ell F_*((x-x_0)/\ell).
\]
Exactly,
\begin{align*}
 \|u_0-U\|_\infty&=A\|F_*'\|_\infty,\\
 \int\{(u_0-U)^2/2+Q(v_0\mid V)\}\dd
       &=\tfrac12 A^{1/2}\|F_*'\|_2^2,\\
 e_0&=A^{-5/4}\|F_*\|_2,\\
 n_0&=1+A^{1/4}\|F_*'\|_2,\\
 \|w_{0x}\|_2&=A^{7/4}\|F_*''\|_2.
\end{align*}
Consequently $e_0(n_0+e_0)^3=O(A^{-1/2})\to0$.
For all sufficiently large $A$, the criterion holds, although the
velocity amplitude, relative energy, and primitive $H^2$ norm are
unbounded. The resulting solution converges in physical $H^1$ to the
fixed shock. The restriction is explicit: the integrated perturbation
is small, and the initial volume perturbation in this example is zero.
The argument does not establish stability for arbitrary large volume
or velocity perturbations.

\subsection{Large $L^1$ norm on a fixed support}
The small primitive does not force a small physical $L^1$ norm.
Fix a nonnegative nonzero $\chi\in C_c^\infty(\R)$ and let
\[
 v_0=V_0,\qquad \psi_0(x)=\frac{A}{K}\chi(x)\sin(Kx),\qquad
 u_0-U_0=\psi_{0x}
 =A\chi(x)\cos(Kx)+\frac{A}{K}\chi'(x)\sin(Kx).
\]
Both excess integrals vanish. As $K\to\infty$,
\[
 e_0=O(A/K),\quad n_0=O(1+A),\quad
 \|u_0-U_0\|_1\sim\frac{2A}{\pi}\|\chi\|_1,\quad
 \|u_0-U_0\|_2^2\sim\frac{A^2}{2}\|\chi\|_2^2.
\]
The averaging assertions follow by approximating the periodic
functions $|\cos|$ and $\cos^2$ by trigonometric polynomials
and applying the Riemann--Lebesgue lemma. Also
$\|u_0-U_0\|_\infty\asymp A$.
Choose $K=A^6$ and $\delta=A^{-10}$. Then
\[
 e_0=O(A^{-5}),\quad n_0=O(A),\quad
 d_\delta=O_R(A^{-5}(1+\log A)^2),
\]
and the left side of \eqref{eq:main-large-test} is at most
\[
 C_R e^{C_R\sqrt{1+\log A}}A^{-2}(1+\log A)^2\longrightarrow0.
\]
Thus the strong shock is fixed, the second shock is weak, and
the added velocity has unbounded amplitude, $L^1$ norm, and
relative energy. Its support may contain either shock core.
The velocity gradient is finite but unbounded along this family.

\section{Separate budgets for low and high defects}
\label{sec:split-validation}
The full $H^2$ defect norm in Proposition~\ref{prop:alt-validation}
is convenient for the reference construction, but is unnecessarily
strong for rapidly oscillating far fields. The following version
keeps the derivative that enters each energy.

\begin{proposition}[Split comparison estimate]\label{prop:split-validation}
Retain \eqref{eq:alt-reference}, the primitive variables, and fixed
positive bounds $m_*\leq\bar v\leq M_*$. Suppose
\[
 \|\bar v_x\|_\infty\leq L,
 \quad\|\bar u_x\|_\infty\leq L+\lambda(t),
 \quad\|\bar v_t\|_\infty\leq L+b(t),
 \quad\|\bar u_{xx}\|_\infty\leq L+\rho(t),
\]
where the three additional functions are nonnegative. Put
\begin{align*}
 r_0&=\|\mathcal F\|_2+\|\mathcal H\|_2,
 &D_0&=\int_0^T r_0\,dt,\\
 r_1&=\|f\|_2+\|\mathcal G_x\|_2+\|\mathcal H_x\|_2,
 &D_1&=\int_0^T r_1\,dt,\\
 A&=\int_0^T\|(\bar v_t/\bar v)_+\|_\infty\,dt,
 &B&=\int_0^T(b+\lambda^2)\,dt.
\end{align*}
For constants depending only on $m_*,M_*,L$, set
\[
 \Gamma=C e^{C(A+B)},\qquad
 e=\Gamma(e_0+D_0),\qquad
 n=\Gamma(n_0+e_0+D_0+D_1).
\]
The condition $en^3<\kappa$ implies
\eqref{eq:alt-low-bound}--\eqref{eq:alt-physical-bound}, with
$e,n$ on their right sides. The higher velocity norm is finite
if its initial value is finite and
\[
 \int_0^T\rho^2\,dt<\infty,\qquad
 \int_0^T\|\mathcal G_{xx}\|_2\,dt<\infty.
\]
These last two quantities need not be small. If all the displayed
integrals are finite for $T=\infty$, then
$\|(q,w)(t)\|_{H^1\times H^1}\to0$.
The reference need not have constant pointwise end states:
the error and its primitives must belong to the stated spaces.
\end{proposition}
\begin{proof}
The identities \eqref{eq:alt-low-identity},
\eqref{eq:alt-effective-identity}, and
\eqref{eq:alt-physical-identity} are unchanged. They imply
\begin{align*}
 E'+c\|q\|_2^2&\leq3a(t)E+C\sqrt E\,r_0,\\
 F'+c\|q_x\|_2^2&\leq C\|q\|_2^2+CbF+C\sqrt F\,r_1,\\
 G'+c\|w_x\|_2^2&\leq C\|q\|_2^2+C(b+\lambda^2)G
                                      +C\sqrt G\,r_1.
\end{align*}
Use integrating factors, followed by
\eqref{eq:alt-qx} and the two interpolation inequalities.
For the higher velocity norm, direct differentiation gives
\[
 Z'+c\|w_{xx}\|_2^2
 \leq C(1+\|q_x\|_2^4)Z
   +C(1+\lambda^2)\|q_x\|_2^2
   +C(1+\lambda^2+\rho^2)\|q\|_2^2
   +C\sqrt Z\,\|\mathcal G_{xx}\|_2.
\]
The right side is integrable apart from the last term, which
is handled by a quadratic inequality for $\sqrt{\sup Z}$.
For convergence, use $I=\int\Xi q$ exactly as in the preceding
proof. This gives $F,G\in L^1_t$, then $F,G,Z\to0$.
Integration by parts is justified with spatial cutoffs and the
$L^2$ error bounds, without limits for the reference at infinity.
\end{proof}
\section{Large quasiperiodic solutions about a constant state}
\label{sec:qp-far-field}
We use a finite-dimensional frequency vector; the nonlinear solution
will generally contain infinitely many Fourier modes. Let
$\theta\in\mathbb T^d=(\R/2\pi\mathbb Z)^d$ and
\[
 D=\Omega\omega\cdot\nabla_\theta,\qquad \Omega\geq1,
 \qquad |\omega\cdot k|\geq\gamma\langle k\rangle^{-\tau}
       \quad(0\ne k\in\mathbb Z^d).
\]
All means in this section are torus means. The concrete choice
$d=2$, $\omega=(1,\sqrt2)$ has $\tau=1$: multiply
$k_1+\sqrt2 k_2$ by its conjugate and use the nonzero integer
$k_1^2-2k_2^2$. Pullback by $\theta=\Omega\omega x$ gives a
quasiperiodic function of $x$.

\begin{lemma}[Two energy levels on the torus]\label{lem:qp-energies}
Fix $a>0$ and an integer $s>d/2+1$. Let $q=v-a$, with
$\langle q\rangle=\langle u\rangle=0$, and put
\[
 c^2=2/a^3,\quad B=\log(v/a),\quad h=u-DB,
 \quad D\phi=q,\quad D\Xi=h,
 \quad\langle\phi\rangle=\langle\Xi\rangle=0.
\]
For initial sizes
$e_s=\|\phi_0\|_{H^s}+\|\Xi_0\|_{H^s}$ and
$M_s=1+\|(q_0,u_0,h_0)\|_{H^s}$, sufficiently small
$e_sM_s$ gives
\begin{align}
 \sup_t\|(\phi,\Xi)(t)\|_{H^s}^2
                +\int_0^\infty\|q\|_{H^s}^2dt
       &\leq C e_s^2,\label{eq:qp-low}\\
 \sup_t\|(q,u,h,Dq)(t)\|_{H^s}^2
       +\int_0^\infty(\|Dq\|_{H^s}^2+\|Du\|_{H^s}^2)dt
       &\leq C M_s^2.\label{eq:qp-high}
\end{align}
The constants do not depend on $\Omega\geq1$. In particular,
for $q_0=0$ and $u_0=A\sum_{j=1}^d\cos\theta_j$,
these bounds hold at any specified finite Sobolev order once
$\Omega\geq C_s(1+A)^2$.
\end{lemma}
\begin{proof}
Use the usual derivative inner product $\langle\cdot,\cdot\rangle_s$.
The primitive equations, including the necessary constant mode, are
\[
 \phi_t=u=D\Xi+DB,\qquad
 \Xi_t=c^2q-N+\langle N\rangle,
 \qquad N=p(a+q)-p(a)+c^2q.
\]
Since $D$ is skew adjoint and commutes with phase derivatives,
\begin{align*}
 E_s&=\tfrac12(\|\phi\|_s^2+c^{-2}\|\Xi\|_s^2),
 &E_s'&=-\langle q,B\rangle_s-c^{-2}\langle\Xi,N\rangle_s,\\
 F_u&=\tfrac12(\|u\|_s^2+c^2\|q\|_s^2),
 &F_u'&=-\langle Du,v^{-1}Du\rangle_s+\langle Du,N\rangle_s,\\
 F_h&=\tfrac12(\|h\|_s^2+c^2\|q\|_s^2),
 &F_h'&=-c^2\langle Dq,DB\rangle_s+\langle Dh,N\rangle_s.
\end{align*}
These are identities, not constant-coefficient approximations.
Use $Dh=Du-D^2B$ in the last term, so that
\[
 \langle Dh,N\rangle_s
       =\langle Du,N\rangle_s+\langle DB,DN\rangle_s.
\]
The Sobolev algebra and composition estimates give, when
$\|q\|_s+\|\Xi\|_s$ is sufficiently small,
\[
 E_s'+c_0\|q\|_s^2\leq0,\qquad
 (F_u+F_h)'+c_0(\|Dq\|_s^2+\|Du\|_s^2)
                                      \leq C\|q\|_s^4.
\]
For example $B=q/a+O_{H^s}(\|q\|_s^2)$,
$\|N\|_s\leq C\|q\|_s^2$, and
$\|DN\|_s\leq C\|q\|_s\|Dq\|_s$.
No norm of $u$ is assumed small.
The identity $Dq=v(u-h)$ bounds $Dq$ by the physical energy.
Fourier Cauchy--Schwarz gives exactly
\[
 \|q\|_s^2\leq\|\phi\|_s\|Dq\|_s\leq C e_sM_s.
\]
It requires no lower bound on individual frequencies.
This improves the bootstrap and proves both estimates.
For the displayed data, $h_0=u_0$, $\phi_0=0$, and
$\Xi_0=(A/\Omega)\sum_j\sin\theta_j/\omega_j$.
Thus $e_s\leq C_sA/\Omega$ and $M_s\leq C_s(1+A)$.

The argument applies first on the local strong-solution interval.
Local existence is obtained by regularizing the periodic equations
and using the constant symmetrizer for $(q,u)$ while $q$ is small;
the diffusion term controls $Du$ at the differentiated order.
Here $D$ is a fixed constant vector field. All nonlinear derivatives
are in this direction, so ellipticity in the other phase directions
is not required for the Sobolev iteration. Smooth initial data may
be approximated at one additional phase order. The estimates above
give positive volume, bounded $H^s$ norms, and the time-integrated
directional derivative needed for continuation. Taking $s$ above
the embedding threshold and then passing to the regularized limit
gives a unique global strong solution. Constants in the local
construction may depend on the fixed $\Omega$; the a priori bounds
\eqref{eq:qp-low}--\eqref{eq:qp-high} do not.
\end{proof}

\begin{lemma}[Decay without a uniform spectral gap]\label{lem:qp-decay}
Under the preceding hypotheses at sufficiently many phase orders,
the energy of $(q,u,h,\phi,\Xi)$ in $H^s$ decays at any prescribed
algebraic rate. For the finite-mode initial data in
Lemma~\ref{lem:qp-energies}, the constants can be chosen independently
of sufficiently large $\Omega$.
\end{lemma}
\begin{proof}
Set $I_s=\langle\Xi,q\rangle_s$. Directly,
\[
 I_s'=c^2\|q\|_s^2-\langle N,q\rangle_s
              -\|h\|_s^2-\langle h,DB\rangle_s.
\]
For a fixed sufficiently large $K$ and small $\epsilon>0$,
\[
 \mathscr E_s=F_u+F_h+K E_s+\epsilon I_s
       \asymp\|(q,u,h,\phi,\Xi)\|_s^2
\]
satisfies
\[
 \mathscr E_s'+c\mathscr D_s\leq0,\qquad
 \mathscr D_s=\|q\|_s^2+\|h\|_s^2
                         +\|Dq\|_s^2+\|Du\|_s^2.
\]
The Diophantine bound and the zero means give
$\mathscr E_{s-\tau}\leq C\mathscr D_s$; the inverse of $D$
loses $\tau$ phase derivatives and contributes $\Omega^{-1}\leq1$.
If $\mathscr E_{s+m}\leq C(1+A)^2$, interpolation implies
\[
 \mathscr E_s'
   \leq-c(1+A)^{-2\tau/m}\mathscr E_s^{1+\tau/m},\qquad
 \mathscr E_s(t)\leq C(1+A)^2(1+t)^{-m/\tau}.
\]
For $\tau=0$ the same argument gives exponential decay.
Choosing a finite sufficiently large $m$ gives each claimed rate.
Weighted time integrals of $\mathscr D_s$ follow by multiplying
the differential inequality by $(1+t)^r$ and integrating.
\end{proof}

For the following estimates it is useful to use the Wiener norms
\[
 |f|_j=\sum_{k\in\mathbb Z^d}\langle k\rangle^j|\widehat f(k)|.
\]
They are algebras, dominate the corresponding uniform norms, and
are bounded by $H^{j+d/2+1}$. Unlike a modewise estimate followed
by a Sobolev summation, they introduce no extra derivative loss
in a time-integrated Fourier multiplier bound.

\begin{lemma}[Integrated bounds for fast, large far fields]
\label{lem:qp-fast-integrals}
Fix a nonnegative integer $r$ and a finite Wiener order $j$.
For $q_0=0$, $u_0=A\sum\cos\theta_i$, take a sufficiently large
finite phase regularity and then $\Omega$ sufficiently large.
There is a polynomial $P_{r,j}$, independent of $\Omega$, such that
\begin{align}
 \sup_t |q(t)|_j&\leq\Omega^{-1}P_{r,j}(1+A),
 &\sup_t|Dq(t)|_j&\leq C_j(1+A),\label{eq:qp-fast-sup}\\
 \int_0^\infty(1+t)^r
       (|q|_j+|Du|_j+|u|_j+|\phi|_j)dt
       &\leq\Omega^{-1/2}P_{r,j}(1+A),\label{eq:qp-small-integrals}\\
 \int_0^\infty(1+t)^r(|Dq|_j+|D^2u|_j)dt
       &\leq P_{r,j}(1+A).\label{eq:qp-large-integrals}
\end{align}
Also $\int_0^\infty|Du|_j^2dt\leq C_j(1+A)^2$.
Every fixed higher physical derivative has a finite weighted
time integral, without a claim uniform in $\Omega$.
\end{lemma}
\begin{proof}
Write $\nu=1/a$ and
\[
 q_t=Du,\quad u_t=c^2Dq+\nu D^2u+Df,\qquad
 f=(v^{-1}-a^{-1})Du-N.
\]
At a nonzero frequency $\xi=\Omega\omega\cdot k$, the matrix is
\[
 M(\xi)=\begin{pmatrix}0&i\xi\\c^2i\xi&-\nu\xi^2\end{pmatrix},
 \qquad
 \lambda_\pm=\frac{-\nu\xi^2\pm
                \sqrt{\nu^2\xi^4-4c^2\xi^2}}2.
\]
Denote the second column of $e^{tM}$ by $(K_q,K_u)^T$.
For sufficiently large $|\xi|$, the slow eigenvalue stays in a
fixed negative interval and the fast eigenvalue is comparable to
$-\xi^2$. The explicit formulas
\[
 K_q=i\xi\frac{e^{\lambda_+t}-e^{\lambda_-t}}
                        {\lambda_+-\lambda_-},\qquad
 K_u=\frac{\lambda_+e^{\lambda_+t}
                      -\lambda_-e^{\lambda_-t}}
                        {\lambda_+-\lambda_-}
\]
give
$\int(1+t)^r|K_q|dt\leq C_r/|\xi|$ and
$\int(1+t)^r|K_u|dt\leq C_r/\xi^2$.
For sufficiently small $|\xi|$, both kernels are bounded by
$C e^{-c_0\xi^2t}$, so their weighted integrals are at most
$C_r|\xi|^{-2r-2}$. The intervening compact frequency range
has uniform exponentially decaying bounds; at a repeated root
use the continuous limit $t e^{\lambda t}$.
In addition $\sup_t|\xi K_q(t,\xi)|\leq C$.

These formulas, convolution, and
$(1+t)^r\leq(1+t-s)^r(1+s)^r$ imply, with a finite phase loss
$\ell=\ell(r,\tau)$,
\begin{align*}
 \sup_t|q|_j&\leq C A/\Omega+C\|f\|_{L^1_t W_j},\\
 \|q\|_{L^1_r W_j}+\|Du\|_{L^1_r W_j}
       &\leq C A/\Omega+C_r\|f\|_{L^1_r W_{j+\ell}},\\
 \|u\|_{L^1_r W_j}
       &\leq C A/\Omega^2+C_r\Omega^{-1}
                                      \|f\|_{L^1_r W_{j+\ell}},\\
 \|D^2u\|_{L^1_r W_j}+\|Dq\|_{L^1_r W_j}
       &\leq C A+C_r\|Df\|_{L^1_r W_j}
                        +C_r\|f\|_{L^1_r W_{j+\ell}}.
\end{align*}
Here $L^1_r$ denotes the weight $(1+t)^r$.
In the last line, split $|\xi|\geq1$ from $|\xi|<1$:
the large-frequency multiplier is $C_r|\xi|$, while the
small-frequency multiplier is a finite inverse power of $|\xi|$.
The latter is absorbed by $\ell$, using $\Omega\geq1$.
The initial finitely many nonzero modes are all in the
large-frequency region once $\Omega$ is increased.

By \eqref{eq:qp-low}--\eqref{eq:qp-high}, at every required
finite phase order,
\[
 \|f\|_{L^1_t H^s}\leq C(1+A)^2/\Omega.
\]
Weighted versions follow by interpolation. Indeed
$\int\|q\|_s^2\leq C(1+A)^2\Omega^{-2}$, whereas
Lemma~\ref{lem:qp-decay} gives
$\int(1+t)^R\|q\|_s^2\leq C_R(1+A)^2$.
Take $R\geq4r$ and interpolate to obtain
\[
 \int(1+t)^{2r}\|q\|_s^2dt\leq C(1+A)^2/\Omega,
 \qquad
 \|f\|_{L^1_r H^s}\leq C(1+A)^2/\sqrt\Omega.
\]
The Wiener estimates and the first two conclusions follow.
The identity $Dq=v(u-h)$ gives the second supremum bound.
Finally
\[
 |Df|_j\leq C|q|_j|D^2u|_j
             +C|Dq|_j|Du|_j+C|q|_j|Dq|_j.
\]
The first coefficient is $O(\Omega^{-1}P(1+A))$ and is
absorbed in the bound for $D^2u$. The other terms use the
already proved small integrals and $\sup|Dq|_j\leq C(1+A)$.
This proves \eqref{eq:qp-large-integrals}. The primitive
bound follows from $\phi=D^{-1}q$ at a higher phase order.
The squared $Du$ bound follows from the Sobolev energy, and
higher finite integrals follow from decay at higher phase order
and $D=\Omega\omega\cdot\nabla_\theta$.
\end{proof}

\section{Attaching the quasiperiodic far fields to two shocks}
\label{sec:qp-coupling}
The far-field estimates do not by themselves prove shock stability.
This section gives the cutoff and conservation correction, including
the different sizes of their two defect budgets. We take
$\omega=(1,\sqrt2)$ for a concrete genuinely quasiperiodic family.

\begin{lemma}[Exterior localization of the prescribed references]
\label{lem:baseline-exterior}
Fix $R,\delta$ and the initial centers. The piecewise early, late,
and final references used in the proof of Theorem~\ref{thm:strong-weak}
have exponentially small spatial jets in the exterior cones
\[
 x<a_1-L-c_*t,\qquad x>a_2+L+c_*t,
\]
relative to their respective constant end states. Here $c_*$ is
fixed sufficiently large. For every finite required derivative order,
the bounds are $C_{R,\delta,j}e^{-\eta_{R,\delta}L}$, and their
weighted time integrals on the final interval have the same bound.
On the preceding finite interval their time integrals have an
additional finite constant depending on $R,\delta$.
\end{lemma}
\begin{proof}
On $[0,T_*]$, $T_*=T_{\rm e}+T_{\rm L}$ is finite once
$R,\delta$ are fixed. The initial profile tails have exponential
weights. The transported acoustic tails preserve such weights.
The scalar diffusion equations have bounded drift and uniformly
positive diffusion; $C e^{C_\eta t-\eta|x|}$, on each exterior
half-line, is a supersolution for their deviations from the end
states. Boundary forcing is confined to the bounded moving core.
The Gaussian repairs obey the same estimate by
\[
 \int e^{\eta|x|}G_t(x-y)\,dx
            \leq2e^{\eta|y|+\eta^2t/2}.
\]
The explicit sourced Burgers kernels and the exponentially
localized strong-profile kernel preserve a smaller exponential
weight. Products preserve it because the remaining factors are
bounded. The positive-time derivative bounds in
Appendix~\ref{app:scalar-boundary}, or differentiation of the
explicit heat formulas, give the finite spatial jets needed here.
At the compatible initial endpoint the same jets follow from the
specified smooth data. Constants may grow with $T_*$; they are
fixed before $\Omega$ is chosen. After $T_*$ the baseline is
the original two profiles. Choosing $c_*$ strictly larger than
their speeds gives exponential decay in both $L$ and $t$.
This proves all asserted bounds, including the two one-sided
limits at each reference change.
\end{proof}

Let $(a_-,b_-)=(R,s_R(R-1))$ and
$(a_+,b_+)=(1+\delta,-s_\delta\delta)$. At each end take the
exact torus solution of Section~\ref{sec:qp-far-field} with
volume $a_\pm+q_\pm$, velocity $b_\pm+z_\pm$, and data
\[
 q_\pm(0)=0,\qquad
 z_\pm(\theta,0)=A(\cos\theta_1+\cos\theta_2).
\]
Its mean-zero volume primitive satisfies
$D\phi_\pm=q_\pm$, $\phi_{\pm,t}=z_\pm$.
All these functions are pulled back by $\theta=\Omega\omega x$.
Choose smooth cutoffs $\chi_-$ and $\chi_+$, equal to one in
their respective outer half-lines and zero inside the cones,
with transition width one. Their centers move with velocities
$-c_*$ and $c_*$. Define
\begin{equation}\label{eq:qp-mass-exact-lift}
 Q_{\rm tail}=\partial_x\sum_{\pm}\chi_\pm\phi_\pm,
 \qquad
 W_{\rm tail}=\partial_t\sum_{\pm}\chi_\pm\phi_\pm.
\end{equation}
In particular $(Q_{\rm tail})_t-(W_{\rm tail})_x=0$
exactly, even though neither tail need be integrable on $\R$.

\begin{lemma}[Exact defect and its two means]\label{lem:qp-defect}
Let $(V,U)$ be any of the baseline references. Temporarily put
$\widehat V=V+Q_{\rm tail}$,
$\widehat U=U+W_{\rm tail}$. Define
\begin{align*}
 K_\pm&=-p(a_\pm+q_\pm)+p(a_\pm)
                         +Dz_\pm/(a_\pm+q_\pm),\\
 \mathcal L&=p(\widehat V)-p(V)
       -\left\{\frac{U_x+(W_{\rm tail})_x}{\widehat V}
                                  -\frac{U_x}{V}\right\}
       +\sum_\pm\chi_\pm K_\pm,\\
 \mathcal S&=\sum_\pm\left(2\chi_{\pm,t}z_\pm
               +\chi_{\pm,tt}\phi_\pm-\chi_{\pm,x}K_\pm\right).
\end{align*}
The added mass defect is zero, and the added momentum defect is
$\partial_x\mathcal L+\mathcal S$. The function $\mathcal S$
is supported in the two moving transition intervals, while
$\mathcal L$ and its needed derivatives are spatially integrable.
Consequently the added momentum-defect mean is
$J(t)=\int_\R\mathcal S(x,t)\,dx$.
\end{lemma}
\begin{proof}
The mass identity was already noted. The far-field equation is
$z_{\pm,t}=\partial_x K_\pm$. Thus
\[
 (W_{\rm tail})_t
       =\partial_x\sum\chi_\pm K_\pm+\mathcal S,
\]
which gives the momentum formula. Where $\chi=1$ and the baseline
is exactly its constant end state, $\mathcal L=0$ identically.
For the actual baseline, the remaining terms carry an exponentially
small baseline tail, so they are integrable by
Lemma~\ref{lem:baseline-exterior}. This also proves that their
derivative has zero integral. No limit of a quasiperiodic flux
at spatial infinity has been used.
\end{proof}

To cancel $J$, use two extra shifts of the original shock profiles.
Write $[v]_1=1-R$, $[v]_2=\delta$,
$[u]_1=-s_R(R-1)$, and $[u]_2=-s_\delta\delta$. Set
\begin{equation}\label{eq:qp-shift-ode}
 \begin{pmatrix}[v]_1&[v]_2\\ {}[u]_1&[u]_2\end{pmatrix}
 \begin{pmatrix}\beta_1'\\\beta_2'\end{pmatrix}
       =\begin{pmatrix}0\\J\end{pmatrix},\qquad \beta_i(0)=0.
\end{equation}
The determinant is $(R-1)\delta(s_R+s_\delta)>0$. Explicitly,
\[
 \beta_1'=-\frac{J}{(R-1)(s_R+s_\delta)},\qquad
 \beta_2'=-\frac{J}{\delta(s_R+s_\delta)}.
\]
Add to each baseline the profile differences
\begin{equation}\label{eq:qp-phase-lift}
 \Delta V=\sum_i\{V_i(x-s_it-a_i-\beta_i)-V_i(x-s_it-a_i)\},
 \quad
 \Delta U=\sum_i\{U_i(x-s_it-a_i-\beta_i)-U_i(x-s_it-a_i)\}.
\end{equation}
Here $s_1=-s_R$, $s_2=s_\delta$. The complete reference is
\[
 \bar v=V+\Delta V+Q_{\rm tail},\qquad
 \bar u=U+\Delta U+W_{\rm tail}.
\]
In the definition of $\mathcal L$, use $V+\Delta V,U+\Delta U$
in place of $V,U$; $\mathcal S$ and $J$ do not change.

\begin{lemma}[Small primitive defect with a bounded physical defect]
\label{lem:qp-coupling-budgets}
Fix $R,A$, the initial centers, and then $\delta>0$. Take
$L=L_0(R,\delta,a_1,a_2)+\Omega^{1/8}$. For sufficiently large
$\Omega$, the complete reference is positive and the following
estimates hold. The additional low defect budget is at most
$C_{R,\delta,A,a_1,a_2}\Omega^{-1/4}$. Its additional physical
defect budget is bounded by $C_{R,A}$, after increasing $\Omega$
depending on the already fixed parameters. The coefficients in
Proposition~\ref{prop:split-validation} satisfy
\[
 L\leq C_{R,A},\qquad
 A+B\leq C_{R,A}(1+\sqrt{L_\delta}),
\]
where the $L$ on this display denotes the coefficient bound in
that proposition, not the exterior distance. The high-derivative
integrals required there are finite. The constants in these last
coefficient bounds are independent of $\Omega$ and small $\delta$.
Also $\beta_i(t)$ have finite limits.
\end{lemma}
\begin{proof}
We spell out the size distinction. In a transition interval,
write $\chi_t=-c\chi_x$, with $c=\pm c_*$. Then
\[
 Q_{\rm tail}=\chi q+\chi_x\phi,
 \qquad
 (W_{\rm tail})_x=\chi Dz+\chi_xz-c\chi_{xx}\phi-c\chi_xq.
\]
The pressure contribution to $\mathcal L$, for a constant
baseline, has its linear $\chi q$ term canceled. What remains
is $O(\phi)+O(q^2+\phi^2)$. The leading viscosity contribution
is a coefficient $O(q+\phi)$ times $Dz$, together with the
displayed cutoff terms. Lemma~\ref{lem:qp-fast-integrals} therefore
gives, with $r=4$,
\[
 \int(1+t)^r(\|\mathcal L\|_2+
                    \|\mathcal S\|_1+\|\mathcal S\|_2)dt
       \leq C_{R,A}\Omega^{-1/2}
                   +C_{R,\delta,A}e^{-\eta\Omega^{1/8}}.
\]
For $\mathcal L_x$, the nonlinear terms are bounded using
\[
 \|qD^2z\|_{L^1_rL^\infty}
       +\|DqDz\|_{L^1_rL^\infty}
       +\|qDq\|_{L^1_rL^\infty}=O_{R,A}(\Omega^{-1/2}).
\]
There is, however, the linear cutoff term $c\chi_xDq/v$.
Its integrated size is $O_{R,A}(1)$, not asserted to vanish.
This is why the physical defect is allowed to be large:
\[
 \int(1+t)^r\|\mathcal L_x\|_2dt\leq C_{R,A}
                         +C_{R,\delta,A}e^{-\eta\Omega^{1/8}}.
\]
In the outer half-lines all terms instead contain an exponentially
small baseline jet. The largest required factor there is $D^2z$
in $\mathcal L_x$, whose integrated norm is bounded independently
of $\Omega$. Lemma~\ref{lem:baseline-exterior} applies.

The mean estimate implies
\[
 \int(1+t)^r(|\beta_1'|+|\beta_2'|)dt
       +\sup_t(|\beta_1|+|\beta_2|)
                   \leq C_{R,\delta,A}\Omega^{-1/2}.
\]
It proves convergence of the shifts and positivity of the
phase-corrected reference once $\Omega$ is large.
The extra mass source is
$-\sum_i\beta_i'V_i'(x-s_it-a_i-\beta_i)$ and has zero mean.
The non-divergence part of the momentum source is
$\mathcal S-\sum_i\beta_i'U_i'(x-s_it-a_i-\beta_i)$ and also
has zero mean, by \eqref{eq:qp-shift-ode}.
For any mean-zero integrable function $g$,
\[
 \|\partial_x^{-1}g\|_2^2
       \leq\|g\|_1\int|x-x_0|\,|g(x)|\,dx.
\]
Indeed its primitive is bounded by $\|g\|_1$, and its $L^1$
norm is bounded by the first absolute moment. The localized
profiles and the two transition intervals give a moment factor
$C_{R,\delta}(1+|a_2-a_1|+L+t)$.
Thus the integrated primitive cost is
$O_{R,\delta,A,a_1,a_2}(\Omega^{1/16-1/2})$.
The corresponding first derivatives use the sources themselves
and have no spatial moment loss.

The remaining phase-correction terms are flux derivatives. On
$[0,T_*]$ their primitive $H^1$ norm is bounded by
$C_{R,\delta}(|\beta_1|+|\beta_2|)$, by smooth dependence of
the fixed profiles and the fixed reference bounds. After $T_*$,
they are the difference between the interaction fluxes of the
shifted and unshifted composites. The tail bound in
Lemma~\ref{lem:source} gives an integrable Lipschitz bound in
$\beta$. These costs are $O_{R,\delta,A}(\Omega^{-1/2})$.
This proves the asserted defect estimates, weakened to
$\Omega^{-1/4}$ to absorb fixed constants and exponential tails.
The original defects contribute at most $C_{R,A}d_\delta$;
in $\mathcal H_x$ the additional coefficient is only the
uniformly bounded $\bar v_x$.

The tail contribution to $\bar v_x$ is bounded by
$\sup|Dq|_0+C\sup(|q|_0+|\phi|_0)\leq C_{R,A}$.
The tail contribution to $\bar u_x$ has squared time integral
bounded by $C_{R,A}$, and its absolute time integral in
$\bar v_t$ tends to zero. The terms involving $\beta'$ are
integrable. During the finite early and late intervals the
change in positive expansion is at most
$C_{R,\delta}T_*\sup|\beta|+C_{R,\delta}\int|\beta'|$;
increase $\Omega$ so it is at most one. On the final interval
the moving shifted profiles are compressive except for their
$\beta'$ contributions. This proves the coefficient estimates.
Finally the high derivatives have finite time integrals by
Lemma~\ref{lem:qp-fast-integrals} at higher phase order. They
may grow with $\Omega$, as allowed in the split proposition.
The exponential exterior localization controls their spatial
integrals. This completes the proof.
\end{proof}

\subsection{Proof of Result B}
\begin{proof}[Proof of Theorem~\ref{thm:qp-strong-weak}]
Let $C_{R,A}$ increase to cover the split comparison constants,
the bounded physical tail-defect budget, and the reference
switch estimates. Write
\[
 \mathcal K_{\delta,A}=C_{R,A}e^{C_{R,A}\sqrt{L_\delta}},
 \quad d_{\delta,A}=C_{R,A}\sqrt\delta L_\delta^2,
 \quad \epsilon_\Omega=C_{R,\delta,A,a_1,a_2}\Omega^{-1/4}.
\]
At time zero the tails have $\phi_\pm=q_\pm=0$ and the
extra shifts vanish. Thus the true error from the initial
complete reference is exactly the original small reference
matching error. At subsequent reference changes the same tail
and phase corrections occur on both sides and cancel. Their
primitive-$H^2$ differences are precisely the old ones.
Proposition~\ref{prop:split-validation} consequently gives
the envelopes
\[
 e\leq\mathcal K_{\delta,A}(d_{\delta,A}+\epsilon_\Omega),
 \qquad
 n\leq\mathcal K_{\delta,A}
                    (1+C_{R,A}+d_{\delta,A}+\epsilon_\Omega).
\]
First choose $\delta$ so that the product $en^3$, with
$\epsilon_\Omega=0$, is smaller than half the bootstrap radius.
This is possible because
$\sqrt\delta L_\delta^2e^{C_{R,A}\sqrt{L_\delta}}\to0$.
Then choose $\Omega$ large enough for the far-field estimates,
all the coupling estimates, and the remaining half of that
radius. In particular no constant depending on $\Omega$ is
used before making this choice. The bootstrap closes on the
three intervals, including the final infinite one.

For completeness, local solvability here uses the affine
reference class, not the constant-end-state theorem of
Mellet--Vasseur. With a fixed smooth reference and its localized
defects, solve
$q_t=w_x-f$ together with the uniformly parabolic momentum
equation for $w$. On a short interval, the usual regularized
iteration has $q,w\in C H^1$, $w\in L^2 H^2$ and preserves
positive volume. One obtains the volume derivative from
$q_x(t)=q_{0x}+\int_0^t(w_{xx}-f_x)ds$; the parabolic energy
controls the integral on each finite interval. Difference
estimates at one lower order give uniqueness and convergence
of the iteration. Reference derivatives are bounded on every
finite interval for the fixed $\Omega$. The split comparison
and its higher-velocity estimate supply exactly the volume and
Sobolev bounds needed to continue this local solution. The
primitive equations propagate the initially $H^2$ error
primitives because both defects have $L^2$ primitives.

The final infinite-interval conclusion of the split comparison
proves decay of the localized error in $H^1$. Torus decay makes
the tails tend to zero uniformly, including the cutoff terms
in \eqref{eq:qp-mass-exact-lift}. The shifts converge by their
integrable derivatives, giving the asserted uniform convergence
to the shifted composite.

Finally rational independence gives the spatial mean
\[
 \lim_{T\to\infty}\frac1T\int_0^T
       [\cos(\Omega x)+\cos(\sqrt2\Omega x)]^2dx=1.
\]
The same translation flow is equidistributed on $\mathbb T^2$;
the mean of its absolute $p$th power is positive for every
$p>0$. This can also be proved by uniform trigonometric
approximation of the continuous function
$|\cos\theta_1+\cos\theta_2|^p$. Removing a finite interval
does not change that mean. Hence the initial perturbation is
nonintegrable for every finite $p$, and the kinetic energy
per unit length in either far field is $A^2/2$.
\end{proof}

\begin{remark}[What is integrated, and what converges]
The quasiperiodic far field has a bounded mean-zero torus
primitive, not an $L^2(\R)$ primitive. Only the localized
remainder after subtracting the complete reference has an
$L^2(\R)$ primitive. The theorem asserts $H^1$ convergence of
that remainder and uniform convergence of the full solution
to the limiting shocks. It does not assert finite physical
$H^1$ distance between the full solution and the shocks.
Large localized packets may also be added: replace the two
envelopes in the proof by
\[
 e\leq\mathcal K_{\delta,A}(e_0+d_{\delta,A}+\epsilon_\Omega),
 \quad n\leq\mathcal K_{\delta,A}
       (n_0+C_{R,A}+e_0+d_{\delta,A}+\epsilon_\Omega)
\]
and impose $en^3<\kappa_{R,A}$. This combines the localized
large-data mechanism with the large quasiperiodic tails.
\end{remark}

\begin{remark}[Relation to periodic far-field constructions]
The use of exact evolving far fields and compensating profile
shifts follows the strategy of Huang--Yuan~\cite{HY}. The present
argument additionally needs the torus estimates, the small-divisor
loss, and the split defect budget. Fourier components are not
treated as independent nonlinear periodic solutions: products
generate all mixed frequencies $\Omega\omega\cdot k$, which
are included in the Sobolev and Wiener estimates. The amplitude
may be large because the frequency is chosen still larger;
no conclusion for arbitrary large low-frequency tails is claimed.
\end{remark}

\appendix
\section{Existence and regularity for the scalar boundary problem}\label{app:scalar-boundary}
This appendix supplies the auxiliary parabolic construction used in
Sections~\ref{sec:early-coupling} and \ref{sec:early-reference}.
The fixed-boundary transformation also applies to the returning-wave
problem in Section~\ref{sec:wave-response}.

\subsection{Global existence of the scalar coupling}
\begin{proposition}[Global auxiliary scalar solution]\label{prop:robin-existence}
Fix \(R>1\). For sufficiently small \(\delta\), smooth localized
initial data for the closed coupling in
Corollary~\ref{cor:closed-robin}, satisfying its amplitude, variation,
gradient, and integrable second-derivative bounds and the Robin
compatibility condition, produce a unique global classical
auxiliary solution. Assume a finite initial moment
\(\int_0^\infty y|a_0'(y)|\,\mathrm dy\).
The preceding uniform a priori estimates apply to this solution.
Higher smoothness at the initial corner is obtained by the
corresponding compatibility conditions; smoothness for positive
time does not require all such conditions.
\end{proposition}
\begin{proof}
We give the reduction needed for the local parabolic construction,
including its nonlocal coefficients. Write \(h=\log a\).
The boundary condition is
\[
 h_y(0,t)=g(h(0,t);X(t),t),\qquad
 g(z;X,t)=2\mathcal{B}(e^z;V_L(X,t),U_L(X,t)).
\]
Choose a smooth compactly supported \(\chi(y)\) on the half-line
with \(\chi(0)=0,\chi'(0)=1\).
Let \(\Phi(y,z;X,t)\) be the time-\(\chi(y)\) flow of the ordinary
differential equation \(\dot H=g(H;X,t)\), starting at \(z\).
One can take the support and maximum of \(\chi\) small, depending
only on \(R\). On the relevant compact range this is a smooth
diffeomorphism in \(z\), with \(\Phi_z\) bounded above and below.
Also \(\Phi(0,z;X,t)=z\), \(\Phi_y(0,z;X,t)=g(z;X,t)\), and
\(\Phi=z\) off a fixed compact interval.

Set \(h(y,t)=\Phi(y,z(y,t);X(t),t)\).
The boundary condition becomes exactly \(z_y(0,t)=0\).
Indeed \(\Phi_z(0,z;X,t)=1\). With subscripts on \(\Phi\)
denoting partial derivatives at fixed values of its other
arguments, the chain rule gives
\[
 \begin{aligned}
 h_t&=\Phi_z z_t+\Phi_X X'+\Phi_t,\\
 h_y&=\Phi_y+\Phi_z z_y,\\
 h_{yy}&=\Phi_{yy}+2\Phi_{yz}z_y+\Phi_{zz}z_y^2+\Phi_z z_{yy}.
 \end{aligned}
\]
Since \(h_t=\nu(e^h)h_{yy}-\beta h_y\), substitution and
division by \(\Phi_z\) give
\[
 \begin{aligned}
 z_t={}&\nu(e^\Phi)z_{yy}
          +\mathcal{A}(y,t,z,X,z(0,t))z_y\\
       &\quad+\mathcal{B}_1(y,t,z,X)z_y^2
          +\mathcal{C}_1(y,t,z,X,z(0,t)),\\
 X'={}&\sigma(V_L(X,t),e^{z(0,t)}).
 \end{aligned}
\]
For later use the coefficients are explicitly
\begin{equation}\label{eq:robin-transformed-coefficients}
 \begin{aligned}
 d&=\nu(e^\Phi),\qquad
 \beta=F_\delta'(e^\Phi)-\sigma(l,e^{z(0,t)}),\qquad l=V_L(X,t),\\
 \mathcal A&=2d\frac{\Phi_{yz}}{\Phi_z}-\beta,
       \qquad \mathcal B_1=d\frac{\Phi_{zz}}{\Phi_z},\\
 \mathcal C_1&=
   \frac{d\Phi_{yy}-\beta\Phi_y-\Phi_t
                   -\Phi_X\sigma(l,e^{z(0,t)})}{\Phi_z}.
 \end{aligned}
\end{equation}
The coefficients are smooth on the parameter neighborhood,
the diffusion coefficient is uniformly positive, and
\(\mathcal{C}_1\) is supported in a fixed spatial interval.
The transformed coefficients depend on the boundary value
\(z(0,t)\), but not on its time derivatives.

The local quasilinear construction now has a fixed homogeneous
Neumann domain. For example, use \(L^p(0,\infty)\times\mathbb R\)
and \(W^{2,p}_N(0,\infty)\times\mathbb R\), \(p>3\), after
subtracting the constant \(\log(1+\delta)\).
Their parabolic trace space embeds in \(C^1\).
Boundary evaluation, the coefficient functions above, and the
finite-dimensional equation for \(X\) are locally Lipschitz
in this space. The scalar uniformly elliptic Neumann operator
has local maximal parabolic regularity, obtained by reflection
at zero and localization on the half-line.
The usual frozen-coefficient contraction therefore gives a unique
maximal solution. This is the local quasilinear framework described
in Amann's Theorem 3.1~\cite{AmannNL}; the fixed-domain transformation
above is what permits its use here.

In particular, the subinterval requirement in that theorem
is satisfied, not merely maximal regularity on one full interval.
On a bounded admissible trace-space neighborhood the coefficient
\(d=\nu(e^\Phi)\) is uniformly positive and spatially \(C^1\).
Along a maximal-regularity trial path it is continuous in time
in the uniform norm. Frozen Neumann operators have maximal
\(L^p\) regularity; freezing on short time intervals and
perturbing the coefficient gives the same property on every
finite subinterval. The finite-dimensional component causes
no loss of regularity. The lower-order map takes the trace
space locally Lipschitz continuously into
\(L^p(0,\infty)\times\R\): products of gradients use their
\(L^\infty\) and \(L^p\) bounds, and the zeroth-order spatial
source is compactly supported.
Thus along trial paths this map has values in
\(L^\infty_t(L^p_x\times\R)\), supplying the theorem's
time exponent \(r>p\). Dependence on the current boundary
trace and on \(X(t)\) is causal. Smooth coefficient extensions
outside the admissible neighborhood, preserving ellipticity,
permit the abstract application; the resulting local solution
stays in that neighborhood by continuity.

It remains to exclude a finite endpoint \(T_*\) of that solution.
The maximum-principle and Bernstein estimates already proved
give \(|h|+|h_y|\leq C_R\delta\) on \([0,T_*)\).
Consequently \(|z|+|z_y|\leq C_R\delta\), with the far constant
understood in the bound for \(z\), and all coefficient values
stay in fixed compact sets. The first moment is controlled independently of higher scalar
estimates. Applying Kato's inequality to $a_y$ with weight $y$ gives
\[
 \frac{d}{dt}\int_0^\infty y|a_y|\,dy
 \leq C_R\operatorname{TV}_y a+\nu(m)|a_y(0,t)|
 \leq C_R\delta+C_R I(t).
\]
The trace estimate in Proposition~\ref{prop:robin-trace} therefore
bounds this moment on every finite interval. Since
$\|a-(1+\delta)\|_1\leq\int_0^\infty y|a_y|\,dy$, it gives
finite, uniform-on-$[0,T_*)$ $L^2$ bounds for
\(z-\log(1+\delta)\); its gradient has the same property.
The lower-order right side of the displayed equation, denoted
by \(F_z\), is bounded in \(L^\infty\) and in
\(L^2((0,T_*)\times(0,\infty))\).
Indeed it is at most quadratic in the bounded gradient, has
bounded drift, and has only a compactly supported zeroth-order
source.

Multiplication by \(-z_{yy}\) uses \(z_y(0,t)=0\) and yields
\[
 \tfrac12\frac{\mathrm d}{\mathrm dt}\|z_y\|_2^2
              +c_R\|z_{yy}\|_2^2
       \leq C_R\|F_z\|_2^2.
\]
Thus \(z_{yy},z_t\) have finite spacetime \(L^2\) norms up to
\(T_*\). One-dimensional parabolic Sobolev embedding makes
the principal coefficient uniformly H\"older continuous on every
closed positive-time subinterval ending at \(T_*\).
Linear parabolic \(W^{2,1}_p\) estimates with homogeneous
Neumann data then apply, because \(F_z\in L^p\) for every finite
\(p\geq2\). Reflection and localization give the same bounds
on the half-line. For \(p>3\) these estimates control the
gradient's H\"older norm. The equation and the smooth coefficients
then give the usual positive-time Schauder bounds.
In particular the solution has an admissible parabolic trace
at \(T_*\), while \(X\) has a finite limit and volume remains
strictly positive. The local construction restarts there,
contradicting maximality. This proves global continuation.
\end{proof}

\subsection{Uniform positive-time regularity}
The local linear estimates used below are the classical parabolic
\(L^p\) and Schauder estimates, including their oblique-boundary
versions; see Lieberman~\cite{Lieberman}, Chapters VII and XIII.
We spell out the reduction to a fixed Neumann boundary and the
coefficient bootstrap to track uniformity in the parameters.
\begin{lemma}[Uniform regularity of the closed Robin problem]
\label{lem:uniform-robin-regularity}
Use the compatible data and the closed auxiliary problem of
Proposition~\ref{prop:robin-existence}. For each fixed integer \(n\)
there are constants \(C_{R,n}\), independent of small \(\delta\),
of \(d_0\geq0\), and of the upper time endpoint, such that
\begin{equation}\label{eq:uniform-robin-jets}
 \sup_{t\geq2,\ y\geq0}
       |\partial_y^j\partial_t^i(a-1)(y,t)|
       \leq C_{R,n}\delta
       \qquad (j+2i\leq n).
\end{equation}
Time derivatives here are taken at fixed \(y=x-X(t)\).
Also \(X'\) is uniformly bounded and
\(|X^{(i)}(t)|\leq C_{R,i}\delta\) for each fixed \(i\geq2\),
on \(t\geq2\). Bounds at the initial corner are not asserted.

There is a local version preserving a small tail. If, on a fixed
neighborhood of the boundary and its preceding time cylinders,
\[
 |a-1|\leq A(t),\qquad
 |\partial_t^i(l-R,w_L-u_-)|\leq C_i A(t),
\]
and \(A(s)/A(t)\) is bounded for \(|s-t|\leq2\), then every
fixed derivative in \eqref{eq:uniform-robin-jets}, on a smaller
boundary neighborhood, is bounded by \(C_{R,n}A(t)\).
The coefficients needed for this local assertion use the
global uniform bounds just stated.
\end{lemma}
\begin{proof}
We establish uniform bounds on fixed parabolic cylinders and
then iterate the boundary estimates in increasing derivative order.
Use \(h=\log a=\Phi(y,z;X,t)\) and the homogeneous Neumann
condition \(z_y(0,t)=0\) from
Proposition~\ref{prop:robin-existence}. Write its equation as
\[
 z_t=d(y,t)z_{yy}+F_z,\qquad d=\nu(e^\Phi).
\]
The amplitude and gradient estimates give the initial bounds
\[
 |z|+|z_y|\leq C_R\delta,\qquad
 0<d_*\leq d\leq d^*,\qquad |F_z|\leq C_R\delta,\qquad |X'|\leq C_R.
\]
These statements hold uniformly on the half-line. To check the
source bound, use \eqref{eq:robin-transformed-coefficients}.
The transformation is the identity off a fixed
boundary interval; its zeroth-order source vanishes at
\(z=z(0)=0,\ l=R,\ w_L=u_-\). Its remaining terms are smooth
functions of these small quantities and of the explicit left
fields. All partial derivatives of those fields with respect to
\(X,t\), at fixed \(X\), are uniformly bounded. Thus the source
bound does not use \(m'\) or any higher trace derivative.

Here and below local parabolic norms are taken on cylinders of
fixed size, with smaller concentric cylinders on their left sides;
at \(y=0\) they are half-cylinders with the Neumann boundary.
There is no dependence on the length of the full existence interval.
For a fixed spatial cutoff \(\chi\), multiplication by
\(-\chi^2z_{yy}\) gives the exact identity
\begin{equation}\label{eq:robin-cutoff-energy-identity}
 \begin{aligned}
 \tfrac12\frac{d}{dt}\int\chi^2z_y^2\,dy
        +\int\chi^2d z_{yy}^2\,dy
   =-\int\chi^2F_z z_{yy}\,dy
        -2\int\chi\chi_y z_tz_y\,dy .
 \end{aligned}
\end{equation}
At the boundary take \(\chi=1\) near zero, so that
\(z_y(0,t)=0\) removes the boundary term. Substituting
\(z_t=dz_{yy}+F_z\) in the last integral and applying Young's
inequality yield
\[
 \frac{d}{dt}\int\chi^2z_y^2\,dy
       +c_R\int\chi^2z_{yy}^2\,dy
       \leq C_R\int_{\operatorname{supp}\chi}
                              (z_y^2+F_z^2)\,dy .
\]
Only ellipticity and bounds for \(d,\chi,\chi_y\) enter this
step; no derivative of \(d\) is introduced.
A time cutoff vanishing at the lower end of a slightly larger
cylinder, followed by the equation for \(z_t\), therefore gives
\begin{equation}\label{eq:robin-local-start}
 \int_{t_0-1}^{t_0}\int_I(|z_{yy}|^2+|z_t|^2)\,dy\,dt
       \leq C_R\delta^2 .
\end{equation}
Here \(I\) has fixed length and is contained in a slightly larger
interval on which the cutoff is supported; \(t_0\geq2\).
The cutoff terms involve only \(z_y,F_z\), and bounded \(d\),
and are absorbed by ellipticity. At zero the boundary term is
zero because \(z_y=0\). In particular this estimate does not
differentiate \(d\) in time or require \(X''\).

The one-dimensional \(W^{2,1}_2\) embedding gives a uniform
parabolic \(C^\alpha\) bound for \(z\), for \(0<\alpha<1/2\),
including its boundary trace. The principal coefficient \(d\)
therefore has a uniform H\"older bound: it depends on \(z\), the
Lipschitz function \(X\), and smooth explicit data.
The local linear parabolic estimate
\[
 \|z\|_{W^{2,1}_p(Q')}
       \leq C_{R,p}\{\|z\|_{L^p(Q)}+\|F_z\|_{L^p(Q)}\}
       \leq C_{R,p}\delta
\]
now applies for every fixed finite \(p\), also at the homogeneous
Neumann boundary. To see the boundary reduction at this stage,
extend \(z,d,F_z\) evenly across \(y=0\). The condition
\(z_y(0,t)=0\) prevents an interface measure in the second
spatial derivative, and the even extension of \(d\) preserves
its ellipticity and H\"older modulus. Interior localization
therefore gives the same estimate on a smaller half-cylinder.
For \(p>3\) its embedding controls \(z\) in
\(C^{1+\alpha,(1+\alpha)/2}\) and \(z_y\) in
\(C^{\alpha,\alpha/2}\), after decreasing \(\alpha>0\).
The coefficients in \(F_z\), including
their dependence on \(z(0,t)\), consequently have the H\"older
bounds needed for the local boundary Schauder estimate.
More precisely, the explicit coefficient formulas, the small
norms of \(z,z_y\), and the small explicit left fields give
\(\|F_z\|_{C^{\alpha,\alpha/2}}\leq C_R\delta\).
Its even extension also has this bound. The resulting estimate is
\begin{equation}\label{eq:robin-first-schauder}
 \|z\|_{C^{2+\alpha,1+\alpha/2}(Q')}
       \leq C_R\delta .
\end{equation}
These applications use successively nested fixed cylinders;
their constants depend on their fixed margins, not on \(t_0,y_0\)
or \(d_0\).

For the higher estimates, proceed by induction in time. Once
\eqref{eq:robin-first-schauder} is available, \(z_t(0,t)\)
is a known \(C^{\alpha/2}\) function of size \(C_R\delta\), and
differentiating
\[
 X'=\sigma(V_L(X,t),e^{z(0,t)})
\]
gives, explicitly,
\[
 X''=\sigma_l(l,m)
       \{(V_L)_x(X,t)X'+(V_L)_t(X,t)\}
                       +\sigma_m(l,m)m z_t(0,t),
 \qquad m=e^{z(0,t)}.
\]
Thus \(X''\) has a \(C^{\alpha/2}\) bound of size
\(C_R\delta\); the two derivatives of the explicit left
field are bounded by \(C_R\delta^2\). Writing
\(F_z=\mathcal{A}z_y+\mathcal{B}_1z_y^2+\mathcal{C}_1\), the
equation for \(v=z_t\) has the form
\[
 v_t-dv_{yy}-(\mathcal{A}+2\mathcal{B}_1z_y)v_y
       =c_1(y,t)v+c_0(y,t)v(0,t)+F_1(y,t),\qquad v_y(0,t)=0.
\]
The coefficients have uniformly bounded H\"older norms and
\(\|F_1\|_{C^{\alpha,\alpha/2}}\leq C_R\delta\).
For example the derivative of the leading coefficient
contributes \(d_z z_{yy}v\) to \(c_1v\); its remaining
terms contain only explicit data and the already obtained
jets of \(X\). The first derivative \(v_y\) appears as a
drift term on the left. The norms of \(v,v(0,t)\) on the
right are controlled by \eqref{eq:robin-first-schauder};
their time derivatives are absent from the coefficients and source.
It follows that \(z_t\) has a \(C^{2+\alpha,1+\alpha/2}\)
bound of size \(C_R\delta\). The differentiation can be
justified by time difference quotients on the larger
positive-time cylinder: the previous estimate bounds their
zeroth-order norms and trace terms, and the linear estimate
provides their next derivatives on the smaller cylinder.

Inductively, a bound for \(\partial_t^{i-1}z\) in this last
space first supplies \(\partial_t^i z\) and its trace in
\(C^{\alpha,\alpha/2}\), then supplies \(X^{(i+1)}\) from
the ordinary differential equation, and only then is used
in the equation for \(\partial_t^i z\). This proves the next
Schauder bound. Spatial derivatives follow from
\(z_{yy}=(z_t-F_z)/d\) and spatial differentiation.
All partial coefficient jets on the relevant compact range
are bounded independently of \(\delta\); every source has
at least one small factor. For any fixed finite induction,
the nested time margins can be chosen inside an interval
of length two. Their reciprocal sizes can enter \(C_{R,n}\),
but neither \(\delta^{-1}\), the initial gap, nor the full
time endpoint enters these margins. The chain rule for \(\Phi\) proves
\eqref{eq:uniform-robin-jets} and the stated bounds for \(X\).

For the local tail assertion, return to \(h\) and freeze the
coefficients at the now constructed solution:
\[
 h_t-\nu(e^h)h_{yy}
       +\{F_\delta'(e^h)-\sigma(l,m)\}h_y=0,\qquad
 h_y(0,t)=b_0(t)h(0,t)+g(0;X,t),
\]
where
\(b_0(t)=\int_0^1g_z(\theta h(0,t);X,t)\,d\theta\).
All required coefficient norms are uniformly bounded by the
preceding bootstrap. Put
\(g_0(t)=g(0;X,t)=2\{w_L-f(l,1)\}\). Its required time
derivatives are \(O(A(t))\) by the local hypotheses.
To retain this small factor, take a fixed smooth cutoff
\(\chi_0\) in the boundary neighborhood with
\(\chi_0(0)=0\), \(\chi_0'(0)=1\), and write
\begin{equation}\label{eq:robin-tail-neumann-reduction}
 h(y,t)=e^{\chi_0(y)b_0(t)}u(y,t)+\chi_0(y)g_0(t).
\end{equation}
Substitution at zero gives exactly \(u_y(0,t)=0\).
After freezing the original coefficients at the constructed
solution, the equation for \(u\) is linear and uniformly
parabolic, with uniformly bounded coefficient jets. Its
inhomogeneous terms contain only \(g_0\) and its time
derivatives, multiplied by these bounded coefficients and
fixed cutoffs. They therefore retain the factor \(A(t)\).
Also \(\|u\|_\infty\leq C_RA(t)\) on the local cylinder.
The local linear Neumann estimates on nested cylinders give
the desired derivative bounds for \(u\) and hence for \(h\).
The assumed bound for \(A(s)/A(t)\) permits comparison of
these sizes on the preceding time windows. Finally the
chain rule \(a=e^h\) gives \(C_{R,n}A(t)\) for the stated
jets of \(a-1\). This argument uses the global bounds to
control coefficients before improving the size of the local
derivatives.
\end{proof}

\noindent\textbf{Acknowledgments and AI Disclosure.}
The research of Lin Chang was supported in part by the National Natural Science Foundation of China (Grant No.~12401272) and the Natural Science Foundation of Hebei Province (Grant No.~A2024109005). The authors used OpenAI's ChatGPT and Google's Gemini during the preparation and revision of this manuscript. The authors take full responsibility for the correctness of all mathematical proofs, derivations, and results presented in this paper.

\end{document}